\documentclass[11pt]{article}

\usepackage{amsmath}
\usepackage{amssymb}
\usepackage{subcaption}
\usepackage{overpic}
\usepackage{enumitem}
\usepackage{relsize}
\usepackage{graphicx}
\usepackage{graphics}
\usepackage{amsthm}
\usepackage{comment}
\usepackage{epsfig}
\usepackage{epsf}
\usepackage{fullpage}
\usepackage{xcolor}
\usepackage[export]{adjustbox}
\usepackage{url}
\usepackage{mathtools}
\mathtoolsset{showonlyrefs}

\newcommand{\be}{\begin{equation}}
\newcommand{\ee}{\end{equation}}
\newcommand{\tf}{\tilde{f}}
\newcommand{\txi}{\tilde{\xi}}
\newcommand{\tg}{\tilde{g}}

\newcommand{\mH}{\mathcal{H}}
\newcommand{\mM}{\cal{M}}
\newcommand{\hf}{\hat{f}}
\newcommand{\hbf}{\boldsymbol{\hat{f}}}
\newcommand{\ekq}{e^{i k q}}
\newcommand{\Imm}{\operatorname{Im}}
\newcommand{\Ree}{\operatorname{Re}}

\newtheorem*{remark}{Remark}
\newtheorem{theorem}{Theorem}[section]

\newtheorem{corollary}[theorem]{Corollary}

\newcommand{\DETAILS}[1]{}
\newcommand{\I}{\mathrm{i}}

\newcommand{\R}{\mathbb R}

\newcommand{\C}{\mathbb C}
\newcommand{\e}{\eqref}

\newcommand{\revc}[1]{{\color{red}\sout{}}}  
\newcommand{\revmike}[1]{{\color{cyan}}} 

\DeclareMathOperator{\arctanh}{arctanh}

\title{First- and second-order phase transitions in the collapsing dynamics of the generalized Constantin-Lax-Majda equation with viscous dissipation}

\author{Pavel M. Lushnikov$^1$, Michael Siegel$^2$, Denis A. Silantyev$^3$, and David M. Ambrose$^4$}

\begin{document}

\maketitle

\begin{center}
{$^1$ Department of Mathematics and Statistics, University of New Mexico, MSC01
1115, Albuquerque, NM 87131, USA, plushnik@unm.edu\\
$^2$Department of Mathematical Sciences and Center for Applied Mathematics and
Statistics, New Jersey Institute of Technology, Newark, NJ 07102, USA, michael.s.siegel@njit.edu\\
$^3$Department of Mathematics, University of Colorado, Colorado Springs, CO
80918, USA, dsilanty@uccs.edu\\
$^4$Department of Mathematics, Drexel University, Philadelphia, PA 19104, USA, dma68@drexel.edu}
\end{center}

\begin{abstract}
Self-similar singularity formation in the generalized
Constantin--Lax--Majda equation with second-order (viscous) dissipation is investigated on the real line. We consider the full range of the parameter $a$ that controls the relative strength of
advection and vortex stretching.  Numerical simulations of the time-dependent evolution are combined with direct computation of similarity profiles to identify three scaling regimes with distinct forms of self-similar collapse: a ``Schochet" regime at $a=0$, in which vortex stretching and viscous dissipation balance, with collapse following an analytical solution of Schochet; a viscous regime for $0<a  < a_d$ with $a_d=0.386487938485\ldots$, in which stretching, advection, dissipation, and unsteadiness balance; and an inviscid regime for $a_d<a \leq 1$ in which dissipation is asymptotically negligible. For $a<0$ and $a>1$ no blowup occurs.
The two boundaries of the viscous regime, $a=0$ and $a_d$, exhibit qualitatively distinct behavior. 
At $a=0$, the similarity exponents jump
discontinuously, analogous to a first-order phase transition, while the
profile varies continuously, developing a secondary self-similar
structure in $a$ as $a\to0^+$. At $a=a_d$, by contrast, the exponents vary continuously, analogous to
a second-order phase transition, while the profile develops a different secondary self-similar
structure as $a\to a_d^-$.  A matched asymptotic analysis predicts the exponents of
both secondary self-similar structures, in agreement with the numerics.
\end{abstract}


\section{Introduction}
\label{sec:intro}

The question of whether smooth solutions to the three-dimensional incompressible Euler and
Navier--Stokes (NS) equations develop singularities in finite time has been one
of the central open problems in mathematical fluid dynamics. Singularity formation is one possible outcome of two competing mechanisms: vortex stretching, which amplifies vorticity through a
nonlocal, quadratically nonlinear term, and advection, which transports
vorticity and is known to deplete or
suppress the growth produced by stretching. In the viscous case, a third
mechanism, dissipation, opposes the growth of gradients and acts to smooth the flow. Recent numerical
evidence \cite{LuoHouPNAS2014} and computer-assisted proof
\cite{ChenHou2022} of blowup for the  Euler equations in a bounded domain have provided insight into the precise way the first two mechanisms
interact near a developing singularity.   Very recently, AI-assisted proofs have claimed to establish finite-time blowup  on an unbounded domain for the Euler  equations without forcing  \cite{OpenAIEuler2026},  and  the  Euler \cite{AlpogeBuckmasterEuler2026} and Navier–Stokes equations \cite{OpenAINavierStokes2026} driven by smooth forcing. This is a potentially exciting development, but at the same time, open questions remain on the nature and properties of the singular solutions. 

One-dimensional model equations have long served as a testing ground for 
 techniques to study singularity formation in the Euler and Navier–Stokes equations.
Constantin, Lax and Majda \cite{ConstantinLaxMajda1985} (CLM)
introduced the model $\omega_t=\omega\mH\omega$, in which  $\mH$ is the  Hilbert
transform 
\be \label{Hilbert}
\mH f(x)=\frac{1}{\pi} PV \int_{-\infty}^\infty \frac{f(x')}{x-x'} \ dx',
\ee
which has the Fourier symbol
\[
\hat{\mH} = - i \ \mbox{sgn} (k),
\]
and the right-hand
side $\omega \mH \omega$ is a 1D model of   vortex stretching. The CLM equation is explicitly solvable and
exhibits finite-time blowup from smooth data. De Gregorio
\cite{DeGregorio1990} added an advection term $u \omega_x$, where $u_x=\mH \omega$ is a 1D analogue of the Biot-Savart law for recovering the velocity from the vorticity. 
Okamoto, Sakajo and
Wunsch \cite{OkamotoSakajoWunsch2008} further introduced a real parameter $a$ to vary the relative strength of advection compared to vortex stretching. The latter model is known as the generalized Constantin--Lax--Majda (gCLM) equation. This equation also
arises as an exact 1D model for the evolution of stress in an
Oldroyd-B fluid \cite{ConstantinSun2012}, and is equivalent to a
version of the surface quasi-geostrophic equation from geophysics
\cite{CastroCordoba2010}.	 Chen and Hou \cite{ChenHou2022}  note that the analytical
techniques developed for the gCLM equation and other 1D models motivated
the methods later used to analyze blowup in the full 3D Euler problem.

In this paper, we consider the gCLM equation on the real line with
second-order dissipation (or viscosity) $\nu\omega_{xx}$:
\begin{equation}
\begin{aligned} \label{CLM}
\omega_t + a u \omega_x &= \omega {\mathcal H} \omega + \nu \omega_{xx},
~~\omega \in \mathbb{R}, ~x \in \mathbb{R}, ~t>0, ~\nu \geq 0, \\
u_x &= {\mathcal H} \omega, \\
\omega (x,t) &\rightarrow 0 ~\mbox{for}~ x \rightarrow \pm \infty, \\
\omega(x,0)&=\omega_0(x).
\end{aligned}
\end{equation}
The inviscid equation, $\nu=0$, has attracted extensive interest. Here
$a=0$ recovers the CLM model and $a=1$ the De Gregorio model, while
negative $a$ corresponds to advection that reinforces, rather than
opposes, the stretching-driven growth. For the inviscid problem, finite-time
blowup is known for $a<0$ \cite{CastroCordoba2010}, self-similar blowup
was constructed for $|a|$ small \cite{ChenHouHuang2021,ElgindiJeong2020}, and a
computer-assisted proof of self-similar blowup was given for $a$ near
$1^-$ \cite{ChenHouHuang2021}.

The inviscid gCLM equation was investigated numerically over the full
range of $a$ in \cite{LushnikovSilantyevSiegelJNonlinSci2021}. It was
found that for $0\le a<a_c=0.6890665337\ldots$, blowup is of
collapsing self-similar type, with the solution's support shrinking to
zero as $t\to t_c$, whereas for $a_c<a\le1$, blowup is of expanding
self-similar type, with the support growing without bound as $t\to t_c$.  
The term ``collapse'' (or
``wave collapse'') was introduced in \cite{ZakharovJETP1972} by
analogy with gravitational collapse and has since been widely used
for solutions that shrink in $x$ as $t\to t_c$ while their amplitude
diverges; see, e.g.,~\cite{ChPe1981,SulemSulem1999,KuznetsovZakharov2007,DyachenkoLushnikovVladimirovaKellerSegelNonlinearity2013,LushnikovDyachenkoVladimirovaNLSloglogPRA2013}
for a more general description. 
Motivated by these numerical results, \cite{HuangQinWangWei2024}
analytically established the existence of self-similar finite-time blowup solutions
for the gCLM equation over the range $a\le1$, and showed that the
critical value $a_c$ lies between $0.5269$ and $0.7342$. Wang et al.\ computed structurally unstable self-similar blowup
solutions for $a=-1$ (the Córdoba--Córdoba--Fontelos equation) using a
neural network \cite{wang2023}. Related results have been obtained for the problem on the real line
\cite{huangtwoscale2024} and on a periodic domain
\cite{LushnikovSilantyevSiegelJNonlinSci2021, Chen2021ARMA, JiaStewartSverak2019,
AmbroseLushnikovSiegelSilantyevNonlin2024,
SilantyevLushnikovSiegelAmbroseStudApplMath2025}.

The effect of \emph{dissipation} on finite-time blowup is less well understood.  When $a=0$, Schochet \cite{Schochet} used the method of pole dynamics to construct an explicit time-dependent solution to  \eqref{CLM} describing the motion of two pairs of complex poles. For every $\nu>0$, this solution blows up in finite time as one of the poles reaches the real line. Viscosity alone therefore does not prevent collapse in the CLM model.  Chen \cite{ChenNonlinearity2020} proved finite-time self-similar blowup on the real line with second-order dissipation for $a$ near $1/2$, and showed that this blowup is of inviscid type, i.e., the dissipative term is asymptotically negligible as $t\to t_c$. He also proved global well-posedness for $a\le-1$.
Well-posedness and singularity formation for the gCLM equation with a generalized dissipation operator  $-\Lambda^\sigma$, defined by $\widehat{\Lambda^\sigma}=|k|^\sigma$, were studied analytically and numerically in \cite{AmbroseLushnikovSiegelSilantyevNonlin2024}. There it was shown that the behavior depends on the domain: with periodic boundary conditions, small data yield global solutions, whereas on the real line collapse can occur for arbitrarily small initial data.  Families of exact solutions to the dissipative problem were constructed by the method of pole dynamics, both on the real line \cite{AmbroseLushnikovSiegelSilantyevNonlin2024} and on a periodic domain \cite{SilantyevLushnikovSiegelAmbroseStudApplMath2025}. Related results for the gCLM equation with generalized dissipation can
be found in \cite{ChenNonlinearity2020}, and for the
Córdoba--Córdoba--Fontelos equation ($a=-1$) in
\cite{dong2008,kiselev,lirodrigo,silvestrevicol}.
What has been missing is a systematic description of how dissipative
collapse proceeds as the advection parameter $a$ varies over its entire range, and how the
viscous and inviscid blowup scenarios connect to one another. The aim of
this paper is to provide that description for second-order dissipation.

Our analysis of blowup is based on the self-similar ansatz
\begin{equation} \label{self-similar}
\omega=\frac{1}{\tau^\beta} f (\xi),~~u=\tau^{\alpha-\beta} g(\xi),~~~~\xi=\frac{x-x_c}{\tau^\alpha}, ~~\tau=t_c-t,
\end{equation}
where $\alpha$ and $\beta$ are real similarity exponents, $x_c \in \mathbb{R}$ is the singularity location, and $t_c$ is the blowup time.
We find three distinct
scaling regimes. In the \emph{viscous} regime, $\alpha=1/2$ and $\beta=1$, and stretching,
advection, dissipation, and unsteadiness (the time derivative term) all balance. In the
\emph{Schochet} regime, $\alpha=1$ and
$\beta=2$, and only stretching and dissipation balance. In the \emph{inviscid}
regime, $\beta=1$ and $\alpha\le1/2$, and
dissipation is asymptotically negligible.  Combining time-dependent simulations with direct computation of the
similarity profiles, we find that each regime is realized in a distinct
range of $a$:
\begin{itemize}[leftmargin=*]
\item $a<0$ and $a>1$ (no blowup): 
Our simulations show no evidence of blowup for either range, although
for $a > 1$ the results were inconclusive in the subrange $1 < a \lesssim 1.3$, where the slow evolution of solutions made it difficult to rule out blowup with certainty.
\item $a=0$ (Schochet regime): We find stable collapse onto the
similarity profile $f=f_S:=-24\xi\xi_c/(\xi^2+\xi_c^2)^2$
(see \eqref{fpman1}), where $\xi_c$ is a real parameter depending on the
initial data.
\item $0<a < a_d$, with $a_d=0.386487938485\ldots$ (viscous regime): We find
stable collapse to a similarity profile that depends on $a$. We compute
these profiles throughout this interval and verify that time-dependent
solutions converge to them.
\item $a_d < a \leq 1$ (inviscid regime): Dissipation is asymptotically negligible,
and blowup follows the inviscid self-similar solutions of
\cite{LushnikovSilantyevSiegelJNonlinSci2021}, with a change from collapsing to expanding self-similar blowup at $a=a_c=0.6890665337\ldots$, where the continuous $\alpha(a)$ passes through zero. The threshold $a_d$ is
precisely the value at which the inviscid exponent satisfies
$\alpha(a_d)=1/2$.
\end{itemize}

A main finding of this work is that the two boundaries of the viscous
regime, $a\to0^+$ and $a\to a_d^-$, have a qualitatively different nature.
We describe this difference using the language of phase transitions,
treating the similarity exponents as order parameters. At $a=0$ the
exponents jump discontinuously from $(\alpha,\beta)=(1,2)$ to $(1/2,1)$,
which is analogous to a \emph{first-order} phase transition. 
As $a\to0^+$ the
viscous similarity solution develops a {\em secondary} self-similar structure in
the parameter $a$, in which the amplitude of the similarity profile $f (\xi)$ grows like $a^{-2/3}$ and its width
shrinks like $a^{1/3}$. A rescaled
profile converges to the Schochet similarity profile $f_S$ as $a \rightarrow 0$. Using matched asymptotic
expansions, we analytically determine the secondary similarity exponents $-2/3$ and $1/3$, as well as the location of the limiting Schochet profile's complex singularity, $\xi_c=45^{1/3}\pi^{1/2}2^{-4/3}a^{1/3}+\dots$ as $a \rightarrow 0$ (see
\eqref{xiadef}). The analytical results are in agreement with numerics. 
At $a=a_d$, in contrast, the exponents vary continuously, which is analogous to a
\emph{second-order} phase transition \cite{LandauLifshitsVolumeV1980}.
Here too a secondary self-similarity emerges: as $a\to a_d^-$ the width of
the profile diverges like $(a_d-a)^{-1/2}$, while its amplitude remains
bounded. We derive the $-1/2$ exponent analytically and confirm it
numerically to high precision.

These results rely on accurate numerical methods for problems posed on the
whole real line. Following \cite{LushnikovSilantyevSiegelJNonlinSci2021}, we
map $\mathbb{R}$ to a periodic interval via $\xi=L\tan(q/2)$, where $L \in \mathbb{R}$ is an adjustable parameter that controls the spread of gridpoints on $\mathbb{R}$. This allows
Fourier pseudo-spectral discretization of both the time-dependent problem
and the similarity equations. The similarity equations are solved with a
generalized Petviashvili iteration \cite{LakobaYang}.
The time-dependent simulations use adaptive spectral
refinement and a high order in time method. Complex singularities are tracked both by fitting the decay of
the Fourier spectrum and by rational (AAA) approximation \cite{TrefethenAAA}.

The paper is organized as follows. Section~\ref{sec:prelim} provides preliminaries on the gCLM equation and the Hilbert transform. Section~\ref{sec:scaling_regimes}  introduces the self-similar
ansatz, the three scaling regimes, and the secondary self-similar
structures in the limits $a\to0^+$ and $a\to a_d^-$.
Section~\ref{sec:Schochet} reviews Schochet's exact solution for $a=0$
and shows that its blowup is asymptotically self-similar with $\alpha=1$
and $\beta=2$. Section~\ref{sec:Viscoussimilaritysolution} analyzes the
viscous similarity solutions for $0<a < a_d$; the first-order transition
at $a=0$ is treated by matched asymptotics in
Section~\ref{sec:Asymptoticsimilaritysolutionall1}, and the second-order
transition at $a=a_d$ in
Section~\ref{sec:Second-order-phase-transition}. The numerical methods
are described in Section~\ref{sec:numerical_methods}, and the numerical results, organized by
ranges of~$a$, are presented in Section~\ref{sec:Numericalresults}. Appendices~\eqref{sec:xic2scaling} and~\eqref{sec:kappa1numerics} provide
additional details on the matched asymptotic analysis.

\section{Preliminaries}\label{sec:prelim}

We consider the generalized Constantin-Lax-Majda (gCLM) equation \eqref{CLM} on the real line with second-order
dissipation. By rescaling $t$ and $\omega$ the parameter  $\nu$ can be eliminated from the problem.  Accordingly, we set  $\nu=1$ in the dissipative case and
 $\nu=0$ in the non-dissipative case.
The equation $u_x=\mH \omega$ defines $u$ up to its mean, and we take the mean of $u$ to be zero.

Finite-time singularity formation from analytic initial data is typically studied  for data that is odd in $x$ with $\omega_0(x) \geq 0$ for $x<0$, which we refer to as \emph{odd left-positive}; indeed for $\nu=1$ it can be ruled out for odd solutions with $\omega_0(x) \geq 0$ for $x>0$, and for single-signed data \cite{ChenNonlinearity2020}.
We therefore assume
 the initial data $\omega_0(x)$ to be odd left-positive, for which $\mH \omega_0(x)$ is an even function of  $x$.   This symmetry is preserved by \eqref{CLM}. It follows that $\omega(x,t)$ has zero mean.

The Hilbert transform \eqref{Hilbert} also has the representation
\be \label{Hilbert_upper_lower}
\mH f = -i (f^+ -  f^-),
\ee
where  for $f$ with zero mean,
\begin{equation}\label{fpm}
f=f^++f^-
\end{equation}
with $f^+$ analytic in the upper complex half-plane $\mathbb{C}^+$, and $f^-$ is analytic in the lower complex half-plane $\mathbb{C}^-$.  In terms of the Fourier coefficients $\hat{f}_k$,   $f^+=\int_{k>0}  \hat{f}_k e^{i k x} \ dk$ and $f^-=\int_{k<0}  \hat{f}_k e^{i k x} \ dk$
 are the projections onto the upper and lower analytic components of $f$. We also assume decay at infinity, $f(x)\to 0$ as $x\to\pm \infty.$ Using \e{Hilbert_upper_lower} we define a  projection operator ${\mathcal P^+}$ to a function analytic in $\mathbb{C}^+$ as
\be \label{Projectorplusdef}
{\mathcal P^+} =\frac{1}{2}(1+i \mH)
\ee
which implies that ${\mathcal P^+}f=f^+.$



 \section{Scaling regimes, similarity equations, and asymptotic decay of  solutions} \label{sec:scaling_regimes}

We  seek a solution to \eqref{CLM} in the self-similar form \eqref{self-similar}.
The $\tau$ scaling for $u$ follows from the self-similar ansatz for $\omega$ and $\xi$ together with the second equation in \eqref{CLM}.
Substituting the ansatz \eqref{self-similar}
into \eqref{CLM}  gives
\be \label{sim1}
\tau^{\beta-1}  \left( \beta f + \alpha \xi f_\xi \right)  =  -a g f_\xi + f \mH f    + \tau^{\beta -  2 \alpha} f_{\xi \xi}. 
\ee
As $\tau \rightarrow 0$, three distinct scaling regimes emerge:
\begin{subequations}\label{alphabetaregimes}
\begin{align}
&\text{(i)~Viscous regime}: ~\alpha=1/2 \ \text{and} \ \beta=1,
\ \text{all five terms in \eqref{sim1} balance};
\label{alphabetaregimeviscous}
\\
&\text{(ii)~Schochet regime}: ~\alpha=1 \ \text{and} \ \beta=2,
\ \text{the left-hand side of \eqref{sim1} is asymptotically} \nonumber \\
& \qquad \text{negligible compared to the right-hand side};
\label{alphabetaregimeSchochet}\\
&\text{(iii)~Inviscid regime}: ~\alpha < 1/2 \ \text{and} \ \beta=1,
\ \text{the dissipation term is asymptotically}
\nonumber \\
& \qquad \text{negligible compared to the other four terms in \eqref{sim1}.}
\label{alphabetaregimeinviscid}
\end{align}
\end{subequations}

We elaborate on these scaling regimes. 
 In scaling regime \e{alphabetaregimeviscous}, equation  \eqref{sim1}  reduces to
\begin{align}   \label{sim_soln_f}
\begin{split}
{\cal{M}}_1 f &:= f+\frac{1}{2}   \xi f_\xi  -  f_{\xi \xi} =  -a g f_\xi +f  \mH f,~~\xi \in \mathbb{R}, \\
g&=\partial_{\xi}^{-1} \mH f,~~\xi \in \mathbb{R},  \\
f(\xi) &\rightarrow 0~~\mbox{as}~~ \xi \rightarrow \pm \infty.
\end{split}
\end{align}
We show in Sections \ref{sec:Viscoussimilaritysolution} and \eqref{sec:Numericalresults}  that this is the relevant  scaling regime for blowup when  $0 < a  < a_d$, where
\be \label{a_d}
a_d:= 0.386487938485 \ldots
\ee
is determined numerically to within $\pm 1 \times 10^{-12}$.
 This regime describes the predominant form of  ``viscous" self-similar blow up.

In scaling regime \e{alphabetaregimeSchochet}, the first equation of \eqref{sim_soln_f} is replaced by
\begin{equation}  \label{similarity_case_2}
{\cal{M}}_2 f :=  -   f_{\xi \xi} = - a g f_\xi + f  \mH f, ~~\xi \in \mathbb{R},
\end{equation}
while the equation for $g$   and far-field condition on $f$  remain unchanged.   Note that the scaling exponents $\alpha$ and $\beta$ do not appear
in this equation;  consequently, they are not determined by the leading-order similarity system.  
This ``Schochet"  regime corresponds to a distinct form of viscous self-similar blowup that is observed only for $a=0$.  Time-dependent solutions in this case select the similarity exponents $\alpha=1$, $\beta=2$.

In scaling regime \e{alphabetaregimeinviscid}, the first equation of \eqref{sim_soln_f}  becomes
\begin{equation}  \label{similarity_case_3}
{\cal{M}}_3 f :=   f+\alpha   \xi f_\xi =-  a g f_\xi + f \mH f, ~~\xi \in \mathbb{R},
\end{equation}
while the equation for $g$ and decay  condition on $f$ remain unchanged.  The condition that the solution of \eqref{similarity_case_3} decay
as $\xi \rightarrow \pm \infty$  selects a specific value $\alpha = \alpha(a)$.
 This leads to a nonlinear eigenvalue problem for $\alpha$ which was solved numerically  (when $\nu=0$) in \cite{LushnikovSilantyevSiegelJNonlinSci2021}.
 There,  $\alpha(a)$ was found to be a monotonically decreasing function of $a$ for $-0.25 \lesssim a \leq 1$. In the viscous gCLM equation considered here,
 this {\em inviscid} scaling regime is observed for $a_d<a \leq 1$. The significance of the value $a_d$ is that  $\alpha(a_d)=1/2$ -- its precise value in the regime \e{alphabetaregimeviscous}.  Thus, as $a$ increases past $a_d$ and $\alpha(a)$ decreases below $1/2$, there is a crossover from the viscous scaling regime \e{alphabetaregimeviscous} to the inviscid regime \e{alphabetaregimeinviscid}.

We solve the above  equations by iteration. To do this for \eqref{sim_soln_f}, we need to invert  the linear operator ${\cal{M}}_1$ at each iteration.  The homogeneous equation ${\cal M}_1 f = 0$ has the two linearly independent
solutions
\be
\varphi_1 = \xi\, e^{\xi^2/4}, \qquad
\varphi_2 = 1-\frac{\sqrt{\pi}}{2}\,\xi\, e^{\xi^2/4}\,\mathrm{erfc}\!\left(\frac{\xi}{2}\right),
\label{M1_nullsol}
\ee
where
\be \label{erfcdef}
\mathrm{erfc}(z)=\frac{2}{\sqrt{\pi}}\int_z^\infty e^{-t^2}\,dt=1-\mathrm{erf}(z),\qquad \mathrm{erf}(z)=\frac{2}{\sqrt{\pi}}\int_0^z e^{-t^2}\,dt,
\ee
are the complementary error function $\mathrm{erfc}$ and the error function  $\mathrm{erf}$ \cite{AbramowitzStegun1972}, respectively. The asymptotics of $\mathrm{erfc}$ are provided, e.g., in Section 7.1 of \cite{AbramowitzStegun1972} giving
\begin{align}\label{erfcasympt}
\begin{split}   
 e^{\xi^2/4}\,\mathrm{erfc}\,\left(\frac{\xi}{2}\right)
&=\frac{2}{\sqrt{\pi}\,\xi}\left(1-\frac{2}{\xi^2}+
\frac{12}{\xi^4}+O\left(\xi^{-6}\right)\right), \ \xi\to+\infty,  \\ e^{\xi^2/4}\,\mathrm{erfc}\,\left(\frac{\xi}{2}\right)
&=2e^{\xi^2/4}+O\left(\xi^{-1}\right), \ \xi\to-\infty,  \\ e^{\xi^2/4}\,\mathrm{erfc}\,\left(\frac{\xi}{2}\right)
&=1-\frac{\xi}{\sqrt{\pi }}+\frac{\xi^2}{4}-\frac{\xi^3}{6 \sqrt{\pi }}+\frac{\xi^4}{32}-\frac{\xi^5}{60 \sqrt{\pi }}+O\left(\xi^6\right), \ \xi\to 0,
\end{split}
\end{align}
where we keep only terms in the expansions which are needed below and absorb other terms into $O(\ldots)$.
The solution $\varphi_1$ \e{M1_nullsol}  grows as $\xi \to \pm\infty$ while \e{erfcasympt} implies that $\varphi_2=2\xi^{-2}+O(\xi^{-4})$ decays for $\xi \to +\infty$ and $\varphi_2\simeq\sqrt{\pi}\,|\xi|\,e^{\xi^2/4}$ grows for $\xi \to -\infty$. Hence no nontrivial solution of ${\cal M}_1 f = 0$ decays as $\xi \to \pm\infty$, i.e. ${\cal M}_1$ has a trivial null space in the class of smooth functions decaying at infinity, which includes the odd functions of interest here.
Similarly,  the null space of the second derivative operator ${\cal{M}}_2$ in \eqref{similarity_case_2}  is trivial in the class of interest, hence that operator is also invertible.  The operator ${\cal M}_3$ was shown in \cite{LushnikovSilantyevSiegelJNonlinSci2021}  to have a trivial null space in the class of smooth functions decaying
at $\xi \rightarrow  \pm \infty$.

\subsection{Asymptotic decay of similarity solutions}
Our numerical method   is based on a mapping from the infinite domain $\xi \in (-\infty,\infty)$ to the interval  $(-\pi,\pi)$. We use the same mapping to solve the similarity equations  \eqref{sim_soln_f},  \eqref{similarity_case_2},  \eqref{similarity_case_3},  and the time-evolution problem \eqref{CLM}.  The rate of asymptotic decay of $f(\xi)$ as $\xi \rightarrow \pm \infty$  is an important factor in choosing this mapping, and in the matched asymptotic analysis of Section \ref{sec:Viscoussimilaritysolution}.
Assuming that $f$ and $\mH f$ decay algebraically (up to logarithmic factors),  the quadratically nonlinear terms on the  right-hand side of  the viscous regime equation \eqref{sim_soln_f}  and the second-derivative term $f_{\xi \xi}$  become subdominant as $\xi \rightarrow \pm \infty$ compared with $f + (1/2) \xi f_\xi$.  The equation $f + (1/2) \xi f_\xi=0$ has the solution $f=\mathrm{const}\cdot\xi^{-2}$
on each of the half-lines $\xi>0$ and $\xi<0$, with constants that are in general independent.
For the odd $f(\xi)$ considered in this paper, the two constants differ only in sign, which we
account for by the factor $\mathrm{sgn}\,\xi$. This suggests that solutions of
\eqref{sim_soln_f} have the asymptotic decay
\be \label{asymptotics}
f(\xi)\simeq C\,\frac{\mathrm{sgn}\,\xi}{\xi^{2}} \quad \text{as} \quad \xi\to\pm\infty,
\qquad C:=\lim_{\xi\to+\infty}\xi^{2}f(\xi).
\ee
The constant $C$ depends on $a$ and is not determined by this local analysis;
it is related to the whole solution by the exact identity \e{Cmoment} below.

 The asymptotic decay of solutions to the inviscid regime equation \eqref{similarity_case_3} is similarly determined by the linear terms $f +  \alpha \xi f_\xi$. Therefore, it is given by  \cite{LushnikovSilantyevSiegelJNonlinSci2021}
\be \label{asymptotics_inviscid}
f    \sim   \left| \xi \right|^{-\frac{1}{\alpha}}.
\ee
Decaying solutions to \eqref{similarity_case_3}  occur when $a_d   \leq a < a_c$, for which $\alpha(a)$ monotonically decreases from $\alpha(a_d)=1/2$ to $\alpha(a_c)=0$. For $a>a_c$, $\alpha(a) < 0$ and solutions have compact support \cite{LushnikovSilantyevSiegelJNonlinSci2021}. 
The asymptotic decay of solutions to the Schochet regime equation \eqref{similarity_case_2} is determined by a balance between the quadratically nonlinear terms on the right-hand side and the linear second-derivative term on the left. Different decay rates are possible, and the precise behavior cannot be determined at this stage. However, we note that when $a=0$ there exists an exact solution of \eqref{similarity_case_2} with decay $f \sim |\xi|^{-3}$
(see Section \ref{sec:Asymptoticsimilaritysolutionall1}).
Numerical solutions in Section \ref{sec:numerical_methods} are consistent with the above asymptotic behavior.

These decay rates are sufficiently rapid that a standard mapping $\xi = L \tan\left( \frac{q}{2} \right)$ for constant $L >0$
can be used effectively to solve both the time-dependent equation and the associated similarity equations.
A slower decay rate, e.g.,  $f  \sim |\xi|^{-1}$ or worse, would generally require a different mapping. See Section \ref{sec:numerical_methods} for further details.

\subsection{Secondary similarity structure in $a$} \label{sec:secondary}

Numerical solutions of \eqref{sim_soln_f} in the limit $a \to 0^+$
suggest that the similarity solution itself exhibits a secondary
self-similar structure with respect to the parameter $a$, which is one
of the main results of this paper. This observation motivates the
additional rescaling
\be \label{a_rescale}
\tf = \frac{f}{a^\eta}, \qquad
\tg = \frac{g}{a^{\eta+\lambda}}, \qquad
\txi = \frac{\xi}{a^\lambda},
\ee
for $a$ near $0$. The scaling of $g$ follows from those of $f$ and
$\xi$ together with the second equation in \eqref{sim_soln_f}.  The rescaling is defined
only up to the replacement $a \to ca$ for a constant $c > 0$, which we fix later. 
Throughout, a tilde generally denotes a rescaled variable or function.

Substituting  \eqref{a_rescale} into \eqref{sim_soln_f}  yields
\begin{align}  \label{second_sim}
\begin{split}
\tf+\alpha \txi \tf_{\txi}&= -a^{\eta+1} \tg \tf_{\txi}+ a^{ \eta} \tf \mH \tf + a^{ -2 \lambda} \tf_{\txi \txi}, ~~\txi \in \mathbb{R},\\
\tg&={{\partial}_{\txi}}^{-1} \mH \tf,\\
\tilde{f}(\txi) &\rightarrow 0~~\mbox{as}~~ \tilde{\xi} \rightarrow \pm \infty.
\end{split}
\end{align}

Numerical solutions of \eqref{sim_soln_f} in Section \ref{sec:Numericalresults}  show that  $f_{max}=\max_\xi |f(\xi)|$ tends to infinity,  while $\xi_{max}=$argmax $|f(\xi)|$ tends to zero as $a \rightarrow 0^+$. We therefore
anticipate  that $\eta<0$ and $\lambda>0$, in which case  the most singular contributions in \eqref{second_sim}  arise from the second and third terms on the right-hand side. Balancing these terms gives
\be
\eta=-2\lambda. \label{eta_lambda_relation}
\ee

We now simplify  \eqref{second_sim}  by multiplying  the first equation by $a^{- \eta}=a^{2 \lambda}$, so that  the system becomes
\begin{equation}  \label{second_sim1}
a^{2 \lambda}(\tf+\alpha \txi \tf_{\txi}) = -a  \tg \tf_{\txi}+\tf \mH \tf + \tf_{\txi \txi},~~\tg ={{\partial}_{\txi}}^{-1} \mH \tf
\end{equation}
for $\tilde{\xi} \in \mathbb{R}$, with decaying boundary conditions.
Matched asymptotic analysis of \eqref{second_sim1} in  Section \ref{sec:Asymptoticsimilaritysolutionall1} and  numerical solutions in  Section \ref{sec:Numericalresults}  provide strong evidence that   the similarity exponents are given by
\be \label{pq}
\lambda=1/3 ~~\mbox{and}~~ \eta=-2/3.
\ee
Furthermore, solutions to \eqref{second_sim1} converge to a universal
profile as $a \rightarrow 0^+$ that satisfies
\be \label{Schochet_similarity_ODE}
\tf \mH \tf + \tf_{\txi \txi} = f \mH f + f_{\xi \xi} = 0,
\qquad \txi, \xi \in \mathbb{R},
\ee
where the first equality follows from the invariance of this equation
under the rescaling \eqref{a_rescale} with \eqref{eta_lambda_relation}.
Equation~\eqref{Schochet_similarity_ODE} is identical to
\eqref{similarity_case_2} with $a=0$, implying that the rescaled
solution $\tf,~\tg$ in the $a \rightarrow 0^+$ limit of the viscous
regime~\eqref{alphabetaregimeviscous} coincides with the $a=0$ solution
in the Schochet regime~\eqref{alphabetaregimeSchochet}, although the
two are associated with different scaling exponents. The exact solution
to \eqref{Schochet_similarity_ODE} is derived in
Section~\ref{sec:Asymptoticsimilaritysolutionall1}; see \eqref{fpman1}.

We also identify a secondary self-similar structure in the limit $a\rightarrow a_d^-$. To analyze self-similar blow-up in this regime, we introduce the rescaling
\begin{equation}
\label{a_to_ad}
\tf=\frac{f}{\phi^\rho}, \qquad
\tg=\frac{g}{\phi^{\chi+\rho}}, \qquad
\txi=\frac{\xi}{\phi^\chi}, \qquad
\phi=a_d-a,
\end{equation}
and substitute it into \eqref{sim_soln_f} to obtain
\begin{equation}
\label{a_near_ad}
\tf + \frac{1}{2}\txi \tf_{\txi}
=-a\phi^\rho \tg \tf_{\txi}
+\phi^\rho \tf \mathcal{H}\tf
+\phi^{-2\chi}\tf_{\txi\txi},
\qquad
\tg=\partial_{\txi}^{-1}\mH\tf.
\end{equation}
In Section \ref{sec:Second-order-phase-transition}, we show analytically that $\rho=0$ and $\chi=-1/2$, while in Section \ref{sec:a_to_ad} we confirm these scaling exponents numerically. Consequently, as $a\rightarrow a_d^-$, the diffusive term in \eqref{a_near_ad} becomes asymptotically negligible, and the similarity equation reduces to the inviscid blow-up equation \eqref{similarity_case_3}.

\begin{figure}[htbp]
\vspace{-.1in}
\hspace{-.3in}{\includegraphics[width=1.1\textwidth]{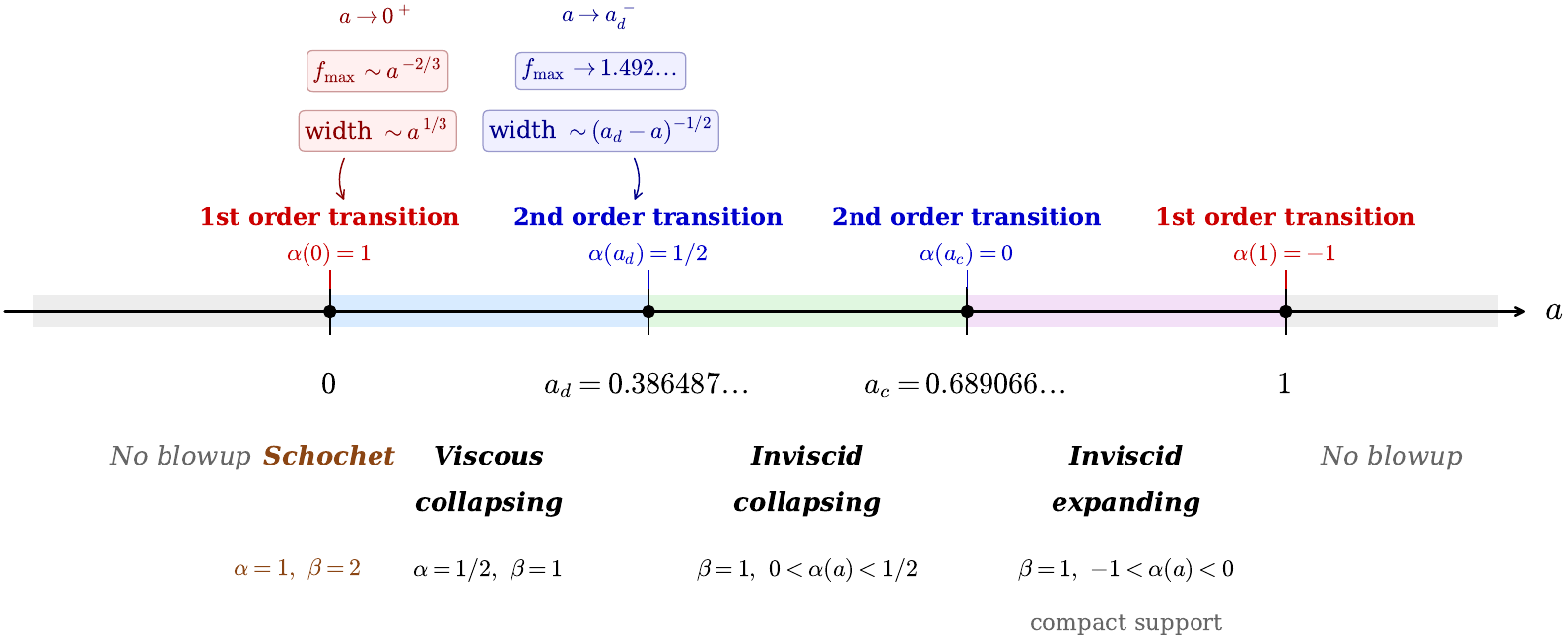}}
\centering{\includegraphics[width=.7\textwidth]{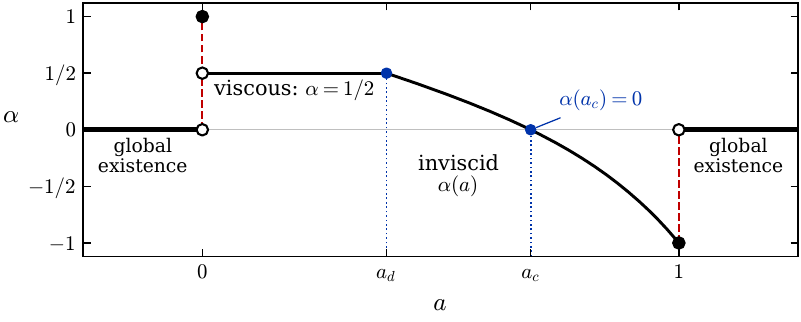}}
\caption{
Top: summary of blowup regimes and similarity exponents
$(\alpha,\beta)$. Bottom: the exponent $\alpha$ versus $a$, with values
for $a_d < a \le 1$ from \cite{LushnikovSilantyevSiegelJNonlinSci2021}.
In both panels, first-order transitions are shown in red and
second-order transitions in blue. For $a < 0$, our simulations
suggest global existence $(\alpha=\beta=0)$. For $0 < a < a_d$ (viscous collapse), the
similarity profile is itself self-similar in $a$: as $a \to 0^+$, the
maximum amplitude $f_{\max} \sim a^{-2/3}$ and the width
$\sim a^{1/3}$; as $a \to a_d^-$, $f_{\max} \to 1.492\ldots$ while the
width diverges as $(a_d - a)^{-1/2}$. The transition at $a = 0$ is
first order (discontinuous exponents), and that at $a = a_d$ is second
order (continuous exponents, divergent width). For $a_d < a \le 1$,
$\alpha(a)$ decreases continuously from $1/2$ to $\alpha(1) = -1$,
changing sign at $a_c$. At $a=a_c$ the blowup changes from collapse with $\alpha(a)>0$ for $a<a_c$ to expanding blowup with $\alpha(a)<0$ and a similarity profile of finite support for $a>a_c$. This change from collapsing to expanding
blowup \cite{LushnikovSilantyevSiegelJNonlinSci2021, HuangQinWangWei2024} is another
second-order transition. For $a > 1$, our simulations suggest that odd solutions exist globally, so the jump from $(\alpha,\beta) = (-1,1)$
at $a = 1$ to $\alpha = \beta = 0$ for $a > 1$ can be interpreted as another first-order
transition.} \label{fig:a_line}

\end{figure}

A summary of the solution behavior in the  different blowup regimes is given in Figure \ref{fig:a_line}.
Subsequently, we elaborate on these solutions and provide details of the numerical approach used to obtain them. We begin by discussing an exact analytical solution, due to Schochet, of the time-evolution equations \eqref{CLM} for
$a=0$ and $\nu=1$, which provides precise information about self-similar blow-up in this special case.  We will connect  Schochet's solution to the solution of \eqref{second_sim1}  in the limit
$a \rightarrow 0^+$, and inviscid blow-up to the limit $a \rightarrow a_d^-$.

\section{Schochet's solution for $a=0$}
\label{sec:Schochet}
Schochet \cite{Schochet} constructed an explicit time-dependent solution to \eqref{CLM} with $a=0$ by analytically continuing the equation to  $x \in \mathbb{C}$.   As noted previously, we set $\nu=1$ without
loss of generality.
The solution consists of two complex-conjugate (c.c.) pairs of poles whose amplitudes and positions evolve in time. Singularity formation occurs when one pair of poles impinges on the real axis.

To describe the solution,
introduce the operator $\mathcal{P}^+$ which projects onto upper analytic function space, i.e., $\mathcal{P}^+ f=f^+$.
Schochet's solution takes the form
\be   \label{Schochet_soln}
\mathcal{P}^+  \omega = \omega^+(x,t)=\frac{1}{2} \left\{\frac{A(t)}{x-x_1(t)} + \frac{B(t)}{[x-x_1(t)]^2} +   \frac{C(t)}{x-x_2(t)} + \frac{D(t)}{[x-x_2(t)]^2} \right\},
\ee
where $x_1(0), x_2(0) \in \mathbb{C}^-$ and $\omega$ is recovered from  $\omega=\omega^++\omega^-= 2Re[\omega^+]$ for $x \in \mathbb{R}$. Here,
\begin{align}
\begin{split}
A(t)&=-K_\pm  i/([x_1(0) - x_2(0)]^2 -\frac{5}{3} K_\pm  t)^{1/2}, \label{A_eqn} \\
B(t)&=-12  i,~~C(t)=-A(t),~~D(t)=B(t),
\end{split}
\end{align}
and $K_\pm=24(3 \pm \sqrt{6})$  \cite{LushnikovSilantyevSiegelJNonlinSci2021} (corrected from \cite{Schochet}). 
Here we follow the notation of
\cite{Schochet,LushnikovSilantyevSiegelJNonlinSci2021}; the pole
amplitudes $A(t)$, $B(t)$, $C(t)$ and $D(t)$ are used only in this
section.
The pole locations evolve according to
\begin{align}
\begin{split}
x_1(t)&=\frac{1}{2} \left[x_1(0)+x_2(0) +\left( \left[x_1(0)-x_2(0) \right]^2- \frac{5}{3} K_\pm  t \right)^{1/2} \right], \label{x1_eqn}\\
x_2(t)&=\frac{1}{2} \left[x_1(0)+x_2(0) -\left( \left[x_1(0)-x_2(0) \right]^2- \frac{5}{3} K_\pm  t \right)^{1/2} \right].
\end{split}
\end{align}
Either choice of  $K_\pm$ is admissible. We assume that  $x_1$ is initially the closest singularity to the real line, i.e., $Im[x_2(0)] \leq Im[x_1(0)]<0$. This is equivalent to taking the branch of the square root in the upper half plane of $\mathbb{C}$.

As long as $x_1(t)$ and $x_2(t)$ remain in the lower half-plane, the real part of \eqref{Schochet_soln} yields a smooth (analytic) solution to \eqref{CLM} for $x \in \mathbb{R}$. However, Schochet showed that  for any initial data  $x_1(0),~x_2(0) \in \mathbb{C}^-$ and either choice of $K_\pm$, the solution blows up in finite time.
The blow-up occurs when the pole in $\mathbb{C}^-$ nearest the real axis—namely $x_1(t)$—reaches the real line.

\subsection{Asymptotically self-similar blow up of Schochet's solution} \label{Schochet_self_similar}


The finite-time singularity in Schochet's solution is asymptotically self-similar, as we now demonstrate (see also \cite{AmbroseLushnikovSiegelSilantyevNonlin2024}). From \eqref{x1_eqn},
the pole  $x_1(t)$ nearest to the real line impinges on the real line with a nonzero imaginary velocity $Im[v_c]:=Im[\dot{x}_1(t_c)] > 0$.
 Therefore,  equations \eqref{Schochet_soln} and  \eqref{A_eqn} imply that in  a real space-time neighborhood of $x=x_1(t_c) :=x_c$ and  $t=t_c$,
\be \label{om_+_sim}
\omega^+ \simeq  \frac{-6 i}{(x-x_c +  v_c \tau)^2} + O(\tau^{-1}),~~\tau=t_c-t,~~v_c \in \mathbb{C}^+.
\ee
This  further  implies that, for $x \in \mathbb{R}$, the solution  $\omega=\omega^++ {\omega}^-$ with $\omega^-=\overline{\omega}^+$, satisfies
\begin{equation} \label{eqn:selfsim}
\omega(x,t) \simeq - \frac{24 \xi_c}{\tau^2} \frac{\xi}{(\xi^2+\xi_c^2)^2} + O(\tau^{-1}),
\end{equation}
where  the similarity variable $\xi$,  parameter $\xi_c>0$, and $\Ree[v_c]$ are given by
\begin{align}
\begin{split} \label{tildev}
\xi &= \frac{x - x_c + \tau\,\Ree[v_c]}{\tau}, \qquad
\xi_c := \Imm[v_c] = -\frac{5K_\pm}{12}\,
  \frac{4(\Imm \Delta_+)^3}{(\Imm[\Delta_-^2])^2 + 4(\Imm \Delta_+)^4}, \\
\Ree[v_c] &= \frac{5K_\pm}{6}\,
  \frac{\Imm[\Delta_-^2]\,\Imm \Delta_+}{(\Imm[\Delta_-^2])^2 + 4(\Imm \Delta_+)^4},
\qquad \Delta_\pm = x_1(0) \pm x_2(0).
\end{split}
\end{align}
The expressions for $\xi_c$ and $\Ree[v_c]$ in \eqref{tildev} follow
from differentiating the first equation in \eqref{x1_eqn} to obtain
$v_c = \dot{x}_1(t_c)$, and simplifying using $\Imm[x_1(t_c)] = 0$.
The asymptotically self-similar singularity formation in Schochet's
solution is described by \eqref{eqn:selfsim} and \eqref{tildev}. These
extend the formulas in \cite{AmbroseLushnikovSiegelSilantyevNonlin2024}
to general complex $v_c$. When $\Imm[\Delta_-^2] = 0$, i.e., when the
initial poles have equal real parts or equal imaginary parts,
$\Ree[v_c] = 0$ and \eqref{tildev} reduces to the formula given there,
\be \label{tildev1}
\xi_c = \frac{5K_\pm}{12\,|\Imm \Delta_+|}.
\ee
Otherwise $\Ree[v_c] \neq 0$, and the singularity does not approach
$x_c$ vertically. Instead,  its real part drifts linearly toward $x_c$ as
$t \to t_c$, and the self-similar profile \eqref{eqn:selfsim} is
centered on this moving point rather than on $x_c$.
Equations \eqref{eqn:selfsim} and \eqref{tildev} show that the leading-order similarity solution and exponents corresponding to Schochet’s solution are
\be \label{fpman1} 
f_S(\xi; \xi_c)= - \frac{24\xi_c\xi}{(\xi^2+\xi_c^2)^2}, \qquad \alpha=1, \quad \beta=2,
\ee
where the subscript $S$ denotes the Schochet similarity solution throughout. Below we omit the second argument in $f_S(\xi; \xi_c)$ for compactness of notation and use either $f_S(\xi)$ or just $f_S$ to denote the solution \e{fpman1}.  We also notice that this solution belongs to the similarity class \e{alphabetaregimeSchochet}.

Equation \eqref{fpman1} can also be obtained by applying the splitting \e{fpm}
together with \e{Hilbert_upper_lower} to equation  \e{similarity_case_2} with $a=0$, which
decouples it into equations for $f^+$ and $f^-$:
\begin{equation}\label{fplussplit}
-i(f^+)^2+f^+_{\xi\xi}=0 \qquad \text{and} \qquad i(f^-)^2+f^-_{\xi\xi}=0.
\end{equation}
Both equations have general solutions expressed through the Weierstrass
elliptic function $\wp(\xi)$. However, $f^+$ and $f^-$ must be analytic in
the upper and lower complex half-planes $\C^+$ and $\C^-$, respectively.
The double periodicity of $\wp(\xi)$ in the complex $\xi$-plane, with double
poles on a periodic lattice, places poles in both $\C^+$ and $\C^-$,
violating this analyticity requirement. The only exception is the
degenerate limit in which both periods tend to infinity, reducing $\wp(\xi)$
to a second-order pole:
\begin{equation}\label{fpluspole}
f_S^+=\frac{-6i}{(\xi+i\xi_c)^2} \qquad \text{and} \qquad
f_S^-=\frac{6i}{(\xi-i\bar{\xi}_c)^2},
\end{equation}
where the complex constant $\xi_c$ is chosen so that $\operatorname{Im}(i\xi_c)>0$,
ensuring that $f_S^+$ is analytic in $\C^+$. The function $f_S^-$ is then
determined by the condition $f(\xi)\in\R$ for $\xi\in\R$ together with \e{fpm}.
Requiring $f(\xi)$ to be odd, \e{fpm} and \e{fpluspole} immediately imply
that $\xi_c\in\R$ and $f_S = f_S^+ + f_S^-$ is given by \e{fpman1}.

Equation \ \e{Hilbert_upper_lower} and the second equation of \eqref{sim_soln_f}, which holds in all the scaling regimes,   further   imply that 
\begin{equation}\label{gpman0}
g_\xi=-i(f^+-f^-)
\end{equation}
so that  from \eqref{fpluspole} 
\begin{equation}\label{gpman1}
(g_{S})_{\xi}=\frac{-12 (\xi^2-\xi_c^2)}{(\xi^2+\xi_c^2)^2}.
\end{equation}
Integrating \e{gpman1} with the condition $g_S \to 0$ as $|\xi|\to\infty$ gives
\begin{equation}\label{gpman2}
g_S(\xi; \xi_c) = \frac{12\,\xi}{\xi^2+\xi_c^2}.
\end{equation}

Equations \e{fpman1} and \e{gpman2} describe the profile of the
Schochet solution, which belongs to the similarity class
\eqref{alphabetaregimeSchochet}. This profile also arises as the
$a\to0^+$ limit of the viscous similarity regime
\eqref{alphabetaregimeviscous}, satisfying
\e{Schochet_similarity_ODE}. The next section analyzes this limit, as well as the limit $a \rightarrow a_d$ at the
right endpoint of the viscous similarity regime.

\section{Viscous similarity solution for $0<a < a_d$}
\label{sec:Viscoussimilaritysolution}

We consider  \e{sim_soln_f} in the viscous regime
\e{alphabetaregimeviscous}. In Section
\ref{sec:viscous_regime_numerics} we compute numerical solutions to
\e{sim_soln_f} over the whole range $0<a < a_d$ and show that
generic initial conditions converge to the self-similar profile for
each value of $a$. These profiles exhibit a secondary self-similarity
in the limits $a \to 0^+$ and $a \to a_d^-$, which we analyze
analytically in the remainder of this section.

\subsection{First order phase transition between the self-similar blow up from  Schochet’s solution at $a=0$ and  the dissipative collapse at $a> 0$ 
}

\label{sec:Asymptoticsimilaritysolutionall1}

For $0 < a \ll 1$, the time-dependent simulations of Section~\ref{sec:Numericalresults}
show that the solution during collapse converges in the inner region
$|\xi| \lesssim a^{1/3}$ to a rescaled Schochet profile \e{fpman1},
which satisfies equation~\eqref{Schochet_similarity_ODE}. Unlike
\e{sim_soln_f}, equation~\e{Schochet_similarity_ODE} admits a rescaling
symmetry: it is invariant under a simultaneous rescaling of the
amplitude of $f$ and the variable $\xi$. The additional terms present
in \e{sim_soln_f} but absent from \e{Schochet_similarity_ODE} break
this symmetry and select a particular scaling.

We exploit the rescaling invariance of  \e{Schochet_similarity_ODE}
by introducing the rescaled variables
\begin{equation}\label{Fydef}
y=\frac{\xi}{\xi_c}, \qquad f=\frac{1}{\xi_c^2}F(y), \qquad g=\frac{1}{\xi_c}G(y),
\end{equation}
under which \e{sim_soln_f} becomes
\begin{equation}\label{Feqdef}
F\mathcal{H}F + F_{yy} = \xi_c^2\Big(F+\tfrac12 yF_y\Big) + a\,GF_y.
\end{equation}
(This rescaling will turn out to be equivalent to \e{a_rescale} with \e{pq}.)
The left-hand side corresponds to \e{Schochet_similarity_ODE} and is
invariant under the rescaling, while the right-hand side depends on
$\xi_c$ and $a$. In these variables, Eqs.~\e{fpman1} and \e{gpman1}
become
\begin{equation}\label{Fpman1}
F_S = \frac{-24\,y}{(y^2+1)^2}, \qquad (G_S)_y = \frac{-12\,(y^2-1)}{(y^2+1)^2}.
\end{equation}

We use matched asymptotic expansions (see e.g. \cite{Lagerstrom1988} for a general review as well as \cite{DejakLushnikovOvchinnikovSigalPhysD2012} for a rigorous justification of the method) to solve
\e{Feqdef} when $0 < a \ll 1$, for which $0 < \xi_c \ll 1$.
The analysis  involves an inner expansion for $|\xi| \ll 1$ and an
outer expansion for $|\xi| \gg \xi_c$; matching in the overlap region
$\xi_c \ll |\xi| \ll 1$ will allow us to determine
\begin{align}\label{xiadef}
\xi_c &= \mu_0^{-1/3}a^{1/3}\left[1-\frac{\kappa_1}{3\kappa_0}\,\mu_0^{-1/3}a^{1/3}+O(a^{2/3})\right]=2.5019143998\ldots \,a^{1/3}+0.6039\,a^{2/3}+O(a), \nonumber\\
\mu_0&:=\lim_{a\to0^+}\frac{a}{\xi_c^3}=\frac{16}{45\pi^{3/2}},\qquad \mu_0^{-1/3}=\frac{45^{1/3}\pi^{1/2}}{2^{4/3}}=2.5019143998\ldots,
\end{align}
where 
\begin{equation}\label{kappa0def}
\kappa_0=8/(15\sqrt{\pi})
\end{equation}
 and $\kappa_1/\kappa_0=-0.2894333735\ldots$ (see \e{kappa1def} below)
are connection coefficients of the outer problem.
In particular, \e{kappa0def} is determined in \e{Phi0large} to connect the leading order asymptotics of the outer solution between $\xi\to 0$ and $\xi\to \infty$  (see also more explanation of its meaning in the paragraph following \e{Phi0large}) while $\kappa_1$ follows from the next order correction to that asymptotic in \e{kappa1def}.
The leading term of \e{xiadef} determines the
similarity exponents $\lambda=1/3$ and $\eta=-2/3$ in \e{a_rescale},
while the second term gives the first correction, of relative order
$a^{1/3}$.

{\it Why the transition at $a=0$ is analogous to a first-order phase
transition.} Equation~\e{xiadef} explains the discontinuity of the
similarity exponents at $a=0$: for any $a>0$, blowup belongs to the
viscous class \e{alphabetaregimeviscous} with $\alpha=1/2$, $\beta=1$,
while at $a=0$ it belongs to the Schochet class
\e{alphabetaregimeSchochet} with $\alpha=1$, $\beta=2$. In the
variables of \e{alphabetaregimeviscous}, the solution for $0<a\ll1$
consists of a Schochet core of width $\xi_c \propto a^{1/3}$ and
amplitude $\propto \xi_c^{-2} \propto a^{-2/3}$, matched to the outer
tail $f \simeq C/\xi^2$ (see \e{asymptotics}) with $C \propto \xi_c$. As $a\to0^+$, the
core width vanishes and the amplitude diverges, so the family of
viscous similarity profiles has no regular limit at $a=0$ and cannot be
continued to the Schochet solution within the same similarity class.
The underlying reason is the exact moment identity \e{Cmoment} derived
in Section~\ref{sec:Matching}: a viscous similarity solution must carry
a nonzero flux $C \neq 0$ into its far-field tail, and this flux is
supplied entirely by the transport term, $C = a\int gf\,d\xi$, so that
no viscous similarity solution of finite width exists at $a=0$. The
order parameter $\alpha$ therefore jumps from $1/2$ to $1$ at $a=0$,
analogous to a first-order phase transition. This contrasts with the
second-order transition at $a=a_d$ discussed in
Section~\ref{sec:Second-order-phase-transition}, where the viscous and
inviscid profiles coincide and $\alpha$ varies continuously.

The same scaling also predicts the time at which a solution of \e{CLM} with $0<a\ll1$ crosses over from the Schochet regime to the viscous regime. In physical variables, the core of the viscous similarity solution \e{self-similar} with $\alpha=1/2$, $\beta=1$ has the width $x\sim\xi_c\tau^{1/2}$ and the amplitude $\omega\sim\xi_c^{-2}\tau^{-1}$, while the Schochet solution \e{fpman1} has the width $x\sim\tau$ and the amplitude $\omega\sim\tau^{-2}$, up to factors of order one. Both the widths and the amplitudes coincide at $\tau\sim\xi_c^2\propto a^{2/3}$. Thus the crossover from the Schochet scaling to the viscous scaling occurs at $t_c-t\propto a^{2/3}$, in agreement with the dependence $t_c^{Schochet}-t_{transition}(a)\propto a^{2/3}$ observed in the time-dependent simulations of Fig.\ \ref{tc_vs_a_fig} below.

\subsubsection{Inner expansion } \label{sec:Inner}

An inner expansion of  \e{Feqdef} implies that right-hand side is a small correction to the left-hand side. Thus at the leading order the solution is given by \e{fpman1} and \e{Fydef} which sets right-hand side to zero at that order. Then we look for a solution as a perturbation series in powers of small $\xi_c$ as 
\begin{equation}\label{Fpman1correction2}
F=\frac{-24 y}{(y^2+1)^2}+
\sum\limits_{j=1}^\infty\xi_c^{j}F_{j}(y)
\end{equation}
such that some integer power $n$ of $\xi_c$ scales as $a$, i.e. $a\propto \xi_c^n.$ 
A naive balance between two terms in the right-hand side \e{Feqdef} would imply $\xi_c^2\propto a,$ i.e. $n=2$. However, the analysis detailed in Appendix \eqref{sec:xic2scaling} reveals that such balance is impossible because  the term $F+\tfrac12 yF_y$ in the right-hand side of \e{Feqdef} corresponds to the zero mode of the linearization operator  
\begin{equation}\label{Llinearizationdef}
{\mathcal L}\varphi := \varphi''+\varphi\,\mH F_S + F_S\,\mH\varphi.
\end{equation}
of  \e{Feqdef} with respect to the solution \e{fpman1} and \e{Fydef}.

Because the case $n=2$ fails, we now consider a case $n=3$ which is also consistent with  \e{xiadef}. Applying the projector ${\mathcal P}^+$ \e{Projectorplusdef} together with \e{Hilbert_upper_lower} to  \e{Feqdef} results in  
\begin{equation}\label{Fpluseqdef}
-i(F^+)^2 + F^+_{yy} = \xi_c^2\Big(F^++\tfrac12 yF^+_y\Big) + a\,{\mathcal P}^+\left (GF_y\right ).
\end{equation}
Equation \e{Fpluseqdef} is decoupled for $F^+={\mathcal P}^+F$ from $F^-={\mathcal P}^-F$ and is reduced to ordinary differential equation (ODE) if we neglect the term $ a\,{\mathcal P}^+\left (GF_y\right )\propto \xi_c^3$, i.e.  for orders $\xi_c^j, \ j=0,1,2$.  The expansion \e{Fpman1correction2} is replaced by
\begin{equation}\label{Fpan1correction2}
F^+=\frac{-6i}{(y+i )^2}+
\sum\limits_{j=1}^\infty\xi_c^{j}F^+_{j}(y),
\end{equation}
where we used \e{fpluspole}. The linearization operator \e{Llinearizationdef} is replaced by a differential linear operator
\begin{equation}\label{Lpluslinearizationdef}
{\mathcal L}^+\varphi := \varphi''-\frac{12}{(y+i )^2}\varphi.
\end{equation}

Plugging  \e{Fpan1correction2} into \e{Fpluseqdef} and collecting terms of the order $\xi_c$ results in the linearized homogeneous equation 
\begin{equation}\label{Llinearization2}
{\mathcal L}^+\varphi =0
\end{equation}
for $\varphi=F^+_1(y)$. A general solution of the homogeneous linear ODE \e{Llinearization2} is a linear combination $c_1 F^+_{1,1}(y)+c_2 F^+_{1,2}(y)$ of two exact solutions 
\begin{equation}\label{Fplus1p1def}
F^+_{1,1}(y):=  \frac{1}{(y+i )^3}
\end{equation}
 and  
\begin{equation}\label{Fplus1p2def}
F^+_{1,2}(y):=  {(y+i )^4}.
\end{equation}
 We set $c_2=0$ to avoid a growing solution. Also $F^+_{1,1}(y)$ corresponds to a trivial rescaling $\xi_c\to \xi_c+\delta \xi_c$ for the solution \e{fpluspole} and is obtained by a differentiation of \e{fpluspole} over $\xi_c$. We thus set $c_1=0$ to fix the definition of $\xi_c$ as
\begin{equation}\label{xicdef}
 f'_S(\xi)|_{\xi=0}=-\frac{24}{\xi_c^3}=f'(\xi)|_{\xi=0}.
\end{equation}
i.e. 
\begin{equation}\label{xicdef2}
\xi_c=\frac{3^{1/3}2}{(-f'(\xi)|_{\xi=0})^{1/3}},
\end{equation}
 where the principal root of $(\ldots)^{1/3}$ is assumed, $f(\xi)$ is an odd solution of  \e{sim_soln_f} with $f(\xi)\to 0$ as $\xi\to \pm \infty.$ Eqs.  \e{Fpman1correction2} and \e{xicdef} imply that 
\begin{equation}\label{Fder0}
F_j'(y)|_{y=0}=0
\end{equation}
 for all positive $j.$ 

Plugging  \e{Fpan1correction2} into \e{Fpluseqdef}, using the definition \e{Fpman1} and collecting terms of the order $\xi_c^2$ and taking into account that $F_1(y)\equiv 0$ results in the linear nonhomogeneous equation 
\begin{equation}\label{Llinearization2nonhomogeneou2}
{\mathcal L}^+F_2^+(y) =F_S^++\tfrac12 y(F_S^+)_y=\frac{6}{(y+i)^3}.
\end{equation}
Solving  \e{Llinearization2nonhomogeneou2} by variation of parameters for two homogenous solutions \e{Fplus1p1def}, \e{Fplus1p2def}, removing a growing term $\propto$ \e{Fplus1p2def} and using the condition \e{Fder0} results in 
\begin{equation}\label{F2an}
F_2^+(y) =-\frac{3}{5(y+i)}-\frac{1}{5(y+i)^3}.
\end{equation}

For terms of the order $\xi_c^3$ one has to take into account  the term $a\,{\mathcal P}^+\left (GF_y\right )$ in the right-hand side of  \e{Fpluseqdef} with $G$ and $F$ replaced by   $G_S$ and $F_S$, respectively. It gives a nonhomogeneous ODE
\begin{equation}\label{Llinearization2nonhomogeneou3}
{\mathcal L}^+F_3^+(y) =\frac{a}{\xi_c^3}\,{\mathcal P}^+\left (G_S(F_S)_y\right ).
\end{equation}
 A partial fraction gives that 
\begin{equation}\label{aGFx}
G_S(F_S)_y=\frac{72 i}{(y+i)^4}-\frac{36}{(y+i)^3}+\frac{18 i}{(y+i)^2}+c.c. 
\end{equation}
Thus applying the projector ${\mathcal P}^+$ is straightforward resulting in
\begin{equation}\label{aPGFx}
\frac{a}{\xi_c^3}{\mathcal P}^+\left (G_S(F_S)_y\right )=\frac{a}{\xi_c^3}\left [\frac{72 i}{(y+i)^4}-\frac{36}{(y+i)^3}+\frac{18 i}{(y+i)^2}\right ].
\end{equation}
Solving  \e{Llinearization2nonhomogeneou3} by variation of parameters for two homogenous solutions \e{Fplus1p1def}, \e{Fplus1p2def}, removing a growing term $\propto$ \e{Fplus1p2def} and using the condition \e{Fder0} results in 
\begin{equation}\label{F3an}
F_3^+(y) =\frac{a}{\xi_c^3}\left [-\frac{3 i}{2}+\frac{18}{5(y+i)}-\frac{12i}{(y+i)^2}-\frac{34}{5(y+i)^3}\right ].
\end{equation}

{\it Remark 1}: One can replace the condition \e{Fder0} by the requirement that the terms $\propto (y+i)^{-3}$ be absent in \e{F2an} and \e{F3an}, by absorbing these terms into the definition of $\xi_c$ through the rescaling mode \e{Fplus1p1def}. This would change $\xi_c$ by relative corrections of the orders $\xi_c^2\propto a^{2/3}$ and $\xi_c^3\propto a$. However, the definition \e{xicdef2} is the most convenient one for a direct extraction of $\xi_c$ from simulations, while the alternative definition would require choosing $\xi_c$ numerically such that the terms $\propto (y+i)^{-3}$ are absent in the Laurent series of $f$ at $\xi=-i\xi_c$.

\begin{figure}[ht]
\center
\hspace{-.3in}
\includegraphics[width=.995\textwidth]{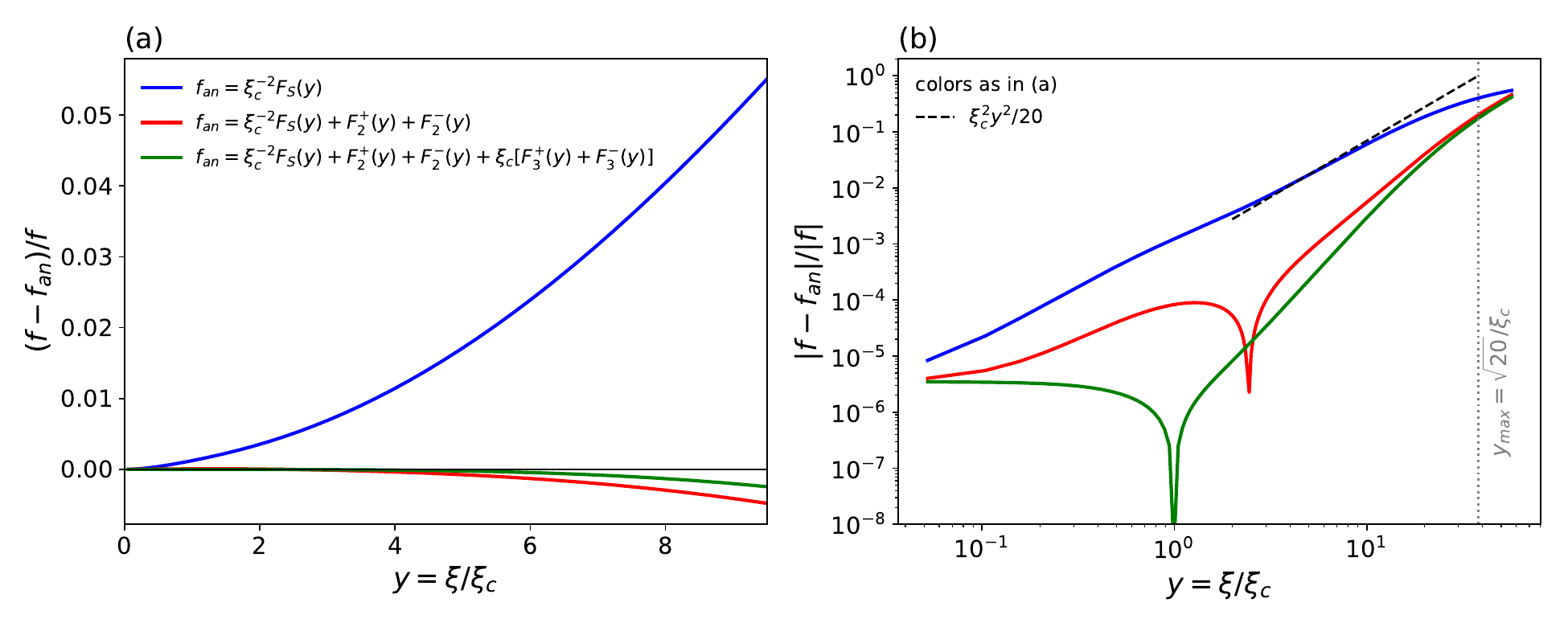}
\caption{Relative error between the numerical solution $f$ of  \e{sim_soln_f} for $a=10^{-4}$ and the inner approximations $f_{an}$ versus $y=\xi/\xi_c$, with $\xi_c=0.1175854169\ldots$ from  \e{xicdef2} and a numerical solution of Section \ref{sec:Numericalresults}. Blue line: $f_{an}=f_S(\xi)=
\xi_c^{-2}F_S(y)$. Red line: $f_{an}=\xi_c^{-2}F_S(y)+F_2^+(y)+F_2^-(y)$. Green line: $f_{an}=\xi_c^{-2}F_S(y)+F_2^+(y)+F_2^-(y)+\xi_c[F_3^+(y)+F_3^-(y)]$, see Eqs. \e{Fpman1}, \e{F2an} and \e{F3an}. (a) Linear scale. (b) $|(f-f_{an})/f|$ on log-log scale; the dashed line is the predicted leading order relative error $(f-\xi_c^{-2}F_S)/f\simeq 
(F_2^+(y)+F_2^-(y))/(\xi_c^{-2}F_S)\simeq\xi_c^2y^2/20$  of $\xi_c^{-2}F_S$ for $\xi_c \ll y\lesssim y_{max}$, and the dotted line marks $y_{max}=\sqrt{20}/\xi_c$. The sharp dips are sign changes of the error.}
\label{fig:finnerrelative}
\end{figure}

\begin{figure}[ht]
\center
\includegraphics[width=.995\textwidth]{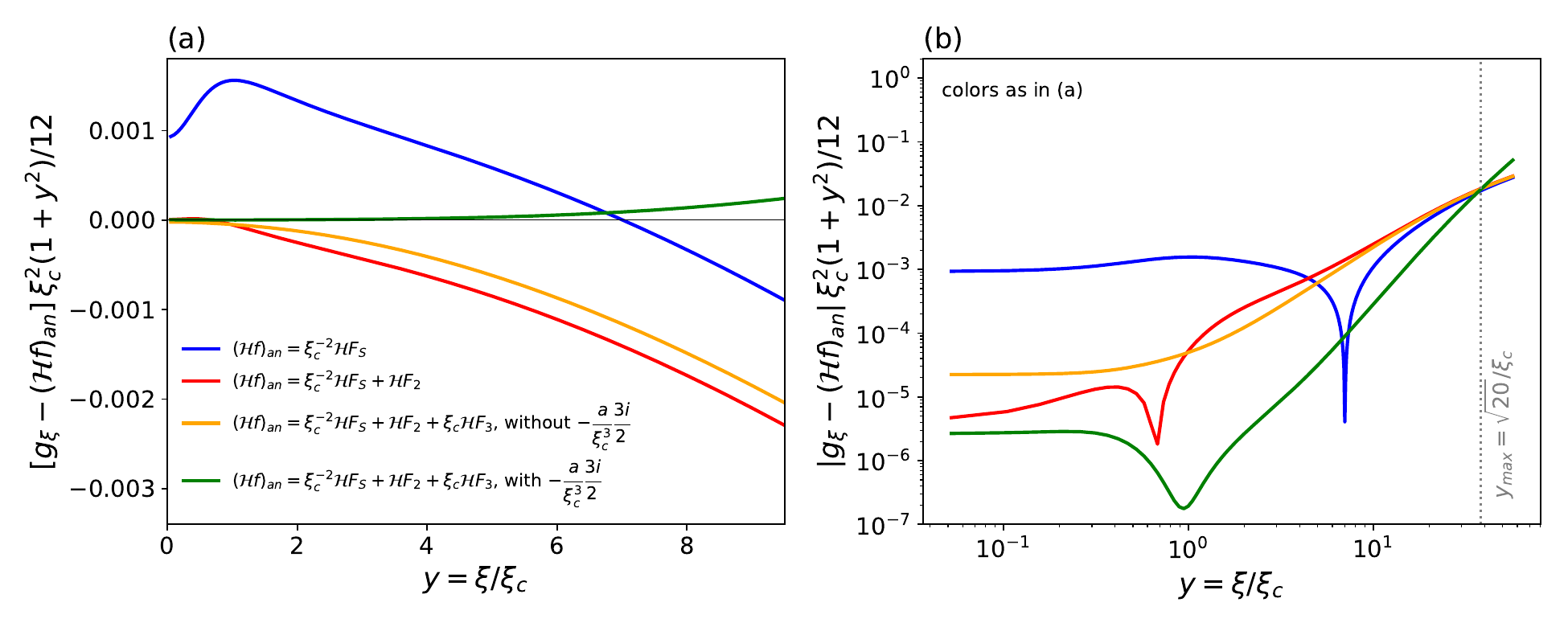}
\caption{Error of the inner approximations $({\mathcal H}f)_{an}$ of $g_\xi={\mathcal H}f$ for $a=10^{-4}$ versus $y=\xi/\xi_c$, normalized by $12\xi_c^{-2}/(1+y^2)$, with $\xi_c$ from  \e{xicdef2} and ${\mathcal H}F_j=-i(F_j^+-F_j^-)$. The approximations are listed in the legend; orange and green differ only by omitting or retaining the constant term $-\frac{a}{\xi_c^3}\frac{3i}{2}$ of $F_3^+$ in \e{F3an}. (a) Linear scale. (b) Absolute value of the normalized error on log-log scale; the dotted vertical line marks $y_{max}=\sqrt{20}/\xi_c$. The sharp dips are sign changes of the error.}
\label{fig:gxiinnerrelative}
\end{figure}

{\it Remark 2}: The perturbative expansion \e{Fpman1correction2} is not uniformly valid in $y$. 
 It thus should be used only for
  $|y|\lesssim y_{max}$, where $y_{max}$ is estimated from the balance of successive terms of the expansion.
   Comparing $|F_S|\simeq 24/y^3$ from \e{Fpman1} with $\xi_c^2[F_2^+(y)+F_2^-(y)]\simeq 6\xi_c^2/(5y)$ from \e{F2an} for $y\gg1$, we find that the ratio of these terms is $\xi_c^2y^2/20$, so these two terms balance at $y_{max}\simeq 20^{1/2}/\xi_c$, i.e. at $\xi\simeq\sqrt{20}=O(1)$. This is the scale of the outer region of Section \ref{sec:Outer}. Note that $F_3$ does not affect $y_{max}$ because the ratio $\xi_c^3F_3/(\xi_c^2F_2)$ is $O(a/\xi_c^2)$ uniformly in $y$, tending to $-6a/\xi_c^2$ for $y\gg1$, because both $F_2$ and $F_3$ decay as $1/y$. Fig.\  \ref{fig:finnerrelative} shows the relative error between the numerical solution $f$ and the successive inner approximations $\xi_c^{-2}F_S(y)$, $\xi_c^{-2}F_S(y)+F_2^+(y)+F_2^-(y)$ and $\xi_c^{-2}F_S(y)+F_2^+(y)+F_2^-(y)+\xi_c[F_3^+(y)+F_3^-(y)]$ for $a=10^{-4}$. Each successive approximation reduces the error, with excellent agreement for $|y|\lesssim y_{max}/4$; the leading error follows the prediction $\xi_c^2y^2/20$. Fig.\ \ref{fig:gxiinnerrelative} shows the same comparison for $g_\xi={\mathcal H}f$.

{\it Remark 3}: The constant term $-\frac{a}{\xi_c^3}\frac{3 i}{2}$ in \e{F3an} requires care. Since $F_3^-(y)=\overline{F_3^+(y)}$ for $y\in\R$, it cancels in the real-valued term $F_3=F_3^++F_3^-$ of the series \e{Fpman1correction2}, i.e. it does not contribute to $f$. It does not cancel, however, in the Hilbert transform computed from \e{gpman0} term by term,
\begin{equation}\label{HF3const}
-i\left(F_3^+-F_3^-\right)\to-3\mu \quad \text{as}\quad |y|\to\infty, \qquad \mu:=\frac{a}{\xi_c^3}.
\end{equation}
A nonzero constant cannot be split into parts $F^\pm$ that are analytic in $\C^\pm$ and decay at infinity, while the Hilbert transform of the inner function $F_3$ itself, which decays as $|y|\to\infty$, vanishes at infinity. It equals ${\mathcal H}F_3=-i(F_3^+-F_3^-)+3\mu$, where the constant $+3\mu$ removes the contribution of $F_3^+\to-\frac{3i\mu}{2}$. If this ${\mathcal H}F_3$ is used in the equation of the order $\xi_c^3$, then the real-valued $F_3$ fails to satisfy it as
\begin{equation}\label{F3residual}
{\mathcal L}F_3-\mu\, G_S(F_S)_y=3\mu F_S \neq 0,
\end{equation}
where ${\mathcal L}$ is given by \e{Llinearizationdef}. Moreover, no solution of this equation exists that decays at infinity because in terms of $F_3^+$ the residual \e{F3residual} corresponds to the forcing $\propto (y+i)^{-2}$ in \e{aPGFx}, whose only particular solution of ${\mathcal L}^+\varphi=c\,(y+i)^{-2}$ is the constant $\varphi=-c/12$, while the homogeneous solutions \e{Fplus1p1def}, \e{Fplus1p2def} cannot cancel a constant. The residual \e{F3residual} has the form $F_S\times\text{const}$, i.e. it is removed if ${\mathcal H}f$ in the inner region contains, in addition to the Hilbert transform of the inner function, a constant contribution
\begin{equation}\label{Hfconst}
{\mathcal H}f=\xi_c^{-2}\,{\mathcal H}\!\left[F_S+\xi_c^2F_2+\xi_c^3F_3\right]-3\mu\,\xi_c+O(\xi_c^2),\qquad |\xi|\ll1,
\end{equation}
where ${\mathcal H}[\ldots]$ denotes the Hilbert transform of the inner function, which decays at infinity. The constant $-3\mu\,\xi_c=-3a/\xi_c^2$ equals $-3\mu\,\xi_c^3$ in the units of \e{Feqdef}, and it cancels the residual \e{F3residual}. Such a contribution cannot be generated within the inner region. It is supplied by the outer solution $f=O(\xi_c)$ at $\xi=O(1)$, which produces, through the Hilbert transform \e{Hilbert2}, a contribution to ${\mathcal H}f$ that is nearly constant on the inner scale $|\xi|\ll1$. Therefore  \e{Fpluseqdef} holds as written, with ${\mathcal H}F_j=-i(F_j^+-F_j^-)$ applied term by term to all terms, including constants, namely by \e{HF3const}, this formal rule gives exactly the sum of the Hilbert transform of the inner function and the outer contribution in \e{Hfconst}. In other words, the ambiguity of the Hilbert transform with respect to constants (its zero mode) for functions which do not decay as $|y|\to\infty$ is resolved by the solvability of the inner equations, and its value is fixed by the outer solution. This effect is a consequence of the nonlocality of  \e{Feqdef} through the Hilbert transform. In Section \ref{sec:Matching} we show that the outer solution yields precisely the constant in \e{Hfconst}, with $\mu\to\mu_0=16/(45\pi^{3/2})$ from \e{xiadef} as $a\to0^+$. Conversely, since the outer contribution to ${\mathcal H}f$ is computed independently of $\mu$, the condition \e{Hfconst} provides an independent derivation of the selection law \e{xiadef}. The numerical solution confirms the formal rule that retaining the constant reduces the error of $g_\xi={\mathcal H}f$ by one to two orders of magnitude as shown in Fig.\ \ref{fig:gxiinnerrelative} for $a=10^{-4}$, while omitting it gives no significant improvement compared with the approximation truncated at $F_2$. Note that neither the selection law \e{xiadef} nor its first correction of the order $a^{1/3}$ depends on $F_3$ because the term $\propto a$ in \e{Fpluseqdef} affects $\xi_c$ only at the relative order $\xi_c^3\propto a$. Beyond the order $\xi_c^3$ the inner terms $F_j$ do not decay at infinity (e.g., $F_4\propto y$ for $y\gg1$), and the same rule applies at each order; for the matching performed below, the terms found above are sufficient.

\subsubsection{Outer expansion $|\xi|\gg \xi_c$} \label{sec:Outer}

The outer expansion is defined for $\xi=O(1)$, with its domain of validity $|\xi|\gg\xi_c$ overlapping the inner domain $|\xi|\ll1$ in $\xi_c\ll|\xi|\ll1$. For the outer problem we use  \e{sim_soln_f} without any projections. In the outer region $f=O(\xi_c)$ is small, while $\mH f=O(1)$ is not because the Hilbert transform is dominated by the inner (core) region. Thus the nonlinearity $f\mH f$ in   \e{sim_soln_f} remains important but we bypass that difficulty by using multipole expansion to evaluate explicitly the nonlocal $\mH f$ term qualitatively similar to the treatment of the nonlocal term for the collapse in elliptic-elliptic Davey--Stewartson equation \cite{Lushnikov2021NewtonInstitute}.  Since $\int_{-\infty}^\infty f(\xi)\,d\xi=0$ for odd $f$, the definition \e{Hilbert} gives
\be \label{Hilbert2}
\mH f(\xi)=\frac{1}{\pi} PV \int_{-\infty}^\infty \frac{f(\xi')}{\xi-\xi'}\, d\xi'=\frac{1}{\pi \xi} PV \int_{-\infty}^\infty \frac{(\xi-\xi'+\xi')f(\xi')}{\xi-\xi'}\, d \xi'=\frac{1}{\xi}\mH [\xi' f(\xi')](\xi).
\ee
For $|\xi|\gg\xi_c$ the leading contribution comes from the first moment of the Schochet solution core,
\be \label{Hilbert3}
\mH f(\xi)\simeq \frac{1}{\pi \xi^2} \int_{-\infty}^\infty \xi'f_S(\xi')\, d\xi'=-\frac{12}{\xi^2},
\ee
because $\int_{-\infty}^\infty \xi f_S(\xi)\,d\xi=-12\pi$ for any $\xi_c$, see \e{fpman1}. The same result follows from $\mH f_S=(g_S)_\xi$ in \e{gpman1} for $\xi\gg\xi_c$. Note that the first moment of $f_S$ is invariant under the rescaling \e{Fydef}; this is why the potential \e{Hilbert3} is independent of $\xi_c$.

We look for the outer solution in the form
\be \label{outer_ansatz}
f=-24\,\xi_c\left[\Phi_0(\xi)+\xi_c\Phi_1(\xi)+O(\xi_c^2)\right],
\ee
where the factor $-24\xi_c$ is chosen to match the tail $f_S\simeq-24\xi_c/\xi^3$ of the Schochet core \e{fpman1} for $|\xi|\gg\xi_c$ (i.e. the matching to the inner solution \e{Fpman1correction2} in the limit $\xi_c\ll |\xi|\ll 1$ with the Schochet solution  being the leading order term of that inner solution). The term $a g f_\xi$ in \e{sim_soln_f} is $O(a\xi_c)=O(\xi_c^4)$ in the outer region and can be neglected at the orders considered here. Substituting \e{outer_ansatz} and \e{Hilbert3} into \e{sim_soln_f} gives at leading order the parameter-free linear equation
\be \label{Phi0eq}
\Phi_0''-\frac{\xi}{2}\Phi_0'-\left(1+\frac{12}{\xi^2}\right)\Phi_0=0,
\ee
with the matching condition $\Phi_0\simeq\xi^{-3}$ for $\xi\to0$  with the Schochet solution core \e{fpman1}  and the decay condition $\Phi_0\to0$ for $\xi\to\pm\infty$. Equation \e{Phi0eq} has the elementary solution 
\be \label{Phi0solelementary}
\Phi_{0,elementary}=e^{\xi^2/4}(\xi^4-12\xi^2+60)/(60\xi^3),
\ee
 which grows as $\xi\to\pm\infty$, and the solution decaying as $\xi\to+\infty$,
\be \label{Phi0sol}
\Phi_0(\xi)=\frac{\xi^4-12\xi^2+60}{60\,\xi^3}\,e^{\xi^2/4}\,\mathrm{erfc}\!\left(\frac{\xi}{2}\right)+\frac{30-\xi^2}{30\sqrt{\pi}\,\xi^2},
\ee
normalized to the unit coefficient of $\xi^{-3}$.\footnote{Equivalently, $\Phi_0=\frac{16}{15\sqrt{\pi}}\,\xi^{-3}U\!\left(-\frac12,-\frac52,\frac{\xi^2}{4}\right)$, where $U$ is the Kummer function; the solution reduces to $\mathrm{erfc}$ because $-\frac12-(-\frac52)$ is an integer.}
Equation \e{Phi0sol} gives $\Phi_0$ for $\xi>0$. For $\xi<0$ the outer solution is the odd extension $\Phi_0(\xi)=-\Phi_0(-\xi)$, which follows from the oddness of the inner solution. Since the outer expansion is not valid for $|\xi|\lesssim\xi_c$, its branches for $\xi>0$ and $\xi<0$ are connected only through the inner solution \e{Fpman1correction2}, which is odd in $y$, as is $f$: $F_S$ in \e{Fpman1} and the corrections $F_2=F_2^++F_2^-$ and $F_3=F_3^++F_3^-$ from \e{F2an} and \e{F3an} are odd functions of $y$. In particular, the tail $\xi_c^{-2}F_S\simeq-24\xi_c\,\xi^{-3}$ holds on both sides of the core, so that the matching condition $\Phi_0\simeq\xi^{-3}$ applies also for $\xi\to0^-$. Equation \e{Phi0eq} is invariant under $\xi\to-\xi$, hence $-\Phi_0(-\xi)$ is a solution for $\xi<0$, which satisfies this matching condition and decays as $\xi\to-\infty$. It is the outer solution for $\xi<0$ because the solution of \e{Phi0eq} decaying as $\xi\to-\infty$ is unique up to a constant factor, and this factor is fixed by the matching condition. By contrast, the analytic continuation of \e{Phi0sol} to $\xi<0$ also behaves as $\xi^{-3}$ for $\xi\to0^-$, but grows as $\xi e^{\xi^2/4}/30$ for $\xi\to-\infty$ by \e{erfcasympt}. The odd extension equals this continuation plus $\frac{2}{1575\sqrt\pi}\,h_2(\xi)$, where the solution $h_2$ of \e{Phi0eq}, given in \e{h2def} below, is regular at $\xi=0$. The same argument applies at the higher orders of the outer expansion, so that the outer solution \e{outer_ansatz} is odd. With this extension, $\Phi_0$ has the asymptotics
\begin{align}
\Phi_0(\xi)&=\frac{1}{\xi^{3}}+\frac{1}{20\,\xi}-\frac{\xi}{480}+O(\xi^3), && \xi\to0, \label{Phi0small}\\
\Phi_0(\xi)&=\frac{\kappa_0\,\mathrm{sgn}\,\xi}{\xi^{2}}\left(1+\frac{6}{\xi^{2}}+O(\xi^{-4})\right), && |\xi|\to\infty, \label{Phi0large}
\end{align}
where we used the expansions \e{erfcasympt} for $\xi>0$ which results in the value of connection coefficient $\kappa_0$ which is given by \e{kappa0def}.

The amplitudes of the leading terms $\xi^{-3}$ in \e{Phi0small} and $\kappa_0\xi^{-2}$ in \e{Phi0large}
are related only through the global solution of \e{Phi0eq} on $0<\xi<\infty$ that decays at infinity. 
We therefore call $\kappa_0$ the connection coefficient between the two asymptotics.
The value of $\kappa_0$ together with \e{outer_ansatz} determines the amplitude $C\simeq-24\kappa_0\xi_c$ of the far-field tail $f\simeq C/\xi^2$ (see  \e{asymptotics}) in terms of the core width $\xi_c$, which is the key ingredient of the selection law in Section \ref{sec:Matching}.

{\it First outer correction.} The next correction to the leading order approximation \e{Hilbert3} is the Hilbert transform of the outer solution itself. Writing $f=f_S+(f-f_S)$ with $f-f_S\simeq-24\xi_c(\Phi_0-\xi^{-3})$ in the outer region and using \e{Hilbert2}, we obtain
\begin{align} \label{V1def}
\mH f&=-\frac{12}{\xi^2}+\xi_c V_1(\xi)+O(\xi_c^2), \nonumber \\ V_1(\xi):&=-\frac{24}{\xi}\,\mH\!\left[\psi\right](\xi) =-\frac{48}{\pi}\,PV\!\!\int_0^\infty
\frac{\psi(s)}{\xi^2-s^2}\,ds,\qquad \psi(s):=s\Phi_0(s)-s^{-2},
\end{align}
where $\psi$ is even because $\Phi_0$ is odd. Here the exact $\mH f_S=(g_S)_\xi=-12/\xi^2+O(\xi_c^2/\xi^4)$ and the contribution of the inner corrections $F_2,F_3$ from section \eqref{sec:Inner} to $\mH f$ in the outer region are $O(\xi_c^2)$. Substituting \e{V1def} together with \e{outer_ansatz} and \e{Phi0eq}  into \e{sim_soln_f} gives the nonhomogeneous linear equation for $\Phi_1$,
\be \label{Phi1eq}
\Phi_1''-\frac{\xi}{2}\Phi_1'-\left(1+\frac{12}{\xi^2}\right)\Phi_1=-V_1(\xi)\Phi_0(\xi).
\ee
Its solution must decay as $\xi\to+\infty$ and must not contain the term $\propto\xi^{-3}$ as $\xi\to0$, because the amplitude of that term is fixed by the definition \e{xicdef2} of $\xi_c$, see the discussion after \e{kappa1def}. We solve \e{Phi1eq} by variation of parameters. For that we choose two linearly independent solutions of the homogeneous equation \e{Phi0eq}. The first one is $\Phi_0$ of \e{Phi0sol}, and for the second one we choose the solution which is regular at $\xi=0$,
\be \label{h2def}
h_2(\xi)=\frac{105}{4}\left[\sqrt{\pi}\,\frac{\xi^4-12\xi^2+60}{\xi^3}\,e^{\xi^2/4}\,\mathrm{erf}\!\left(\frac{\xi}{2}\right)-\frac{60}{\xi^2}+2\right]=\xi^4+O(\xi^6),
\ee
i.e. $h_2=1575\sqrt{\pi}\,\big[e^{\xi^2/4}(\xi^4-12\xi^2+60)/(60\xi^3)-\Phi_0\big]$ is proportional to the difference of the elementary solution \e{Phi0solelementary} and the solution \e{Phi0sol}, in which the terms singular at $\xi=0$ cancel. It grows as $h_2\simeq\frac{105\sqrt{\pi}}{4}\,\xi\, e^{\xi^2/4}$ for $\xi\to+\infty$. By Abel's formula, the Wronskian of these two solutions satisfies $(\Phi_0h_2'-\Phi_0'h_2)'=\frac{\xi}{2}\,(\Phi_0h_2'-\Phi_0'h_2)$, because $-\frac{\xi}{2}$ is the coefficient of $\Phi_0'$ in \e{Phi0eq}. Hence $\Phi_0h_2'-\Phi_0'h_2=(\Phi_0h_2'-\Phi_0'h_2)|_{\xi\to 0}\,e^{\xi^2/4}=7e^{\xi^2/4}$, where the constant $7$ is obtained from $\Phi_0\simeq\xi^{-3}$ and $h_2\simeq\xi^4$ as $\xi\to0$. Therefore the solution of \e{Phi1eq}, in which the right-hand side $-V_1\Phi_0$ is replaced by an arbitrary function $r(\xi)$, is given by the variation of parameters as
\be \label{VPgen}
\Phi_1(\xi)=-\frac17\left[\Phi_0(\xi)\int_0^\xi e^{-s^2/4}h_2(s)\,r(s)\,ds+h_2(\xi)\int_\xi^\infty e^{-s^2/4}\Phi_0(s)\,r(s)\,ds\right],
\ee
where the two arbitrary constants of the general solution are absorbed into the limits of integration: the lower limit $0$ in the first integral ensures that $\Phi_1(\xi)$ has no term $\propto\xi^{-3}$ as $\xi\to0$, and the upper limit $\infty$ in the second integral ensures that $\Phi_1(\xi)$ does not grow as $e^{\xi^2/4}$ for $\xi\to+\infty$.

{\it Explicit form of $V_1$.} The potential $V_1$ itself satisfies an equation of the same form as \e{Phi1eq}, with the right-hand side $r(\xi)=K/\xi^2$, where the constant $K$ is given in \e{V1eq} below. Indeed, by \e{Phi0eq} the function $\psi=\xi\Phi_0-\xi^{-2}$ in \e{V1def} satisfies
\be \label{psieq}
\xi^2\psi''-2\xi\psi'-10\psi-\frac{\xi^2}{2}\,(\xi\psi)'=-\frac12 ,
\ee
and \e{psieq} also holds for $\xi<0$, because it is invariant under $\xi\to-\xi$ and $\psi$ is even. We apply the Hilbert transform to \e{psieq}. The constant on the right-hand side has zero Hilbert transform, $\mH$ commutes with $\xi\,d/d\xi$ for functions decaying at infinity, and $\mH[\xi^2F]=\xi^2\mH F-\frac{\xi}{\pi}\int_{-\infty}^{\infty}F\,d\xi$ for even $F$. For the even function $F=(\xi\psi)'$ the last integral equals $[\xi\psi]_{-\infty}^{\infty}=2\kappa_0$, because $\xi\psi=\xi^2\Phi_0-\xi^{-1}\to\kappa_0\,\mathrm{sgn}\,\xi$ for $|\xi|\to\infty$ by \e{Phi0large}. The factor $2$ is a consequence of the oddness of $\Phi_0$. Substituting $\mH\psi=-\xi V_1/24$ from \e{V1def}, we obtain
\be \label{V1eq}
V_1''-\frac{\xi}{2}\,V_1'-\left(1+\frac{12}{\xi^2}\right)V_1=\frac{K}{\xi^2},\qquad K=\frac{24\kappa_0}{\pi}=\frac{64}{5\pi^{3/2}}.
\ee
Since $V_1$ is bounded at $\xi=0$ and decays as $\xi\to+\infty$, it is given by \e{VPgen} with $\Phi_1$ replaced by $V_1$ and $r=K/\xi^2$:
\be \label{V1VP}
V_1(\xi)=-\frac{K}{7}\left[\Phi_0(\xi)\int_0^\xi \frac{e^{-s^2/4}h_2(s)}{s^2}\,ds+h_2(\xi)\int_\xi^\infty \frac{e^{-s^2/4}\Phi_0(s)}{s^2}\,ds\right].
\ee
For $\xi\to0$ the two terms in \e{V1VP} tend to $-\frac{K}{7}\cdot\frac13$ and $-\frac{K}{7}\cdot\frac14$, so that
\be \label{V10VP}
V_1(0)=-\frac{K}{12}=-\frac{2\kappa_0}{\pi}=-\frac{16}{15\pi^{3/2}},
\ee
which is the value of $V_1(0)$ required by the matching \e{V10} in Section \ref{sec:Matching}. For $\xi\to+\infty$ the second term in \e{V1VP} is $O(\xi^{-4})$, while $e^{-s^2/4}h_2(s)/s^2\simeq\frac{105\sqrt{\pi}}{4}\,s^{-1}$ in the first term gives $V_1\simeq-\frac{15\sqrt{\pi}}{4}K\kappa_0\,\xi^{-2}\ln\xi=-\frac{48\kappa_0}{\pi}\,\xi^{-2}\ln\xi$, in agreement with \e{glog} below.

{\it First correction $\Phi_1$.} With $r=-V_1\Phi_0$, \e{VPgen} gives
\be \label{Phi1VP}
\Phi_1(\xi)=\frac17\left[\Phi_0(\xi)\int_0^\xi e^{-s^2/4}h_2(s)\,\Phi_0(s)V_1(s)\,ds+h_2(\xi)\int_\xi^\infty e^{-s^2/4}\Phi_0^2(s)V_1(s)\,ds\right].
\ee
For $\xi\to0$, \e{Phi0small} and $h_2\simeq\xi^4$ result in $\Phi_1\simeq\big(\frac1{14}+\frac1{35}\big)V_1(0)\,\xi^{-1}=\frac{V_1(0)}{10}\,\xi^{-1}$, which is used in the matching in Section \ref{sec:Matching}. For $\xi\to+\infty$ the second term in \e{Phi1VP} is $O(\xi^{-6}\ln\xi)$, and the first term gives $\Phi_1\simeq\kappa_1\xi^{-2}$ with
\be \label{kappa1def}
\frac{\kappa_1}{\kappa_0}=\frac17\int_0^\infty e^{-s^2/4}\,h_2(s)\,V_1(s)\,\Phi_0(s)\,ds=-0.2894333735\ldots .
\ee
The integral \e{kappa1def} converges at both ends ($V_1$ is bounded at $s=0$ and $V_1=O(\ln s/s^2)$ as $s\to+\infty$, see \e{glog} below), so the first outer correction is $O(\xi_c)$ without a logarithmic enhancement. In Appendix \eqref{sec:kappa1numerics} we represent $V_1$ by explicit convergent and asymptotic series, which reduces \e{kappa1def} to a single quadrature and gives $\kappa_1/\kappa_0$ with 40 correct digits, see \e{kappa1value}.

The value of $\kappa_1$ is fixed by the lower limit $0$ of the first integral in \e{Phi1VP}, i.e. by the absence of the term $\propto\xi^{-3}$ in $\Phi_1$. Adding the homogeneous solution $b\,\Phi_0$ with a constant $b$ to \e{Phi1VP} would change $\kappa_1$ to $\kappa_1+b\,\kappa_0$. Since $\Phi_0+\xi_c(\Phi_1+b\,\Phi_0)=(1+b\,\xi_c)\Phi_0+\xi_c\Phi_1$, such an addition is equivalent, up to $O(\xi_c^3)$ in $f$, to replacing $\xi_c$ by $\xi_c(1+b\,\xi_c)$ in \e{outer_ansatz}. In the inner variables \e{Fydef} the added term $-24b\,\xi_c^2\xi^{-3}=\xi_c^{-2}\,\xi_c\,(-24b\,y^{-3})$ is the tail of the correction $\xi_cF_1$ with $F_1^+=-12b\,F^+_{1,1}$, i.e. of the rescaling mode \e{Fplus1p1def}, which is excluded by the definition \e{xicdef2} of $\xi_c$ ($c_1=0$ and $F_1\equiv0$ in Section \ref{sec:Inner}). Thus $\kappa_1$ in \e{kappa1def} refers to $\xi_c$ defined through $f'(0)$ by \e{xicdef2}, which is also the way $\xi_c$ is extracted from the numerical solutions in Table \eqref{tab:xic}. The alternative definition of $\xi_c$ in Remark 1 gives the same $\kappa_1$, because it also implies $F_1\equiv0$ and changes $\xi_c$ only by relative corrections of the orders $\xi_c^2$ and $\xi_c^3$.

{\it Remark 4}: Because $f\simeq C/\xi^2$ for $\xi\gg1$, the first moment of $f$ diverges logarithmically, and the Hilbert transform acquires a logarithmic term,
\be \label{glog}
g_\xi=\mH f=\frac{-12+\xi_cB+(2C/\pi)\ln\xi}{\xi^2}+O(\xi^{-4}\ln\xi),\qquad \xi\to+\infty,
\ee
where $C\simeq-24\kappa_0\xi_c$ is the constant in \e{asymptotics} and
\be \label{Bexact}
B=\lim_{\xi\to+\infty}\left[\xi^2V_1(\xi)+\frac{48\kappa_0}{\pi}\ln\xi\right]=\frac{32\,(7-2\gamma_{\rm E})}{5\,\pi^{3/2}}=6.7186486698605\ldots,
\ee
with the Euler constant $\gamma_{\rm E}=0.5772156649\ldots$, see Appendix \eqref{sec:Bderivation}. The logarithm in \e{glog} competes with $-12$ only at $\ln\xi\gtrsim6\pi/|C|$, i.e. at $\xi\gtrsim\exp[O(a^{-1/3})]$. It does not affect $f$ at the orders considered because in $f$ the logarithm first appears in the term $-(2C^2/\pi)\xi^{-4}\ln\xi=O(\xi_c^2)$, as follows from balancing the terms $\propto\xi^{-4}\ln\xi$ in \e{sim_soln_f}. Thus the outer expansion \e{outer_ansatz} of $f$ remains uniformly valid for $\xi\gg\xi_c$ and no separate far-field region is needed. The direct numerical solution of  \e{sim_soln_f} for $a=10^{-4}$ from Section \ref{sec:a_to_zero} confirms \e{glog}: a least-squares fit of $\xi^2 g_\xi$ by a linear function of $\ln\xi$ over $50<\xi<2000$ recovers the coefficient $2C/\pi$ of $\ln\xi$ within $0.15\%$, with $C=-0.8220$ taken from the plateau of $\xi^2f$ (see Table \eqref{tab:xic}), and the constant term $-12+\xi_cB$ gives $B\approx6.64$--$6.68$, consistent with \e{Bexact}.

\subsubsection{Matching of the inner and  outer expansions in $ \xi_c \ll |\xi| \ll 1$} \label{sec:Matching}

{\it Matching of the profiles.} In the overlap region $\xi_c\ll\xi\ll1$ the large $y$ tails of the inner terms coincide term by term with the small $\xi$ expansion of the outer terms. The leading term $-24\xi_c\,\xi^{-3}$ of \e{outer_ansatz}, \e{Phi0small} is the tail of $\xi_c^{-2}F_S$ and fixes the amplitude in \e{outer_ansatz}. The next term $-24\xi_c\,\xi^{-1}/20=-6\xi_c/(5\xi)$ coincides with the tail $F_2^+(y)+F_2^-(y)\simeq-6/(5y)$ of \e{F2an}, with no free constant. At the order $\xi_c^2$, the forcing in \e{Phi1eq} behaves as $-V_1(0)\xi^{-3}$ for $\xi\to0$, so that $\Phi_1\simeq\frac{V_1(0)}{10}\,\xi^{-1}$. This must match the tail $\xi_c[F_3^+(y)+F_3^-(y)]\simeq\frac{36\mu}{5y}\xi_c$ of \e{F3an}, giving
\be \label{V10}
V_1(0)=\frac{48}{\pi}\int_0^\infty\frac{\psi'(s)}{s}\,ds=-3\mu_0,
\ee
with $\mu_0=\lim_{a\to0^+}\mu$ defined in \e{xiadef}, where the integral form follows from \e{V1def} as $\xi\to0$, and $\mu$ is replaced by its limit $\mu_0$ because $V_1(0)$ does not depend on $a$. This is precisely the constant contribution to $\mH f$ in the inner region required by the solvability of the inner equation at the order $\xi_c^3$, see \e{Hfconst} and Remark 3. The value of $V_1(0)$ was found exactly in \e{V10VP}, $V_1(0)=-2\kappa_0/\pi=-16/(15\pi^{3/2})$, so that \e{V10} gives  $\mu_0=2\kappa_0/(3\pi)=16/(45\pi^{3/2})$ of \e{xiadef}. The same value follows independently from the Mellin representation of $V_1$, see \e{V10exact} in Appendix \eqref{sec:kappa1numerics}, and a direct numerical evaluation of the integral in \e{V10} with \e{Phi0sol} reproduces it to a relative accuracy of $6\cdot 10^{-14}$, as described in check (ii) of the same appendix. The term $-24\xi_c(-\xi/480)=\xi_c\xi/20$ of \e{Phi0small} is matched by the inner correction of the order $\xi_c^4$, which we do not need here.

{\it Why the inner problem does not select $\xi_c$.} As shown in Appendix \eqref{sec:xic2scaling}, the inner equation \e{Feqdef} has the solvability condition associated with the null vector $y$ of the adjoint linearization operator. The forcing $\propto\xi_c^2$ in \e{Feqdef} drops out of this condition because the first moment $\int^{\infty}_{-\infty} yF_S\,dy=-12\pi$ is invariant under the rescaling of the Schochet solution, while the transport term $\propto a$ can satisfy it only together with the constant contribution of the outer solution to $\mH f$ in \e{Hfconst}. The scale $\xi_c$ is therefore not fixed locally. Instead it is fixed by the far field through the following exact identity, which is the same solvability condition including the flux at $|\xi|\to\infty$.

{\it Exact moment identity.} Multiplying \e{sim_soln_f} by $\xi$, integrating over $(-R,R)$ and taking $R\to+\infty$, we obtain the constant $C$ of \e{asymptotics} as
\be \label{Cmoment}
C=a\int_{-\infty}^{\infty}g f\,d\xi=-2\pi a\int_{-\infty}^\infty\frac{|\hat f_k|^2}{|k|}\,dk.
\ee
Here the terms $f+\frac12\xi f_\xi$ give exactly $\frac12[\xi^2 f]_{-R}^{R}\to C$. The diffusion term gives $2[Rf_\xi(R)-f(R)]\to0$. The nonlinear term gives $\int^{\infty}_{-\infty} \xi f\mH f\,d\xi=0$ because $\mH(\xi f)=\xi\mH f$ for odd $f$ and $\mH$ is skew-adjoint (this is legitimate because $f$ and $\xi f\simeq C/|\xi|$ are square integrable; alternatively, in Fourier space the integral reduces to boundary terms at $k=0$ and $k=\pm\infty$, which vanish). Also $-a\int^{\infty}_{-\infty} \xi g f_\xi\,d\xi=a\int ^{\infty}_{-\infty} gf\,d\xi$ after integration by parts with $g_\xi=\mH f$. The second form of \e{Cmoment} follows from $\hat g_k=-\hat f_k/|k|$ with the Fourier convention of \e{fpm} and shows that $C<0$. Note that $a=0$ implies $C=0$ by \e{Cmoment}. On the other hand, every nontrivial decaying solution of \e{sim_soln_f} has $C\neq0$, because in the far field \e{sim_soln_f} reduces to a linear second-order ODE for $f$ whose only decaying solution behaves as $\xi^{-2}$, cf. $\varphi_2$ in \e{M1_nullsol}. Therefore there is no viscous self-similar solution of finite width at $a=0$, consistent with the first-order transition at $a=0$.

The integral in \e{Cmoment} is dominated by the core $|\xi|=O(\xi_c)$, where $gf\,d\xi=\xi_c^{-2}\,GF\,dy$ by \e{Fydef}. With the inner expansion \e{Fpman1correction2} and the corresponding expansion $G=G_S+\xi_c^2G_2+O(\xi_c^3)$, where $G_S=12y/(y^2+1)$ (i.e. $g_S=12\xi/(\xi^2+\xi_c^2)$, see \e{gpman1}) and $(G_2)_y=\mH F_2$, $G_2(0)=0$, we obtain
\be \label{Ccore}
C=-\frac{36\pi a}{\xi_c^2}\left[1+\frac{11}{30}\,\xi_c^2+O(\xi_c^3)\right].
\ee
The leading term follows from $\int^{\infty}_{-\infty}G_SF_S\,dy=-36\pi$. There is no correction of the relative order $\xi_c$ because the inner expansion \e{Fpman1correction2} has no term $\propto\xi_c$: $F_1\equiv0$ by the definition \e{xicdef2} of $\xi_c$, see Section \ref{sec:Inner}. The first correction comes from $F_2$ of \e{F2an} and $G_2=\frac65\arctan y-\frac25\,y\,(y^2+1)^{-2}$, which give $\int^{\infty}_{-\infty}G_SF_2\,dy=\int^{\infty}_{-\infty}G_2F_S\,dy=-33\pi/5$ and hence the coefficient $\frac{2}{36\pi}\cdot\frac{33\pi}{5}=\frac{11}{30}$ in \e{Ccore}. The outer solution affects \e{Ccore} only at the relative order $\xi_c^3$. Near the core it adds the constant $-3\mu\,\xi_c$ of \e{Hfconst} to $\mH f$, i.e. the odd term $-3\mu\,\xi_c\,\xi$ to $g$, whose product with $f_S$ contributes $-3\mu\,\xi_c\int^{\infty}_{-\infty}\xi f_S\,d\xi=36\pi\mu\,\xi_c$ to $\int^{\infty}_{-\infty}gf\,d\xi$. In the outer region $f=O(\xi_c)$ and $g=O(1)$, which also gives $O(\xi_c)$, and the parts of the outer integrand that are singular as $\xi\to0$ are the tails of $G_SF_S$, $G_SF_2$ and $G_2F_S$ already included above. These $O(\xi_c)$ contributions, together with those of the inner terms of the order $\xi_c^3$, are of the relative order $\xi_c^3$ compared with the leading term $-36\pi\xi_c^{-2}$ of $\int^{\infty}_{-\infty}gf\,d\xi$. On the other hand, \e{outer_ansatz}, \e{Phi0large} and \e{kappa1def} give
\be \label{Couter}
C=-24\kappa_0\,\xi_c\left[1+\frac{\kappa_1}{\kappa_0}\,\xi_c+O(\xi_c^2)\right],\qquad 24\kappa_0=\frac{64}{5\sqrt{\pi}}.
\ee

{\it Selection of $\xi_c$.} Equating \e{Ccore} and \e{Couter} gives
\be \label{xicselection}
\xi_c^3=\frac{3\pi}{2\kappa_0}\,a\left[1-\frac{\kappa_1}{\kappa_0}\,\xi_c+O(\xi_c^2)\right]=\frac{45\pi^{3/2}}{16}\,a\left[1-\frac{\kappa_1}{\kappa_0}\,\xi_c+O(\xi_c^2)\right],
\ee
which at leading order gives $\mu_0=2\kappa_0/(3\pi)=16/(45\pi^{3/2})$ in \e{xiadef} and proves the scaling $\lambda=1/3$, $\eta=-2/3$ of \e{a_rescale}. The first correction gives
\begin{align} \label{xiccorrection}
\frac{\xi_c}{a^{1/3}}=\mu_0^{-1/3}\left[1-\frac{\kappa_1}{3\kappa_0}\,\mu_0^{-1/3}a^{1/3}
+O(a^{2/3})\right]=2.5019143998\ldots+0.6039100336\ldots\,a^{1/3}+O(a^{2/3}),
\end{align}
which proves \e{xiadef},
and, from \e{Ccore},
\be \label{Ccorrection}
\frac{C}{a^{1/3}}=-36\pi\mu_0^{2/3}\left[1+\frac{2\kappa_1}{3\kappa_0}\,\mu_0^{-1/3}a^{1/3}+O(a^{2/3})\right]=-18.0679\ldots\left[1-0.4828\,a^{1/3}+O(a^{2/3})\right].
\ee
The condition \e{V10} provides an alternative derivation of the leading order of \e{xicselection} as $V_1(0)$ is computed from $\Phi_0$ alone, independently of $a$, and $V_1(0)=-3\mu_0$ with \e{V10VP} then gives $\mu_0=16/(45\pi^{3/2})$.

Table \eqref{tab:xic} compares \e{xiccorrection} and \e{Ccorrection} with the numerical solutions of \e{sim_soln_f} of Section \ref{sec:Numericalresults}, with $\xi_c$ extracted from $f'(0)$ by \e{xicdef2} and $C$ from the plateau of $\xi^2f(\xi)$. The remainder after the two terms of \e{xiccorrection}, divided by $a^{2/3}$, is nearly constant, $\approx1.55$, which confirms the coefficient $0.6039$ of the term $\propto a^{1/3}$ to about $0.2\%$ and shows that the next term is $\approx1.55\,a^{2/3}$. For $a=10^{-4}$ the moment identity \e{Cmoment} is satisfied by the numerical solution with the relative error $5\cdot10^{-5}$. With $C$ computed from \e{Cmoment}, the relative deviation of $C$ from the leading term of \e{Ccore}, divided by $\xi_c^2$, equals $0.352$, $0.359$, $0.362$ and $0.364$ for $a=10^{-3}$, $10^{-4}$, $5\times10^{-5}$ and $10^{-5}$, respectively. It approaches the coefficient $11/30=0.367$ of \e{Ccore} as $a\to0$, and the difference $\approx-0.05\,\xi_c$ is consistent with the remainder $O(\xi_c^3)$.

\begin{table}[ht]
\centering
\begin{tabular}{c|ccc|cc}
$a$ & $\xi_c/a^{1/3}$ (numerics) & \e{xiccorrection}, two terms & $\dfrac{\text{difference}}{a^{2/3}}$ & $C/a^{1/3}$ (numerics) & \e{Ccorrection}, two terms\\ \hline
$10^{-5}$ & 2.515644 & 2.514925 & 1.55 & $-17.891$ & $-17.880$\\
$5\times10^{-5}$ & 2.526300 & 2.524162 & 1.58 & $-17.775$ & $-17.747$\\
$10^{-4}$ & 2.533303 & 2.529945 & 1.56 & $-17.710$ & $-17.663$\\
$10^{-3}$ & 2.577473 & 2.562304 & 1.52 & $-17.422$ & $-17.196$
\end{tabular}
\caption{Comparison of the asymptotic predictions \e{xiccorrection} and \e{Ccorrection} with the numerical solutions of \e{sim_soln_f}. The leading-order values are $\mu_0^{-1/3}=2.5019144\ldots$ and $-36\pi\mu_0^{2/3}=-18.0679\ldots$.}
\label{tab:xic}
\end{table}

\subsection{Second-order phase transition between the inviscid collapse for $a \geq a_d$ and the dissipative collapse at $a < a_d$ } \label{sec:Second-order-phase-transition}

Taking a limit from the right $a\to a_{d+} $ we conclude from \e{self-similar} and \e{sim1} that inviscid self-similar regime is realized with $\alpha\to 1/2-$. Our simulations in Section \ref{sec:td_near_ad} confirm that conclusion. Inviscid self-similar  solution satisfies \e{similarity_case_3} and  was studied in details in \cite{LushnikovSilantyevSiegelJNonlinSci2021} as a nonlinear eigenvalue problem to find a dependence $\alpha(a)$. In this section we focus on a limit from the left   $a\to a_{d-} $  which corresponds to the viscous solution of Section \ref{sec:Viscoussimilaritysolution}. We find below that this limit exists and the viscous solution converges to inviscid one at $a=a_d$ thus creating an analog of   a phase transition of 2nd kind \cite{LandauLifshitsVolumeV1980}. This is in a sharp contrast with the limit of $a\to 0+ $ of Section  \ref{sec:Asymptoticsimilaritysolutionall1} which corresponds to the phase transition of 1st kind with a jump of $\alpha(a)$ at $a=0$ as we discussed above.  We interpret $\alpha(a)$ as the order parameter of such "phase transition", similar to Section  \ref{sec:Asymptoticsimilaritysolutionall1}. Thus in our case different phases correspond to different types of self-similar solutions.


We analyse  \e{sim_soln_f} for $a_d-a\ll 1 $
and approximate $f(\xi)$ in that limit as
 \be \label{fnearad}
f(\xi)=f_0(\tilde \xi)+  (a_d-a)^{\gamma_1} f_1(\tilde \xi) + h.o.t.,
\ee
where
\begin{equation} \label{xitildedef1}
\tilde\xi=\frac{\xi}{(a_{d}-a)^{\gamma_2}
}
\end{equation}
is the time-independent stretching of $\xi$,
 $f_0(\tilde \xi)$ is a solution of  \e{similarity_case_3} for $a=a_d$. Also $ f_1(\tilde \xi)$ is a leading order dissipative correction, $\gamma_1>0$ is the power law of that correction and $\gamma_2$ is the power law of the stretching \e{xitildedef1}. Additionally  $h.o.t.$ means higher order terms for corrections, i.e. higher powers than $(a_d-a)^{\gamma_1}$. We notice that we are allowed to use  $f_0(\tilde \xi)$ instead of  $f_0(\xi)$ in \e{similarity_case_3} because   \e{similarity_case_3}  is invariant with respect to rescaling of $\xi$, see \cite{LushnikovSilantyevSiegelJNonlinSci2021} for more discussion of the corresponding rescaling symmetry. We use  that freedom of rescaling of $\xi$ to stay as close as possible to inviscid solution $f_0(\tilde \xi)$ in \e{fnearad} for a full dissipative solution, i.e. keeping a leading dissipative correction $(a_d-a)^{\gamma_1} f_1(\tilde \xi)$ as small as possible.

 Both $\gamma_1$ and $\gamma_2$ have to be determined. For that we plug in \e{fnearad} into \e{sim_soln_f} which gives that
\begin{align}
 \label{selfsimilxitilde01}
  f_0 + \frac{1}{2} \tilde \xi (f_0)_{\tilde \xi} + (a_d-a)^{\gamma_1}\left [f_1 + \frac{1}{2} \tilde \xi (f_1)_{\tilde \xi} \right ] =  -a g_0(f_0)_{\tilde \xi}  + f_0 \mH f_0    + (a_d-a)^{-2\gamma_2}(f_0)_{\tilde \xi\tilde \xi}\nonumber \\
 + (a_d-a)^{\gamma_1}\left [-a g_0(f_1)_{\tilde \xi}-a g_1(f_0)_{\tilde \xi}  + f_1 \mH f_0  + f_0 \mH f_1 \right ]
  + h.o.t.. 
\end{align}
where
\begin{equation} \label{g0def}
g_0(\tilde \xi)=\partial_{\tilde \xi}^{-1} \mH f_0(\tilde \xi),  \quad g_1(\tilde \xi)=\partial_{\tilde \xi}^{-1} \mH f_1(\tilde \xi),
\end{equation}
as follows from \e{sim_soln_f}.

Terms of the order
$(a_d-a)^{0}$ in  \e{selfsimilxitilde01} cancel out according to  \e{similarity_case_3} if we replace  $-a g_0(f_0)_{\tilde \xi}$ by $-a_d g_0(f_0)_{\tilde \xi}$ in the right-hand side of  \e{selfsimilxitilde01}. Then the remainder term $-(a-a_d) g_0(f_0)_{\tilde \xi}$ in \e{similarity_case_3} must be of the same order in power of $a-a_d$ as the leading dissipative correction $(a_d-a)^{-2\gamma_2}(f_0)_{\tilde \xi\tilde \xi}$ meaning that $\gamma_2=-1/2$. Generically  the leading order perturbations terms with $f_1$ which have the order $-(a-a_d)^{\gamma_1}$  must be of the same order    $(a-a_d)^1$ as two terms described above which implies that $\gamma_1=1$. Thus Eqs. \e{fnearad} and \e{xitildedef1} reduce to
\begin{equation} \label{xitildedef1onehalf}
f(\xi)=f_0(\tilde \xi)+  (a_d-a) f_1(\tilde \xi) + h.o.t.,
\quad \tilde\xi={\xi}{(a_{d}-a)^{1/2}
} .
\end{equation}
The correction $f_1(\tilde \xi) $ can be determined from a linearization of  \e{selfsimilxitilde01} which is beyond the scope of this paper.

Section \ref{sec:a_to_ad} confirms the scalings of  \e{xitildedef1onehalf} with high numerical precision.


\section{Numerical method for similarity solution and time-dependent evolution}  \label{sec:numerical_methods}

\subsection{Auxiliary variable q}

The solution domain for both the time-evolution equation \eqref{CLM}
and the similarity equations such as \eqref{sim_soln_f} in
Section~\ref{sec:scaling_regimes} is the real line
$(-\infty,\infty)$. To compute on this unbounded domain, we introduce
the change of variable
\be \label{tan_map}
z = L\tan\!\left(\frac{q}{2}\right), \qquad q \in (-\pi,\pi),
\ee
where $L > 0$ is a parameter and $z$ stands for either $x$ or $\xi$
as appropriate. This mapping takes the finite interval $(-\pi,\pi)$
onto the entire real line.

The decaying boundary conditions on the solution allow a
$2\pi$-periodic extension in $q$. Provided the Hilbert transform of
the solution also decays sufficiently rapidly, its antiderivative
(i.e., $g$ or $u$) vanishes at infinity and can likewise be extended
periodically. The transformed equations can therefore be solved using
Fourier series and spectral methods, with representation in a Fourier
basis in $q$ equivalent to expansion in an orthogonal rational-function
basis on the real line \cite{Boyd2001}. Throughout this paper, we use
the same symbol for a function of $\xi \in \mathbb{R}$ (or
$x \in \mathbb{R}$) and of $q \in (-\pi,\pi)$; that is,
$f(q) := f(\xi(q))$.
The mapping \eqref{tan_map} with $L=1$ was used in \cite{LushnikovSilantyevSiegelJNonlinSci2021} to solve \eqref{CLM} and  \eqref{sim_soln_f} in the nondissipative case $\nu=0$.

\subsubsection{Hilbert transform in $q$}

To numerically compute solutions,
equations \eqref{CLM}, \eqref{sim_soln_f}, \eqref{similarity_case_2} and \eqref{similarity_case_3} need to be rewritten in terms of the variable $q$.  First, the Hilbert  transform  \eqref{Hilbert}
on the real line is written in terms of $q$ as \cite{LushnikovSilantyevSiegelJNonlinSci2021}
\be \label{Hilbert_q}
\mH f(\xi)=\mH^{2 \pi} {f}(q) + C_f^{2 \pi}
\ee
where
\be \label{Hilbert_periodic}
\mH^{2 \pi} f(q)=\frac{1}{2 \pi} PV \int_{-\pi}^\pi  \tilde{f}(q')\cot \left( \frac{q-q'}{2} \right) \ dq',
\ee
is the periodic Hilbert transform
and the constant $C_f^{2 \pi} $ is given by
\be  \label{Cint}
C_f^{2 \pi} =-\frac{1}{2 \pi} \int_{-\pi}^{\pi}  f(q') \tan \frac{q'}{2} \ dq'.
\ee
Equation \eqref{Hilbert_q}  ensures that $\lim_{q \rightarrow \pm \pi} [ \mH^{2 \pi} f(q) + C_f^{2 \pi}]=0.$

\subsection{Transformed  equations}
Using the Jacobian of the mapping \eqref{tan_map}
\[
\frac{\partial \xi}{\partial q} = \frac{L}{2} \sec^2 \frac{q}{2} = \frac{L}{1+\cos q},
\]
and the Hilbert transform \eqref{Hilbert_q}, we next rewrite \eqref{CLM} with $\nu=1$ in terms of the variables $q$ and $t$ as
\begin{align}
\begin{split} \label{CLM_q}
\omega_t
+ \frac{1+\cos q}{L}\Bigl(a u + \frac{\sin q}{L}\Bigr)\omega_q
&= \omega\bigl(\mH^{2\pi}\omega + C_\omega^{2\pi}\bigr)
   + \frac{(1+\cos q)^2}{L^2}\,\omega_{qq},
\qquad q\in[-\pi,\pi],\ t>0, \\[4pt]
\frac{1+\cos q}{L}\,u_q
&= \mH^{2\pi}\omega(q) + C_\omega^{2\pi}, \\[4pt]
\omega(q,0)
&= \omega_0(q).
\end{split}
\end{align}

Similarly, the system  \eqref{sim_soln_f}  governing  the similarity solution in the  scaling regime \e{alphabetaregimeviscous} is written in terms of $q$ as
\begin{align}
\begin{split} \label{f_eqn_q}
{\cal M}_{1q} f&:= f + \left[  \frac{1}{2} \sin q + \left( \frac{1 + \cos q}{L^2} \right) \sin q \right] f_q - \frac{ (1 + \cos q)^2}{L^2} f_{qq}  \\
&= - a  \left( \frac{1 + \cos q}{L} \right) g f_q  + f (\mH^{2 \pi}{f}+ C_f^{2 \pi}) =: {\cal N}[f]f,  \\
\frac{(1+\cos q)}{L} g_q &= \mH^{2 \pi}{f}(q) + C_f^{2 \pi}, ~~q \in [-\pi,\pi].\\
\end{split}
\end{align}
 Here, ${\cal M}_{1q}$ denotes the linear differential operator defined on the first line of \eqref{f_eqn_q}, and ${\cal N}[f]$  is the quadratically nonlinear operator such that  ${\cal N}[f]f$ represents the right-hand side  (second line in \eqref{f_eqn_q}).   Since $g$ is an odd function of $q$, we may express it as
\be \label{g_int}
g= L \ \partial_q^{-1} \left[ \frac{ \mH^{2 \pi}{f}(q) + C_f^{2 \pi}}{1 + \cos q} \right],~~\mbox{where}~~\partial_q^{-1} h:= \int_0^q h(q') \ dq',
\ee
which makes its dependence on $f$ explicit.

The system \eqref{similarity_case_2} governing the similarity solution in  scaling regime \e{alphabetaregimeSchochet} is written in terms of $q$ as
\begin{align}
\begin{split} \label{f_eqn_q_1}
{\cal M}_{2q} f& :=    \left( \frac{1 + \cos q}{L^2} \right) \sin q \,  f_q - \frac{ (1 + \cos q)^2}{L^2} f_{qq}  \\
&= - a  \left( \frac{1 + \cos q}{L} \right) g f_q  + f (\mH^{2 \pi}{f}+ C_f^{2 \pi})= {\cal N}[f]f.  \\
\end{split}
\end{align}
where $g$ is given by  \eqref{g_int}.

The system \eqref{similarity_case_3} governing the similarity solution in  scaling regime \e{alphabetaregimeinviscid} is written in terms of $q$ as
\begin{align}
\begin{split} \label{f_eqn_q_2}
{\cal M}_{3q} f& :=    f + \alpha \sin q f_q  \\
&= - a  \left( \frac{1 + \cos q}{L} \right) g f_q  + f (\mH^{2 \pi}{f}+ C_f^{2 \pi})= {\cal N}[f]f.  \\
\end{split}
\end{align}
where $g$ is again given by  \eqref{g_int}.

Henceforth, we use the symbol  ${\cal M}_q$ to denote  the linear operator ${\cal M}_{iq}$ for $i=1, 2$ or $3$, when the specific form of the operator is not important. With this representation, equations  \eqref{f_eqn_q}, \eqref{f_eqn_q_1} and \eqref{f_eqn_q_2},  with $g (q)$  given by \eqref{g_int},   may be written  compactly   in operator form as
\be \label{op_form}
{\cal M}_q f = {\cal N}[f]f.
\ee



\subsection{Generalized Petviashvili  method }

We solve the similarity systems  \eqref{f_eqn_q},  \eqref{f_eqn_q_1}, \eqref{f_eqn_q_2} by iteration using the Generalized Petviashvili  (GPM) method \cite{LakobaYang}.
First, we show that there is an eigenvalue $\mu=1$  associated with a linearized version of  these systems. A straightforward or ``naive" iteration scheme would diverge due to the presence of this eigenvalue.   This is addressed by projecting onto the subspace orthogonal to the unstable eigenvector $f$ associated with  $\mu=1$  during the iteration.

The existence of the eigenvalue $\mu=1$ and corresponding unstable eigenfunction can be demonstrated by   considering the simplified example
\be \label{example}
{\cal M}_q f := f^2
\ee
which has the same quadratic nonlinearity as the full problem \eqref{f_eqn_q}.  Substituting $f+\delta f$ into \eqref{example}, where $\delta f$ is  a small perturbation about a solution $f$, and linearizing yields
\[
{\cal M}_q \\ \delta f = 2  \\ f \\ \delta f .
\]
Define the linearized solution operator
\[
{\cal L} [f] \delta f =- {\cal M}_q \\  \delta f  + 2  \\ f \\ \delta f = 0.
\]
Setting $\delta f = f$ and employing \eqref{example} shows that ${\cal L} [f]  f  =  {\cal M}_q  f $.
The same analysis applied to the full problem \eqref{f_eqn_q}  proves

\begin{theorem} \label{theorem1}
The solution $f$ of \eqref{f_eqn_q} satisfies
\be \label{LfMf}
{\cal L} [f]  f  =  {\cal M}_q  f.
\ee
\end{theorem}
Under the change of variables $\xi=\tan(q/2)$, the operator ${\cal M}_q$ is unitarily equivalent to the corresponding  real-line operator ${\cal M}$ \cite{Evans2010,Titchmarsh1948}. It follows that
${\cal M}_q$ is invertible if and only if ${\cal M}$ is. The invertibility of  ${\cal M}$ (see  Section \ref{sec:scaling_regimes}) combined with the relation  \eqref{LfMf} therefore  shows that  $f$ is an eigenfunction of the operator ${\cal M}_q^{-1} {\cal L} [f] $ with eigenvalue $\mu=1$.
This proves
\begin{corollary} \label{corollary1}
The invertibility of the operator $ {\cal M}$ in the class of smooth odd functions  implies the invertibility of ${\cal M}_q$ in the same class. Therefore, from  \eqref{LfMf} the operator ${\cal M}_q^{-1} {\cal L} [f]$ has the eigenvalue $\mu=1$ with eigenfunction $f$, which is the same as the solution $f$ of \eqref{f_eqn_q}.
\end{corollary}
Theorem~\ref{theorem1} and Corollary~\ref{corollary1} were presented in the nondissipative case in \cite{LushnikovSilantyevSiegelJNonlinSci2021}.
These results will inform our iteration scheme.

\subsubsection{Iteration scheme}

Approximate the solution to \eqref{op_form} by a truncated Fourier series
\be \label{trunc_for}
f(q)=\sum_{k={-N/2+1}}^{N/2} \hf \ekq.
\ee
We require the Fourier transform of the operator ${\cal M}_q$.   We write  \eqref{f_eqn_q}, \eqref{f_eqn_q_1}, \eqref{f_eqn_q_2}  in the general form
\be \label{Mf_eqn_general}
{\cal M}_q  f= \gamma  f + d(q) f_q + h(q) f_{qq} = {\cal N} [f] f,
\ee
where $d(q)$ and $h(q)$ are smooth functions; $\gamma=1$ for \eqref{f_eqn_q}, \eqref{f_eqn_q_2}  and $\gamma=0$ for \eqref{f_eqn_q_1}.
After extending $\hf_k$ to  $2N$ modes by zero padding, we can write
\be \label{f_sums}
d f_q = \sum_{k=-N/2+1}^{N/2}  \ \sum_{l=-N/2+1}^{N/2} i l \hf_l \hat{d}_{k-l} \ekq,~~h f_{qq} = \sum_{k=-N/2+1}^{N/2} \ \sum_{l=-N/2+1}^{N/2} (-l^2) \hf_l \hat{h}_{k-l} \ekq,
\ee
where $\hat{d}_k,~\hat{h}_k$ are the Fourier coefficients of $d$ and $h$. The sums in \eqref{f_sums}  are well defined in view of the extension of $\hf_k$. Next, define the
$N$ by $N$  matrix ${\bf \widehat{M}}$ (the Fourier transform of the operator ${\mM}_q$)  by
\[
\widehat{M}_{k,l} = \gamma \delta_{k,l}+  i  \cdot l \hat{d}_{k-l} - l^2 \hat{h}_{k-l} ~~\mbox{for}~~ k,l = -N/2+1, \ldots, N/2,
\]
where $\delta_{k,l} $ is the Kronecker delta.
In general ${\bf \widehat{M}} \in \mathbb{C}^{N \times N}$, although  in the present case,  ${\bf \widehat{M}} \in \mathbb{R}^{N \times N}$, since $d(q)$ -- the bracketed term in \eqref{f_eqn_q} -- is an odd function of $q$.
The Fourier transform of \eqref{Mf_eqn_general} is then
\be \label{FT_M_eqn}
(\widehat{{\mM}_q f})_k := (\widehat{{\bf M}} \hbf)_k =\widehat{M}_{k,l} \hat{f}_l = \left( \widehat{{\cal N} [f] f} \right)_k ~~\mbox{for}~~ k,l = -N/2+1, \ldots, N/2,
\ee
where $\hbf=(\hf_{-N/2+1}, \ldots, \hf_{N/2})^T$.

Equation \eqref{FT_M_eqn} holds for  general smooth functions $d$ and $h$, and thus applies to changes of variables more general  than \eqref{tan_map}.  Typically,
the matrix ${\bf \widehat{M}}$ is  dense. In the present case, however,
\[
d(q)= \frac{1}{2} \sin q + \frac{(1 + \cos q)}{L^2} \sin q~~\mbox{and}~~ h(q)=-\frac{(1+ \cos q)^2}{L^2}
\]
for  \eqref{f_eqn_q}
 (with closely related expressions for \eqref{f_eqn_q_1},  \eqref{f_eqn_q_2}) and  the matrix  ${\bf \widehat{M}}$ reduces to a pentadiagonal form in \eqref{f_eqn_q}, \eqref{f_eqn_q_1} and tridiagonal form in \eqref{f_eqn_q_2}.

 We solve equation \eqref{LfMf} in the truncated Fourier representation \eqref{trunc_for} by fixed-point iteration using the GPM method \cite{LushnikovSilantyevSiegelJNonlinSci2021, LakobaYang}.
 This relates the approximate solution $\hbf^{n+1}$ at iteration $n+1$ to the $nth$ iterate $\hbf^n$ by
 \be \label{GPMiteration}
 \hbf^{n+1}- \hbf^{n} = \left ( \left[ -\hbf^{n} + {\bf \widehat{M}}^{-1} \widehat{ {\cal N} [f] f^n} \right]
 - \left( 1 + \frac{1}{\Delta \tau}  \right)
 \frac{\langle \hbf^{n}, -{\bf \widehat{M}} \widehat{\bf f}^{n} + \widehat{ {\cal N} [f] f^n} \rangle }{\langle  \hbf^{n} ,{\bf M} \hbf^{n} \rangle}   \hbf^{n} \right)  \Delta \tau,
\ee
 where the superscripts give the iteration number, $\langle {\bf a}, {\bf b} \rangle := \sum_{k=-N/2+1}^{N/2} \bar{a}_k b_k$ is the complex dot product, and $\Delta \tau$ is a parameter that controls the convergence rate  of the iterations. 
 The second (quotient) term in parentheses  implements the projection onto the subspace
 orthogonal to the unstable eigenvector $f$.

At each iteration we must compute
$\widehat{\mathbf{M}}^{-1}\widehat{\mathcal{N}[f]\,f^n}$, assuming
$\widehat{\mathcal{N}[f]\,f^n}$ is known. An advantage of the mapping
\eqref{tan_map} is that $\widehat{\mathbf{M}}$ is pentadiagonal or tridiagonal,
so its inversion requires only $O(N)$ operations. A more general
mapping would typically produce a full matrix, increasing
the cost per iteration to $O(N^2)$.

 The original Petviashvili method \cite{petviashvili1976}  used $\Delta \tau=1$. However, the linear operator
 ${\cal M}_q^{-1} {\cal L} [f]$ typically has additional eigenvalues preventing convergence of the original method.  GPM uses freedom of choice of $\Delta \tau$ to restore convergence, even with the additional eigenvalues; see \cite{LakobaYang} for more discussion.

 \begin{remark}
 For the system \eqref{f_eqn_q_1}, the Fourier transform  matrix $\widehat{\bf M}$ corresponding to \eqref{Mf_eqn_general} with $\gamma=0$ is singular. This issue can be resolved by adding $f$ to both sides of \eqref{f_eqn_q_1}. The resulting modified operator  ${\cal M}_q$ remains  of the form
 \eqref{Mf_eqn_general}, but now with $\gamma=1$, while the nonlinear term ${\cal N}[f] f$ is modified by the addition of the linear term $f$.
 \end{remark}
For the similarity solutions computed in Section~\ref{sec:Numericalresults}, the relative
residual $\mathrm{Res} = \| f - \mathcal{M}_q^{-1}\mathcal{N}(f) \| / \| f \|$
is between $10^{-14}$ and $10^{-10}$ in both the $L^\infty$ and $L^2$ norms, using up to $2^{19}$ grid
points. In equation \eqref{f_eqn_q_2}, which governs the similarity
solution in the inviscid regime \eqref{alphabetaregimeinviscid}, the
exponent $\alpha$ is a nonlinear eigenvalue and is determined as in
\cite{LushnikovSilantyevSiegelJNonlinSci2021}.
\subsection{Time-evolution equation and singularity tracking}

We solve transformed system  \eqref{CLM_q} with $L=1$ using pseudo-spectral Fourier method based on the Fourier series representation \eqref{trunc_for} similar to Section 8 of \cite{LushnikovSilantyevSiegelJNonlinSci2021} and Section 7 of \cite{AmbroseLushnikovSiegelSilantyevNonlin2024}. Derivatives, the periodic Hilbert transform and the dissipation term are computed by wavenumber multiplication in Fourier space. Time stepping is performed using an 11-stage explicit Runge-Kutta method of $8th$ order \cite{RK8_CooperVerner72} with adaptive time step determined by the condition $\Delta t = CFL \cdot  \min[\Delta q/(a \max_q |(1+\cos q) u(q,t)|), 1/\max_q |(1+\cos q)u_q(q,t)|, (\Delta q)^2/ \nu ]$, where $\Delta q=2\pi/N$ and the constant $CFL$ is chosen as $1/16, 1/32$ or $1/64$ ensuring both numerical stability and that the error in time-stepping is near round-off.

The decay of the Fourier spectrum is checked at the end of every time step, and if $|\hat{\omega}_k(t)|$ is larger than numerical round-off at $|k| \sim N/2$,  the simulation is ``rewound''  one time step backward, $N$ increased by a factor of $2$ via zero padding (i.e., Fourier interpolation),  and the time step is adjusted before time-stepping is continued. Rewinding helps avoid accumulation of error from the tails of the spectrum not being fully resolved.

Unless noted otherwise, for most of our simulation we used two-pole initial condition
\be  \label{initial_data}
\omega_0(q)=\I A \left( \frac{1}{(\tan(\frac{q}{2})-\I V_c)^2} - \frac{1}{(\tan(\frac{q}{2})+\I V_c)^2} \right).
\ee
with $A$ being initial amplitude and $V_c$ being initial distance to the singularity from the real line in $x$-space. This initial condition represents an odd real-valued periodic analytic function in $q$-space with the strip of analyticity of width $2\arctanh(V_c)$ and negative slope at $q=0$. We usually choose $A=8$ and $V_c$ to be $1/2$ or $1$, with $V_c=1$ the initial condition \eqref{initial_data} becoming $\omega_0(q)= -A (\sin q +\sin(2q)/2)$ which is an odd entire function in $q$-space.

Two complementary methods are employed to detect singularities in the complex plane. The first method uses a least squares fit of the asymptotic Fourier decay \cite{CarrierKrookPearson1966}
\be \label{FCdecay}
|\hat{\omega}_k(t)| \approx \Theta(t) \frac{e^{-\delta(t) |k|}}{|k|^{p(t)}}
\ee
for $|k|\gg 1$, where $\Theta(t), \delta(t)>0$ and $p(t)$ are fitting parameters. The value of $\delta(t)$ gives the distance at time $t$ of the (single) closest complex singularity in $\omega(q,t)$ to the real line in $q$-space, and $p(t)$ is related to the type or power of singularity.
If the closest singularity to the real line has the power law form $(q- q_c)^{-\gamma}$, then $\delta=|Im(q_c)|$  and $p=1-\gamma$.
 To convert the distance of the closest singularity to the distance to the real line in $x$-space, we use $\delta_x=\tanh(\delta/2)$, assuming $Re(q_c)=0$, which is true for most of our simulations, including those that start from odd initial conditions. For more details see \cite{LushnikovSilantyevSiegelJNonlinSci2021,
SulemSulemFrischJCompPhys1983, BakerCaflischSiegelJFM1993, Pugh1990}.

The second method for detecting complex singularities makes use of analytical continuation based on rational interpolants. Specifically, we employ a modified version of the AAA algorithm originally due to Nakatsukasa et al. \cite{TrefethenAAA}. This has the advantage of providing a structure of complex singularities beyond the one closest to the real line, although $|Im(q_c)|$ and $\gamma$ can be determined more accurately by Fourier fitting than via the AAA algorithm.
See Section 10 of \cite{LushnikovSilantyevSiegelJNonlinSci2021} 
for more details on the AAA algorithm employed here.

In the next section we present the results of these direct time-dependent numerical simulations of the system \eqref{CLM_q}.

 \subsection{Validation}

 In the inviscid case
$\nu=0$, the numerical methods were thoroughly validated in \cite{LushnikovSilantyevSiegelJNonlinSci2021} through comparison with exact solutions and by verifying consistency between the time-dependent solver and the Petviashvili iteration method.
For the viscous case $\nu=1$, the methods are validated by comparison with Schochet's exact  solution
\eqref{Schochet_soln}-\eqref{tildev1} when $a=0$, and by checking consistency between the time-dependent and self-similar solutions for other values of $a$.

\section{Numerical results}
\label{sec:Numericalresults}

The numerical results are organized by ranges of
$a$, within which distinct behavior is observed.

\subsection{$-\infty< a <0$}

\begin{figure}[ht]
\center
\hspace{-.3in}
\includegraphics[width=.5\textwidth]{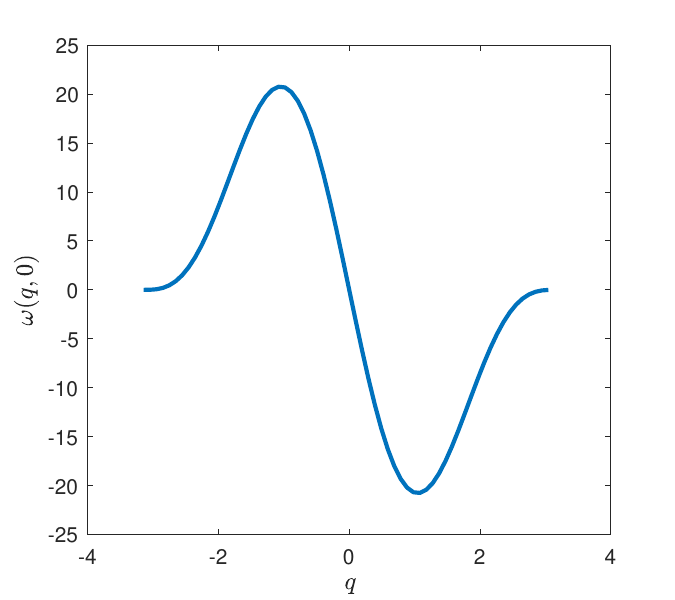}
\includegraphics[width=.5\textwidth]{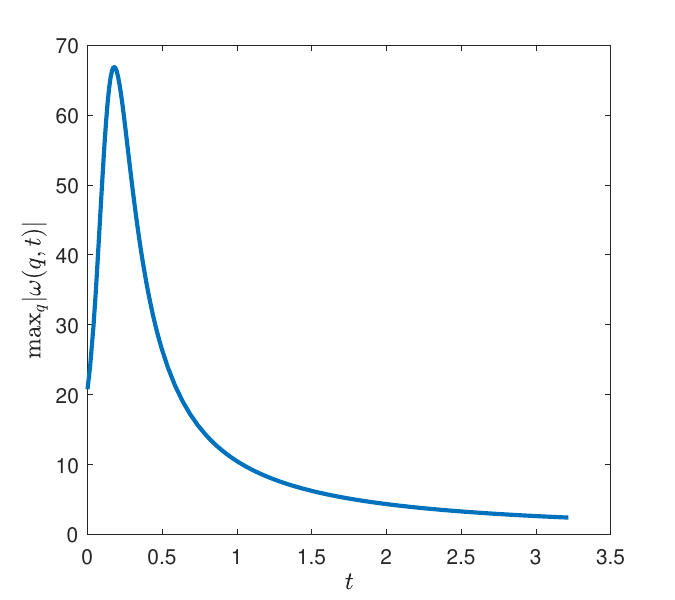}
\caption{Numerical solution of the system \eqref{CLM_q} with $a=-0.1$, starting from initial condition \eqref{initial_data} with $A=16, V_c=1$. Left: Initial condition. Right: Plot of $\max_q|\omega(q,t)|$ versus $t$.}
\label{a-0.1_fig}
\end{figure}

We find global-in-time existence for this range of $a$.
For example, starting from an initial condition of type \eqref{initial_data} the solution of the system \eqref{CLM_q} eventually decays (even though it might have some transient growth) for any initial amplitude $A$. See Figure \ref{a-0.1_fig} for one such numerical simulation.

The Petviashvili iteration method fails to converge for this range of
$a$, providing further evidence that (stable) blowup does not occur. We applied the iteration schemes corresponding to scaling regimes \e{alphabetaregimeviscous} and \e{alphabetaregimeSchochet};
several forms of initial data were tested, and in each case the residual either saturates or diverges. Scaling regime \e{alphabetaregimeinviscid} is not relevant here, since $\alpha>1/2$ for inviscid-type blowup when $-\infty< a <0$, which is outside of this regime's range of validity.

These results do not exclude the possibility of structurally unstable blowup; see \cite{wang2023} for further discussion.

\subsection{$a=0$}

When $a = 0$, both time-dependent simulations and Petviashvili
iterations indicate finite-time self-similar blowup of Schochet type,
described by \eqref{eqn:selfsim}--\eqref{tildev1}. 

\begin{figure}[!htbp]
\center
\hspace{-.3in}
\includegraphics[width=.49\textwidth]{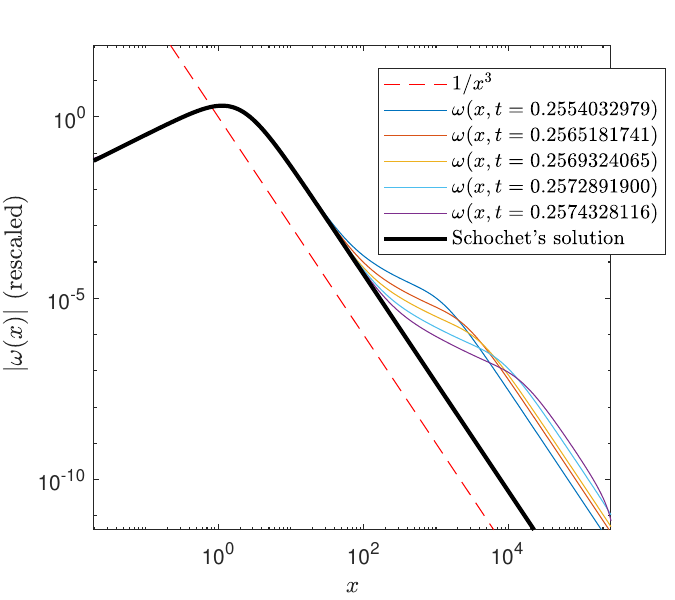}
\includegraphics[width=.49\textwidth]{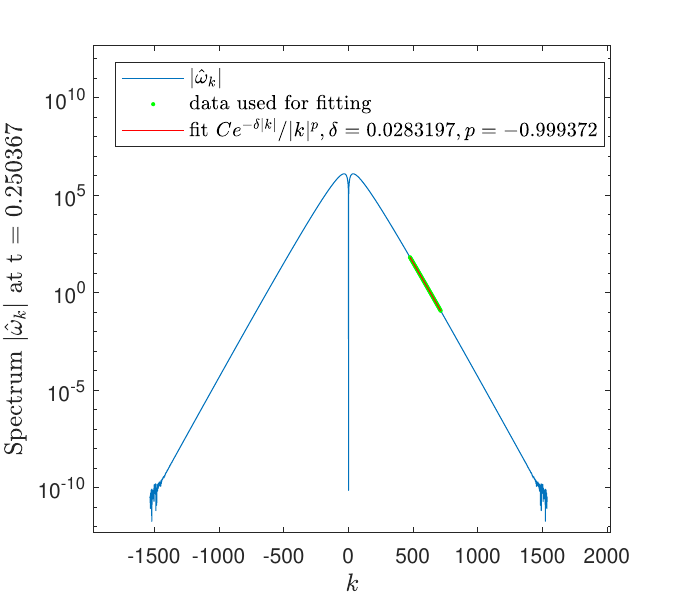}
\caption{Numerical solutions of the system \eqref{CLM_q} with $a=0$, starting from initial condition of type \eqref{initial_data} with $A=16,V_c=1$.
Left: Profiles of the numerical solution for various $t$ and the Schochet similarity solution \eqref{fpman1}, rescaled to match their maximums at $x=1$. The tails of the numerical solution approach the scaling $\sim x^{-3}$, similar to the Schochet similarity solution \eqref{fpman1}, as $t \rightarrow t_c$.
Right: Fully resolved spectrum $|\hat{\omega}_k|$ of the numerical solution at $t = 0.250367$ with the fit \eqref{FCdecay} indicating $p \approx -1$ corresponding to a second order pole singularity.}
\label{Schochet_simulation}
\end{figure}

\begin{figure}[!htbp]
\center
\hspace{-.3in}
\includegraphics[width=.49\textwidth]{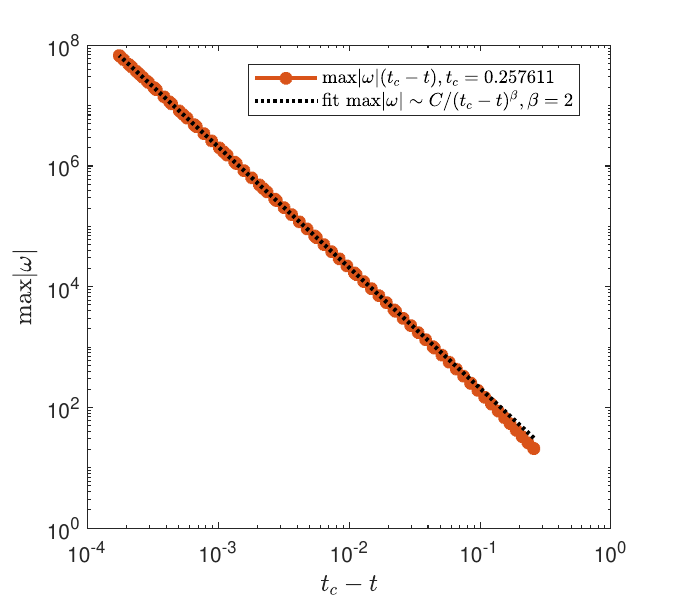}
\includegraphics[width=.49\textwidth]{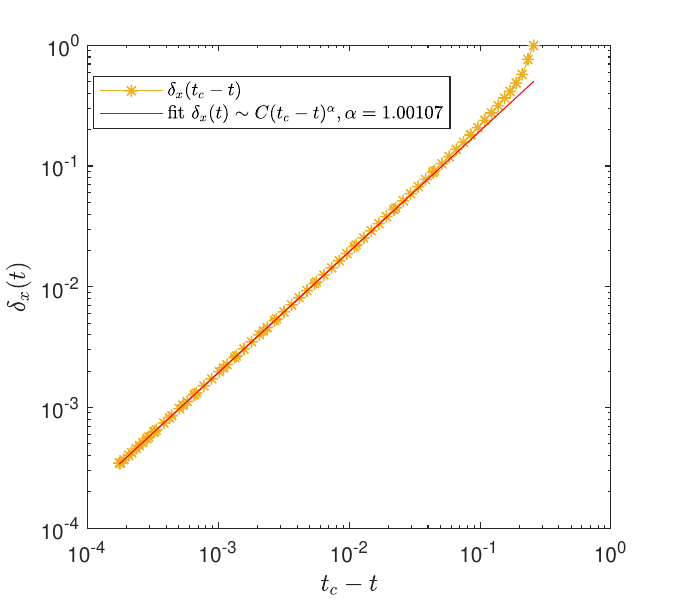}
\caption{Time-dependent solutions of \eqref{CLM_q} with $a=0$ and initial data
of type \eqref{initial_data} with $A=16$, $V_c=1$. 
Left: Maximum of $|\omega(x,t)|$ as a function of $(t_c-t)$ and the corresponding fit showing scaling exponent $\beta \approx 2$.
Right: Distance to the closest singularity in $x$-space as a function of time, $\delta_x(t)$, and the corresponding fit showing scaling exponent $\alpha \approx 1$. Both exponents match the
Schochet similarity solution \eqref{fpman1}.}
\label{Schochet_simulation2}
\end{figure}

We  verified that for $a=0$ starting from Schochet's IC \eqref{Schochet_soln}-\eqref{A_eqn} the numerical solution of the time-dependent equation \eqref{CLM_q}, which is the transformed version of \eqref{CLM}, follows the exact Schochet's solution \eqref{Schochet_soln}-\eqref{x1_eqn} up to numerical round off error.
Starting from a either a general initial condition or initial condition of type \eqref{initial_data} the numerical solution of the time-dependent equation \eqref{CLM_q} approaches the Schochet similarity solution \eqref{fpman1}, see Figures \ref{Schochet_simulation} and \ref{Schochet_simulation2}.

\subsection{$0<a < a_d$} \label{sec:viscous_regime_numerics}

\begin{figure}[ht]
\vspace{.1in}
\hspace{-.3in}
\begin{overpic}[width=1.05\textwidth]{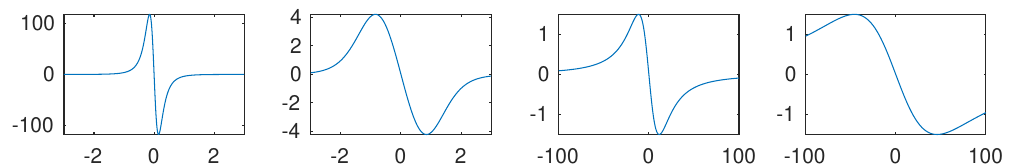}
  \put(3,17){\textbf{(a)}}
  \put(-1,9){$f(\xi)$}
  \put(27,17){\textbf{(b)}}
  \put(52,17){\textbf{(c)}}
  \put(77,17){\textbf{(d)}}
\end{overpic}
\caption{Viscous similarity profiles $f(\xi)$ computed by Petviashvili
iteration for (a)~$a = 10^{-3}$, (b)~$a = 10^{-1}$, (c)~$a = 0.38$,
and (d)~$a = 0.386074 \approx a_d$. As $a$ decreases from $a_d$
toward zero, the profile narrows and grows in amplitude, consistent
with  the scalings $\xi_c \propto a^{1/3}$ and
$f_{\max} \propto a^{-2/3}$ from \eqref{xiadef} combined with 
the Schochet profile \eqref{fpman1}.
}
\label{fplot2_fig}
\end{figure}

Similarity solutions for  $0<a < a_d$ fall in regime (i) given by  \eqref{alphabetaregimeviscous}, for which the governing equation is \eqref{sim_soln_f}.
Figure \ref{fplot2_fig} shows the similarity solutions computed from \eqref{f_eqn_q}, which is the transformed version of \eqref{sim_soln_f},   by Petviashvili iteration for several values of $a$. This provides an overview of the self-similar blow-up profiles throughout the interval $0<a < a_d$.

Panel (a) corresponds to $a=10^{-3}$ and exhibits a relatively large maximum value, $f_{\max}$, together with a small half-width, $\xi_{\max}=\arg\max |f(\xi)|$.  As $a$ increases (panels (b)--(d)), $f_{\max}$ decreases monotonically, approaching $1.492$ as $a\to a_d$, while the half-width $\xi_{\max}$ increases without bound, i.e., $\xi_{\max}\to\infty$ in this limit.
These features are consistent with the secondary self-similarity in $a$, discussed in
Section~\ref{sec:secondary}. 

As noted above, the similarity exponents throughout this regime are $\alpha=1/2$ and $\beta=1$. These exponents are discontinuous at $a=0$, where the similarity solution changes from the scaling law \eqref{alphabetaregimeviscous} to \eqref{alphabetaregimeSchochet}, but remain continuous at $a=a_d$, where the scaling changes from \eqref{alphabetaregimeviscous} to \eqref{alphabetaregimeinviscid}. By analogy with equilibrium phase transitions, we refer to the transition at $a=0$ as a first-order phase transition, since the similarity exponents change discontinuously, whereas the transition at $a=a_d$ is referred to as a second-order phase transition because the exponents vary continuously across the transition.

\subsubsection{$a \to 0^+$: secondary self-similarity in $a$} \label{sec:a_to_zero}

\begin{figure}[ht]
\center
\includegraphics[width=.48\textwidth, valign=t]{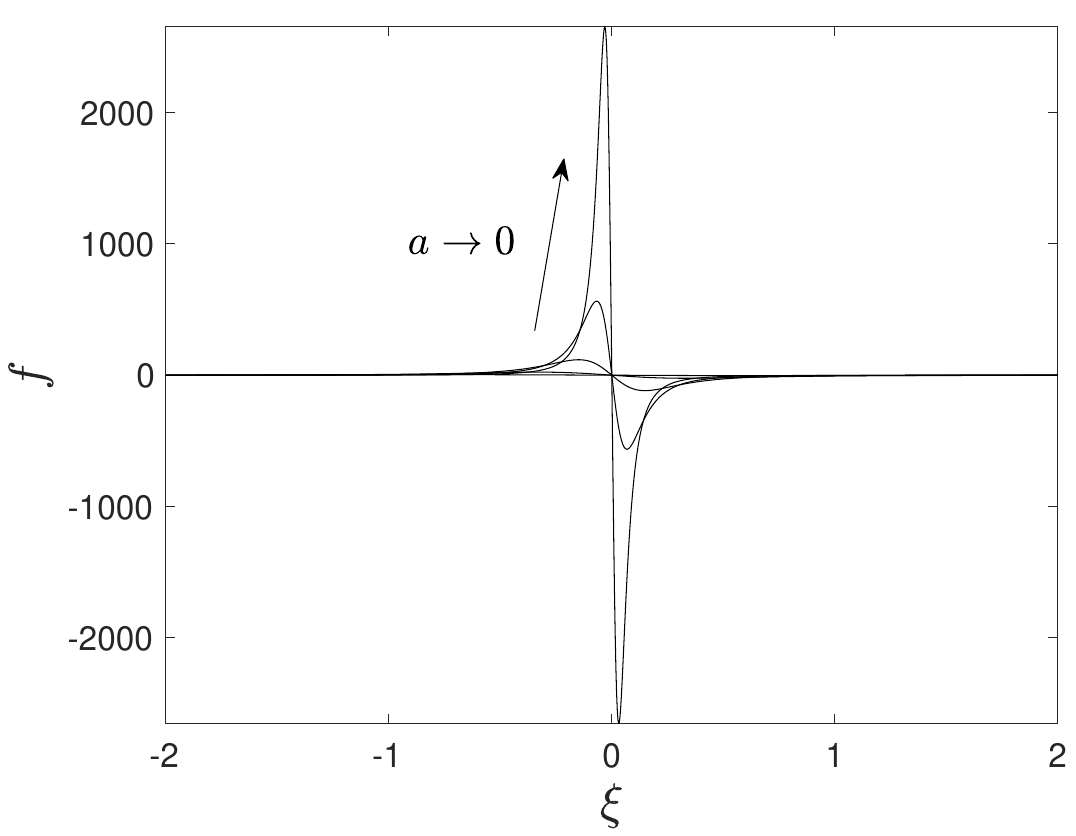}
\includegraphics[width=.48\textwidth, valign=t]{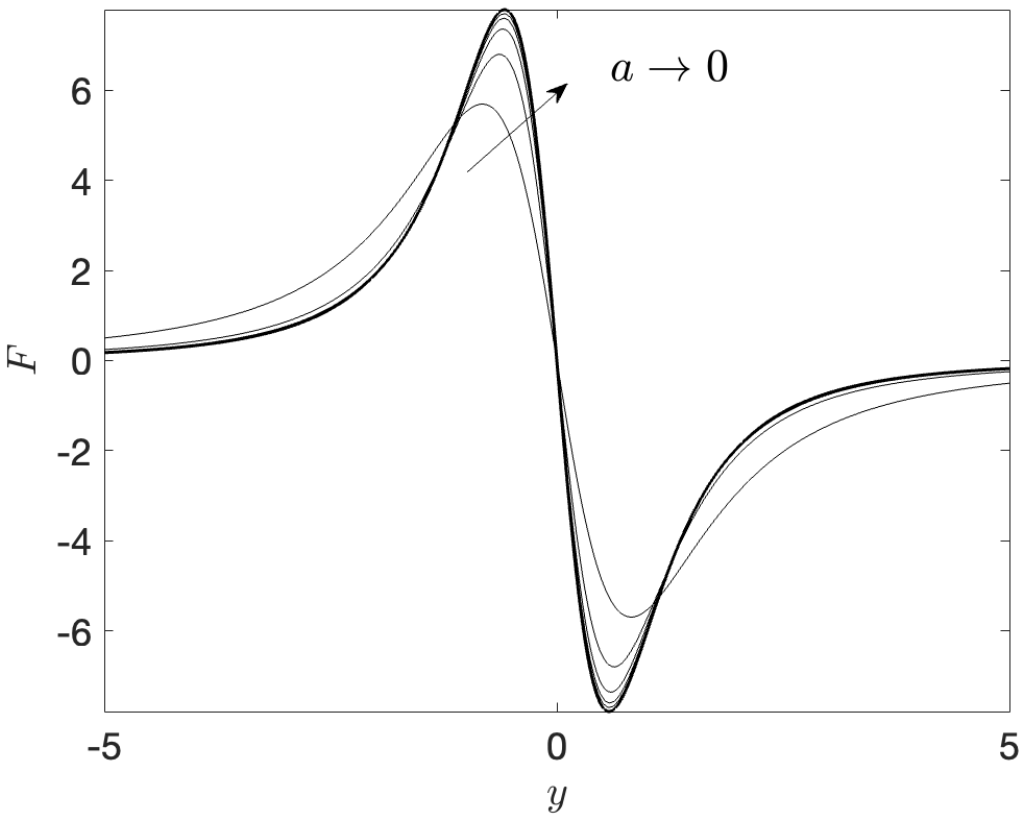}
\caption{Left: Similarity profiles $f(\xi)$ satisfying \eqref{sim_soln_f} for
$a = 10^{-k}$, $k = 1, \ldots, 5$. Right: Rescaled profiles $F(y)$
from \eqref{Fydef} with $\xi_c = 2.5019\ldots\, a^{1/3}$, for the same
values of $a$. The thick curve is the rescaled Schochet profile $F_S$
\eqref{Fpman1}. The computed profiles collapse onto $F_S$ as
$a \to 0^+$.
}
\label{numerical_sim_soln}
\end{figure}

Figure~\ref{numerical_sim_soln}~(left) shows similarity profiles
satisfying \eqref{sim_soln_f} for $a = 10^{-k}$, $k = 1, \ldots, 5$.
As $a \to 0^+$, the width $\xi_{\max}$ decreases and the amplitude
$f_{\max}$ increases, reflecting the secondary self-similarity in $a$
described in Section~\ref{sec:secondary}.
Figure~\ref{numerical_sim_soln}~(right) shows the same profiles
rescaled via \eqref{Fydef}, with $\xi_c = \mu_0^{-1/3} a^{1/3}
= 2.5019\ldots\, a^{1/3}$ given by the leading-order term of
\eqref{xiadef}. This is the rescaling \eqref{a_rescale}, \eqref{pq}
with $a$ replaced by $a/\mu_0$. The rescaled profiles collapse onto a
single curve (thick line), which nearly coincides with the $k = 5$
profile. This limiting curve is the leading-order solution of
\eqref{Feqdef} as $a \to 0^+$, namely the rescaled Schochet solution
$F_S$ in \eqref{Fpman1}. The agreement confirms the secondary
similarity structure.

\begin{figure}[ht]
\center
\includegraphics[width=.65\textwidth]{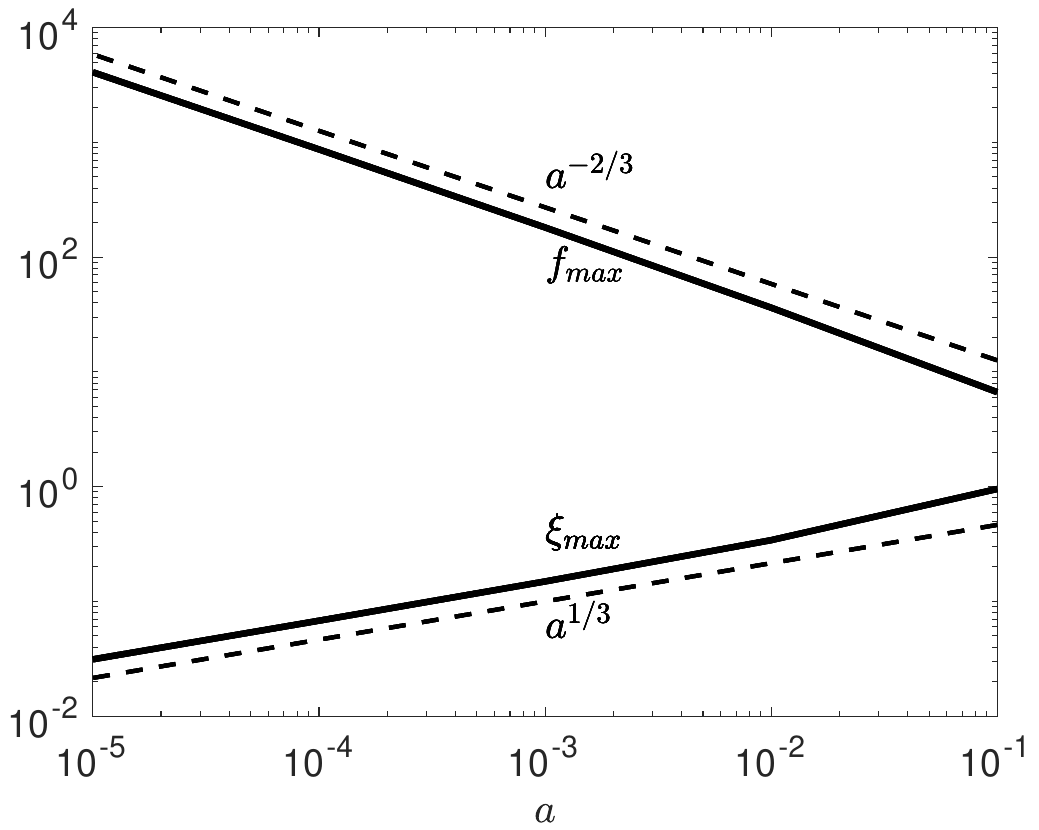}
\caption{Log-log plot of $f_{max}$ and $\xi_{max}$  versus $a$ in the solution to \eqref{sim_soln_f}, demonstrating the scaling $f_{max} \sim a^{-2/3}$ and $\xi_{max} \sim a^{1/3}$ as $a \rightarrow 0$.  }
\label{scaling_exponents}
\end{figure}

The rescaling \eqref{a_rescale} implies that
\[
f_{\max} \sim a^\eta, \qquad \xi_{\max} \sim a^{\lambda},
\]
as $a \to 0^+$, with the constraint \eqref{eta_lambda_relation} that
$\eta = -2\lambda$. Figure~\ref{scaling_exponents} plots $f_{\max}$
and $\xi_{\max}$ against $a$ over the range
$10^{-5} \leq a \leq 10^{-1}$ on a log-log scale. The observed
power-law behavior provides further evidence for the scaling
\eqref{a_rescale} with similarity exponents \eqref{pq}, i.e.,
$\lambda = 1/3$ and $\eta = -2/3$.

\begin{figure}[ht]
\center
\includegraphics[width=.46\textwidth]{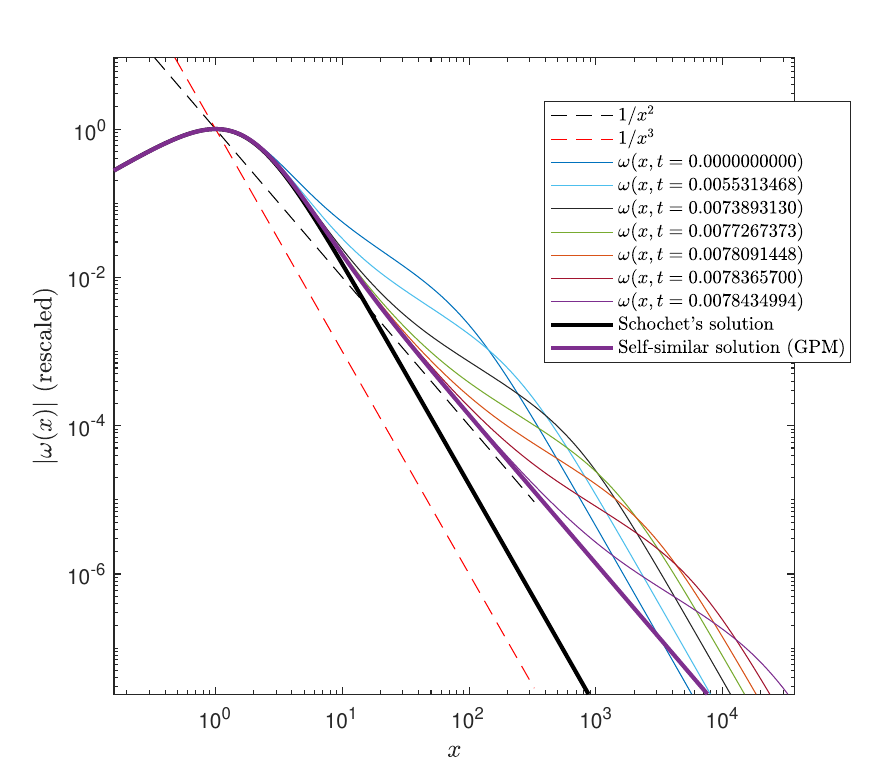}
\includegraphics[width=.51\textwidth]{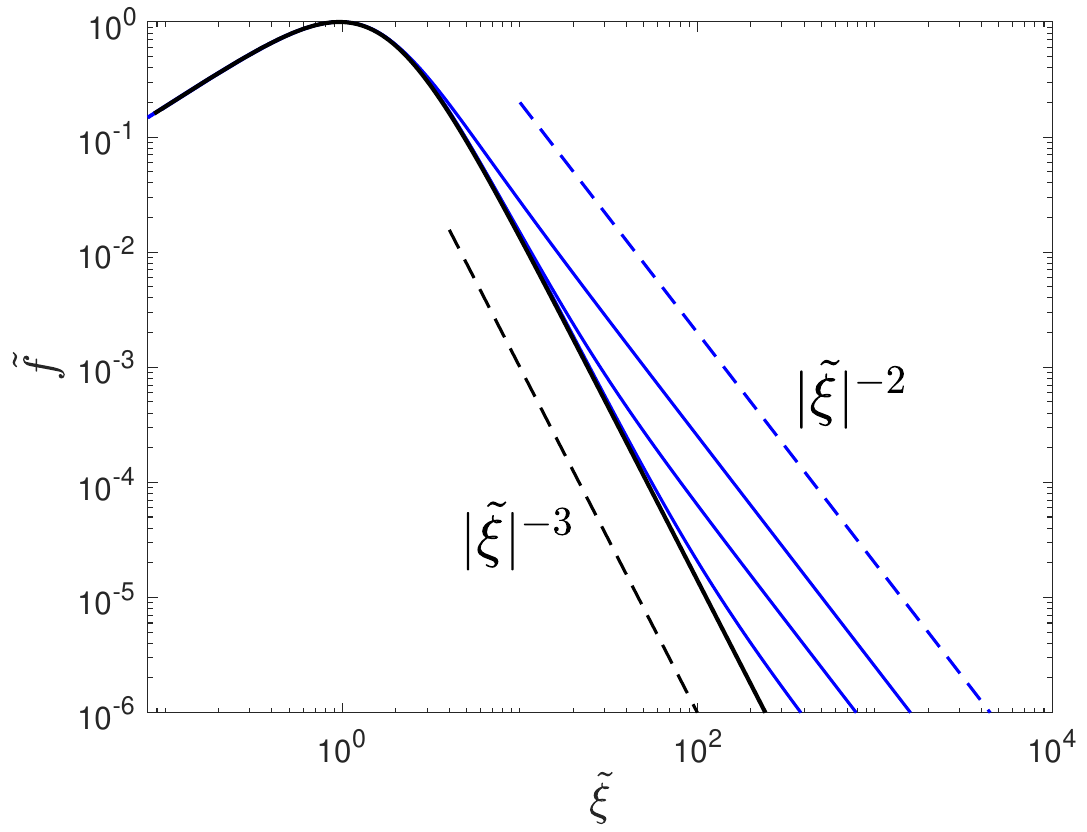}
\caption{
%
Left: Numerical solution of \eqref{CLM_q} for $a = 10^{-2}$ at
several times approaching $t_c$ (colored curves), compared to  the Schochet
similarity solution \eqref{fpman1} (black), and the similarity
profile computed from \eqref{f_eqn_q} (purple), all rescaled so that
their maxima coincide at $x = 1$. As $t \to t_c$, the tails approach
the $|x|^{-2}$ decay of the similarity profile, although the initial
condition decays as $|x|^{-3}$.
Right: Rescaled similarity profiles $\tf(\txi)$ for $\txi > 0$ at
$a = 10^{-1}, 10^{-3}, 10^{-5}$ (blue), normalized so that
$\tf_{\max} = \txi_{\max} = 1$, and the Schochet solution $\tf_S$
(black). The profiles decay as $|\txi|^{-2}$, in agreement with
\eqref{asymptotics}, and converge nonuniformly to $\tf_S$, which
decays as $|\txi|^{-3}$.}
\label{logfig}
\end{figure}

Time-dependent numerical simulations of \eqref{CLM} confirm that the
self-similar blowup is stable. For example, the left panel of
Figure~\ref{logfig} shows that for $a = 10^{-2}$, the time-dependent
solution converges as $t \to t_c$ to the similarity profile computed
from \eqref{f_eqn_q} using the Generalized Petviashvili Method (purple
curve). The profiles are rescaled so that their maxima coincide at
$x = 1$. Convergence is slowest in the tails ($x \gg 1$), which
eventually also approach the similarity profile as $t \to t_c$.

The similarity profiles themselves, in turn, approach the Schochet
solution as $a \to 0^+$. This secondary self-similarity in $a$ is
illustrated in the right panel of Figure~\ref{logfig}, which presents
log-log plots of $\tf(\txi)$ for $\txi > 0$ at
$a = 10^{-1}, 10^{-3}, 10^{-5}$. The profiles are rescaled so that
$\tf_{\max} = \txi_{\max} = 1$, which is equivalent to the rescaling
\eqref{a_rescale} with similarity exponents \eqref{pq}, up to a constant factor. The observed
far-field decay $\tf(\txi) \sim |\txi|^{-2}$ agrees with the
theoretical prediction \eqref{asymptotics}. As $a \to 0^+$, the tails
converge nonuniformly to the tail of the Schochet solution, which
decays more rapidly as $\tf_S(\txi;\txi_c) \sim |\txi|^{-3}$.


\begin{figure}[!htbp]
\center
\hspace{-.3in}
\includegraphics[width=.70\textwidth]{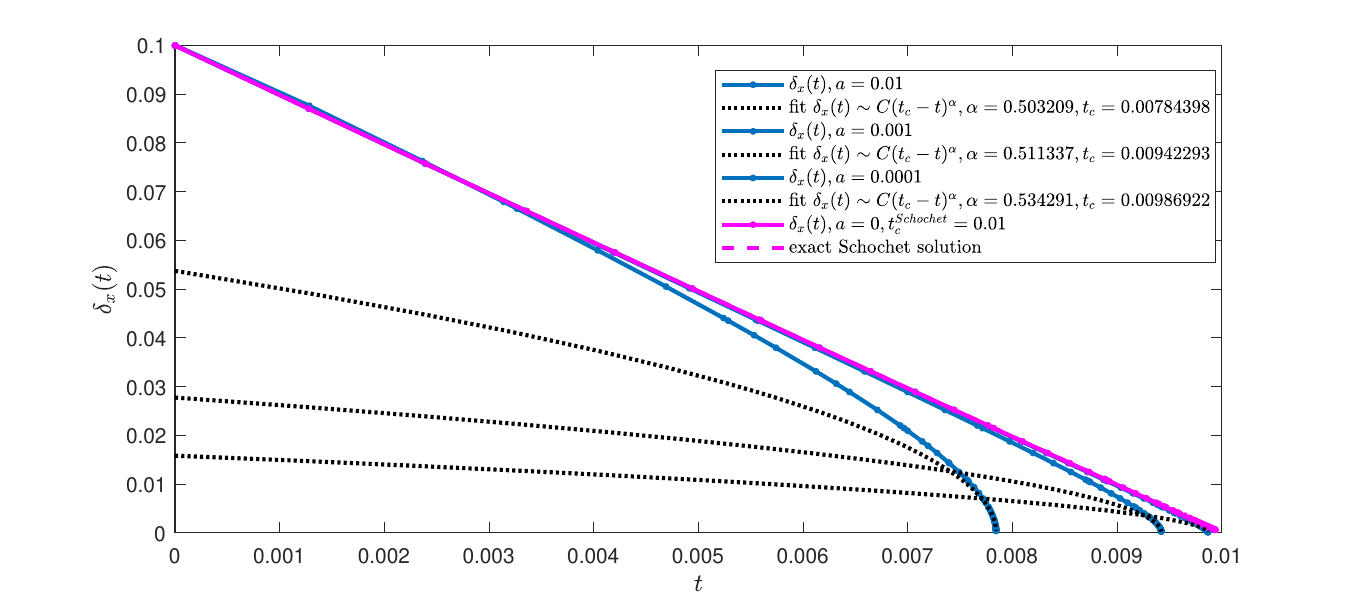}
\caption{Distance $\delta_x(t)$ from the real line to the closest complex
singularity in $x$-space for numerical solutions of \eqref{CLM_q}
with $a = 0, 10^{-2}, 10^{-3}, 10^{-4}$, together with the
corresponding fits. The initial condition is
\eqref{Schochet_soln}--\eqref{A_eqn} with
$t_c^{\mathrm{Schochet}} = 0.01$, $x_1(0) = -0.1\I$, and
$x_2(0) = -\tfrac{5}{12}\, t_c^{\mathrm{Schochet}} K_+ / x_1(0)$.
For $a = 0$, the numerical solution (solid purple) is shown together
with the exact solution \eqref{Schochet_soln}--\eqref{x1_eqn} (dashed
purple). }
\label{a0-00001_fig}
\end{figure}

Direct numerical simulation of \eqref{CLM} as $a \to 0^+$
provide further evidence that, in this limit, self-similar blowup proceeds according to the 
Schochet similarity profile $\tf_S(\txi;\txi_c)$ but with different similarity exponents. Figure~\ref{a0-00001_fig} plots the distance $\delta_x(t)$ of the
closest complex singularity in $x$-space to the real line for a
decreasing sequence of $a$, obtained from time-dependent simulation and Fourier singularity fits. As $a$ decreases, the singularity
trajectory increasingly follows that of the $a = 0$ Schochet solution
(dashed purple curve, nearly coincident with the solid purple curve),
but departs from it as $t \to t_c$. This departure marks the
crossover of the similarity exponents from $(\alpha,\beta) = (1,2)$ in
the Schochet regime \eqref{alphabetaregimeSchochet} to
$(\alpha,\beta) = (1/2,1)$ in the viscous regime
\eqref{alphabetaregimeviscous}.

\begin{figure}[!htbp]
\center
\hspace{-.3in}
\includegraphics[width=.5\textwidth]{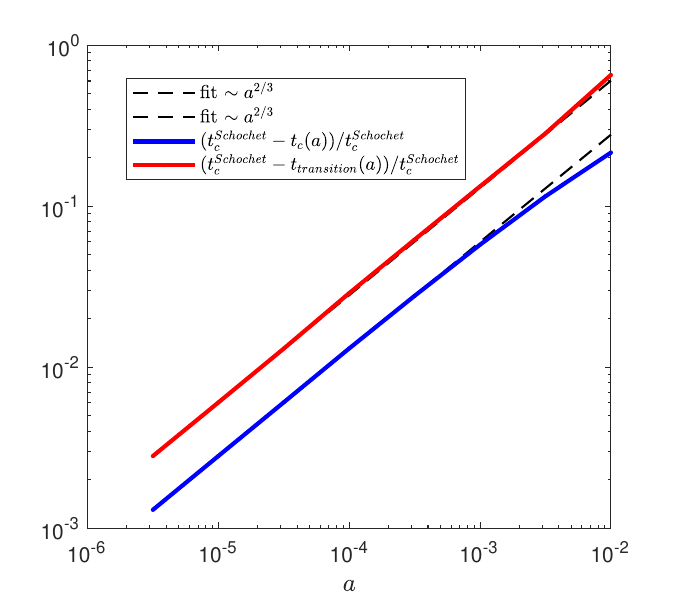}
\includegraphics[width=.5\textwidth]{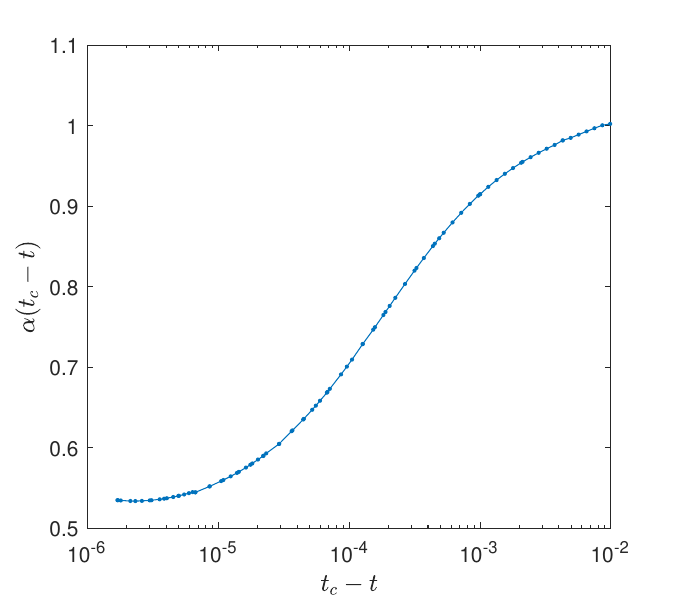}
\caption{
Left: Relative differences
$\bigl(t_c^{\mathrm{Schochet}} - t_c(a)\bigr)/t_c^{\mathrm{Schochet}}$
and
$\bigl(t_c^{\mathrm{Schochet}} - t_{\mathrm{transition}}(a)\bigr)/t_c^{\mathrm{Schochet}}$
versus $a$ for solutions of \eqref{CLM_q} with
$3.6 \times 10^{-5} \le a \le 0.1$ and the initial condition of
Figure~\ref{a0-00001_fig}. Here $t_c^{\mathrm{Schochet}}$ is the
collapse time for $a = 0$, and $t_{\mathrm{transition}}(a)$ is the
time at which $\alpha(t)$ decreases through $3/4$. Both differences				   
scale as $a^{2/3}$ (fits shown).		  
Right: $\alpha(t) = d\log\delta_x / d\log(t_c - t)$ versus $t$ for
$a = 10^{-4}$, where $\delta_x$ is the distance from the real line to
the nearest complex singularity. Its accuracy degrades as $t \to t_c$,				 
since $t_c$ is estimated by extrapolating the data.}
\label{tc_vs_a_fig}
\end{figure}

Figure~\ref{tc_vs_a_fig} shows that as $a \to 0^+$, both the collapse
time $t_c(a)$ and the transition time $t_{\mathrm{transition}}(a)$
approach the Schochet collapse time $t_c^{\mathrm{Schochet}}$ for $a = 0$. Here
$t_{\mathrm{transition}}(a)$ is the time at which the instantaneous
exponent $\alpha(t)$ crosses $3/4$, marking the crossover from the
Schochet regime \eqref{alphabetaregimeSchochet} ($\alpha = 1$,
$\beta = 2$) to the viscous regime \eqref{alphabetaregimeviscous}
($\alpha = 1/2$, $\beta = 1$). Both differences
$t_c^{\mathrm{Schochet}} - t_c(a)$ and
$t_c^{\mathrm{Schochet}} - t_{\mathrm{transition}}(a)$ scale as
$a^{2/3}$, in agreement with the crossover estimate
$t_c - t \propto a^{2/3}$ derived in Section~\ref{sec:Asymptoticsimilaritysolutionall1}.

\subsubsection{$a \rightarrow a_d^-$: secondary self-similarity in $a_d-a$} \label{sec:a_to_ad}

\begin{figure}[ht]
\center
\includegraphics[width=.48\textwidth, valign=t]{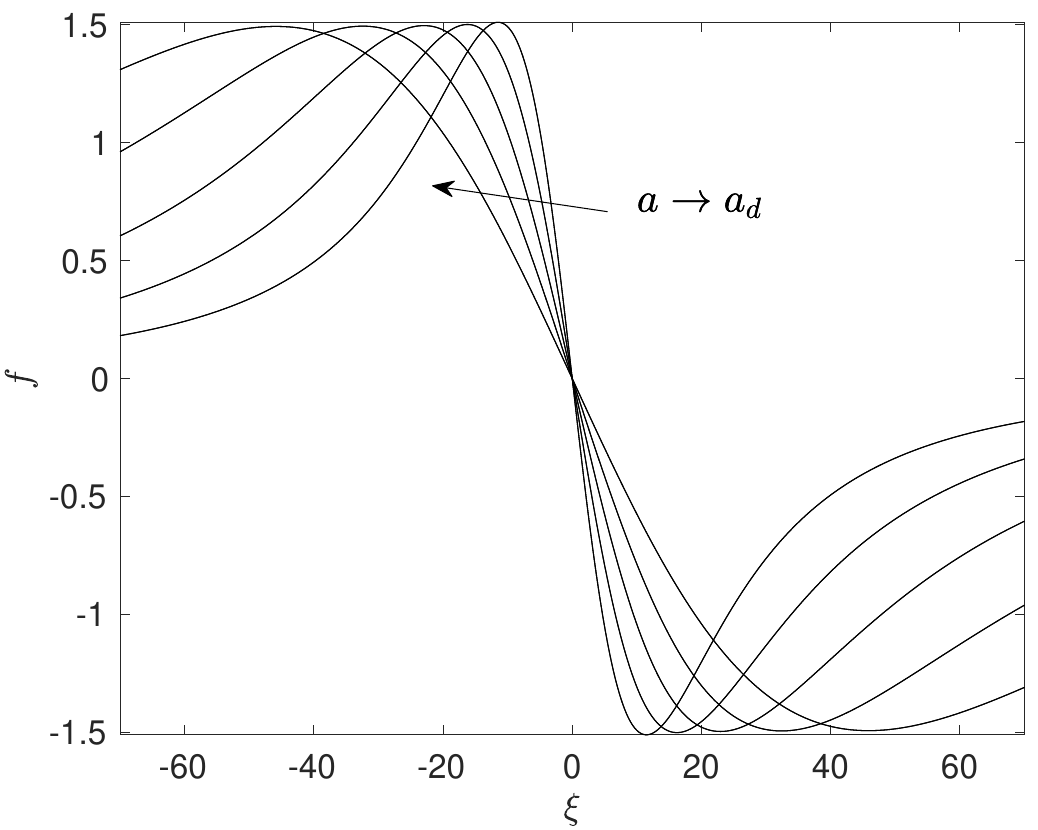}
\includegraphics[width=.48\textwidth, valign=t]{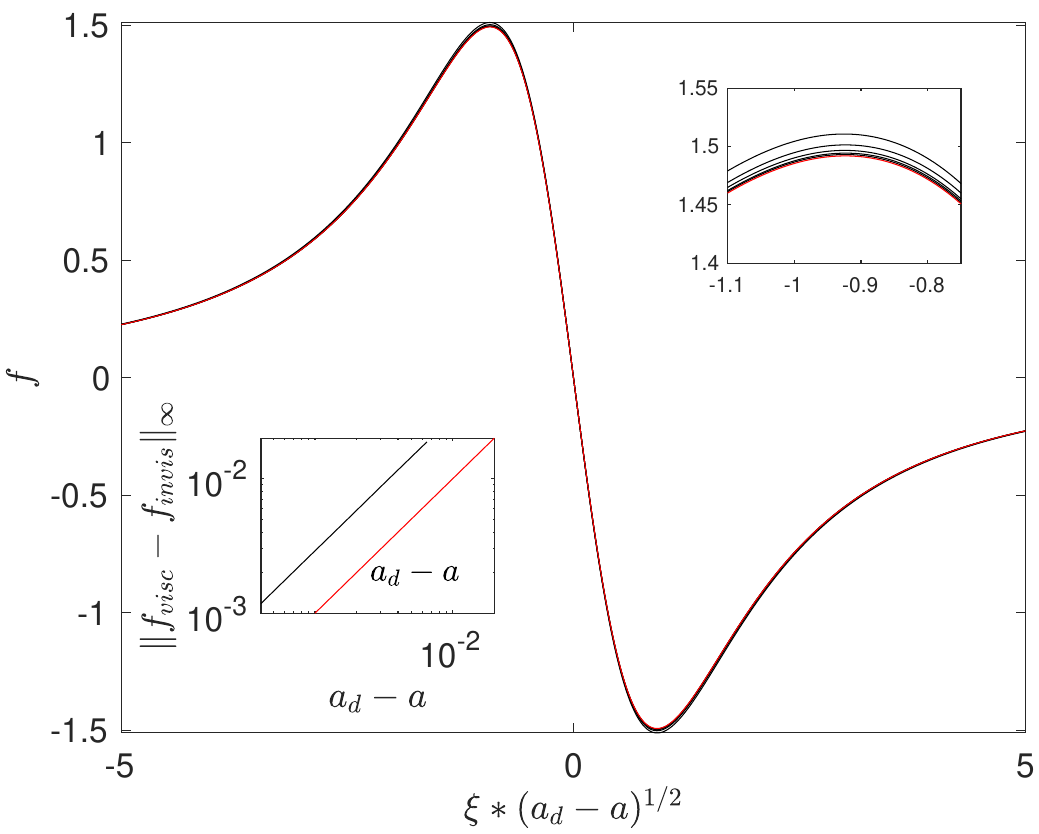}
\caption{
Left: Similarity profiles $f(\xi)$ satisfying \eqref{sim_soln_f} for
$a = 0.38,\, 0.3832,\, 0.3849,\, 0.3857,\, 0.3861$, approaching
$a_d^-$. As $a \to a_d^-$, the half-width $\xi_{\max}$ diverges while
the amplitude $f_{\max}$ approaches $1.492$.
Right: The same profiles plotted against the rescaled variable
$\tilde{\xi} = \xi\,(a_d - a)^{1/2}$. As $a \to a_d^-$, they collapse
onto the inviscid similarity profile (red), with an error of order
$a_d - a$. The upper inset shows a close-up of the profiles. The lower
inset plots the error versus $a_d - a$ on a log-log scale, confirming
a slope of $1$.}
\label{ad_sim1}
\end{figure}

Figure~\ref{ad_sim1}(left) shows the  profiles $f(\xi)$ of the
similarity solutions to  \eqref{sim_soln_f} for $a$ near
$a_d = 0.386487938485\ldots$, the upper limit of the viscous regime
\eqref{alphabetaregimeviscous}. As $a \to a_d^-$, the width of the
profiles, measured by $\xi_{\max}$, grows without bound, while the
amplitude approaches the finite limit $f_{\max} \approx 1.492$.

As shown analytically in Section~\ref{sec:Second-order-phase-transition},
these similarity solutions exhibit a secondary similarity structure
with respect to $a_d - a$ as $a \to a_d^-$, given by \eqref{a_to_ad}
with similarity exponents $\rho = 0$ and $\chi = -1/2$. Since
$\rho = 0$, only the independent variable is rescaled, with
$\tilde{\xi} = \xi\,(a_d - a)^{1/2}$.
Figure~\ref{ad_sim1}~(right) shows the profiles $f(\tilde{\xi})$ for
the same values of $a$ as in Figure~\ref{ad_sim1}~(left). As
$a \to a_d^-$, the rescaled profiles collapse onto a single curve
(red). This curve is the inviscid similarity solution at $a = a_d$,
rescaled in $\xi$ so that the location of its maximum matches that of
the limiting viscous profile. Such a rescaling is allowed because the inviscid equation
\eqref{similarity_case_3} is invariant under rescaling of $\xi$ (see
Section~\ref{sec:Second-order-phase-transition} and
\cite{LushnikovSilantyevSiegelJNonlinSci2021}). The lower inset confirms the scaling
$\|f_{\mathrm{viscous}} - f_{\mathrm{inviscid}}\|_\infty \propto |a_d - a|$
predicted by \eqref{xitildedef1onehalf}.

Inviscid similarity solutions were investigated numerically in \cite{LushnikovSilantyevSiegelJNonlinSci2021} and analytically in \cite{HuangQinWangWei2024}, where it was shown that the primary similarity exponent $\alpha$ depends on $a$, while the other primary exponent is $\beta=1$. At $a=a_d$, the inviscid similarity exponent satisfies $\alpha(a_d)=1/2$, which coincides with the viscous similarity exponent $\alpha$. Thus, at $a=a_d$, the primary similarity exponents of the viscous and inviscid solutions coincide, with $\alpha=1/2, \beta=1$ in both cases. Since the similarity exponents vary continuously, the transition from viscous to inviscid similarity behavior is analogous to a continuous, or ``second-order,'' phase transition.

\begin{figure}[ht]
\center
\includegraphics[width=.48\textwidth, valign=t]{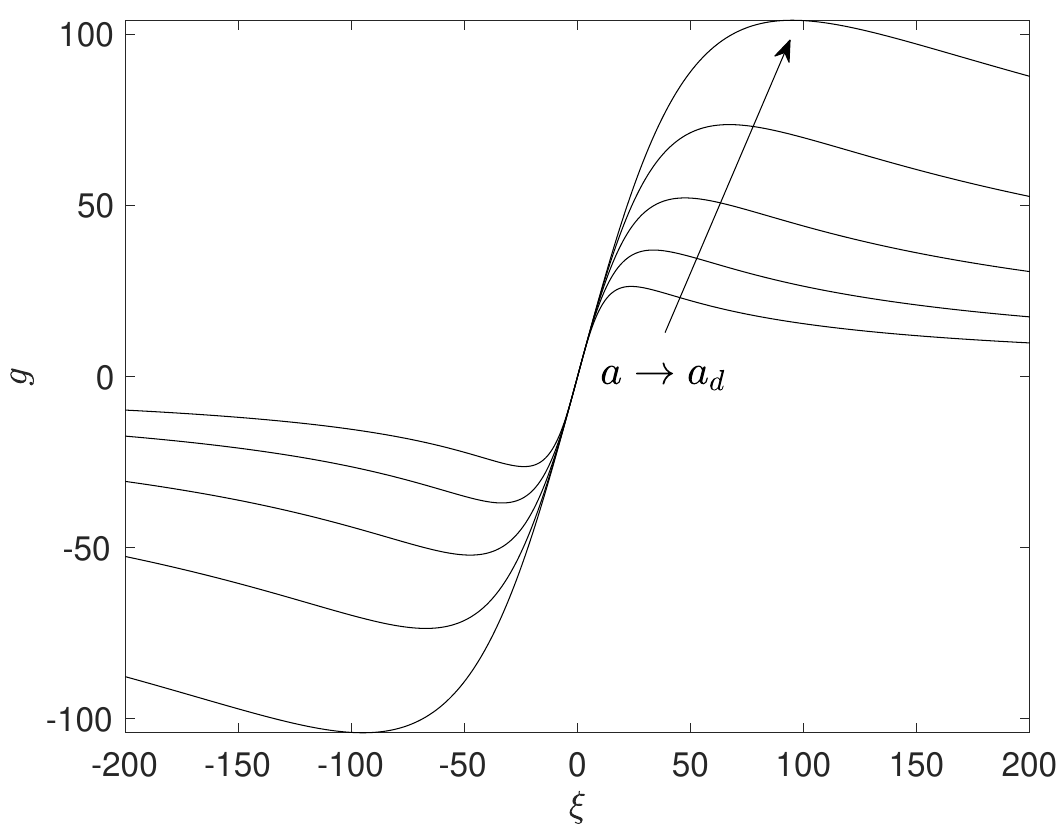}
\includegraphics[width=.48\textwidth, valign=t]{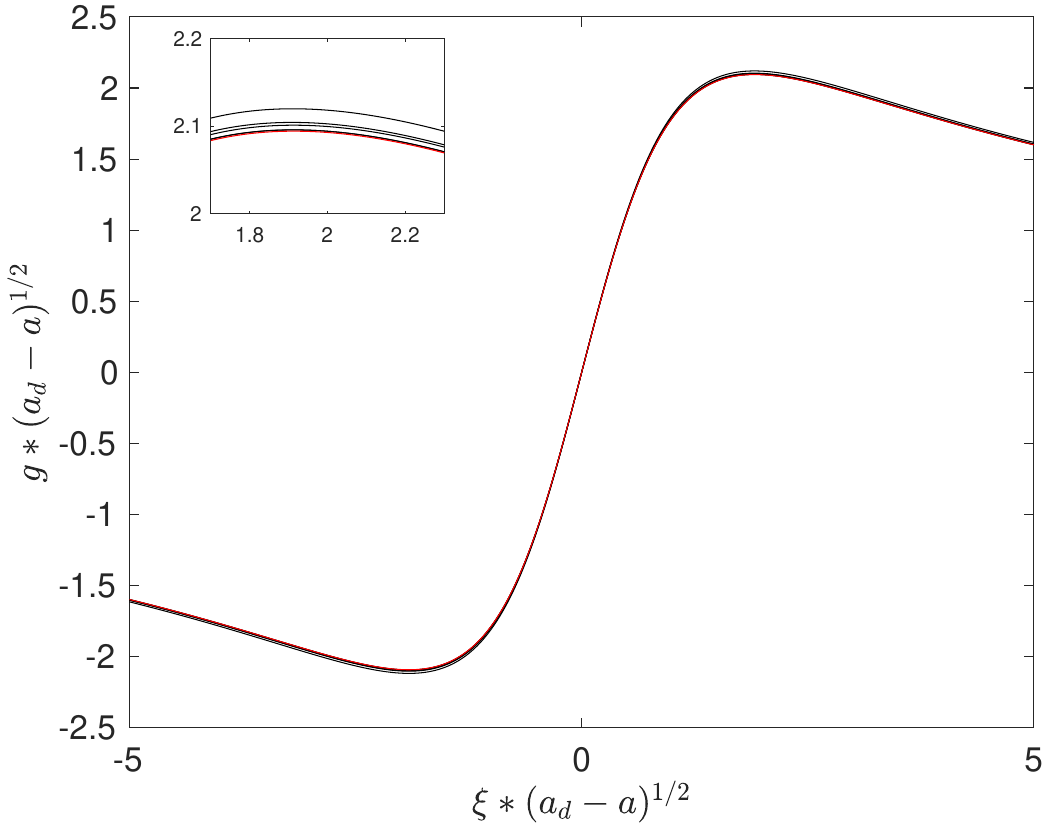}
\caption{Left: The corresponding profiles $g(\xi)$ for the same values of $a$
as in Figure~\ref{ad_sim1}. As $a \to a_d^-$, both the half-width
$\xi_{\max}$ and the amplitude $g_{\max}$ diverge.
Right: Rescaled profiles $(a_d - a)^{1/2}\, g$ plotted against
$\xi\,(a_d - a)^{1/2}$. As $a \to a_d^-$, they approach
the limiting inviscid similarity profile at $a = a_d$ (red); see also the
inset. }
\label{ad_sim2}
\end{figure}

Figure~\ref{ad_sim2}~(left) shows the corresponding velocity profiles
$g(\xi)$ for the same values of $a$ as in Figure~\ref{ad_sim1}. As
$a \to a_d^-$, both the half-width $\xi_{\max}$ and the amplitude
$g_{\max}$ diverge. Figure~\ref{ad_sim2}~(right) shows the rescaled
profiles $\tilde{g} = (a_d - a)^{1/2} g$ from \eqref{a_to_ad} plotted
against $\tilde{\xi} = \xi\,(a_d - a)^{1/2}$. As $a \to a_d^-$, they
approach the inviscid velocity profile $g(\xi)$ at $a = a_d$ (red;
see also inset), again rescaled in $\xi$ so that the locations of
the maxima match.

\begin{figure}[ht]
\center
\includegraphics[width=.65\textwidth]{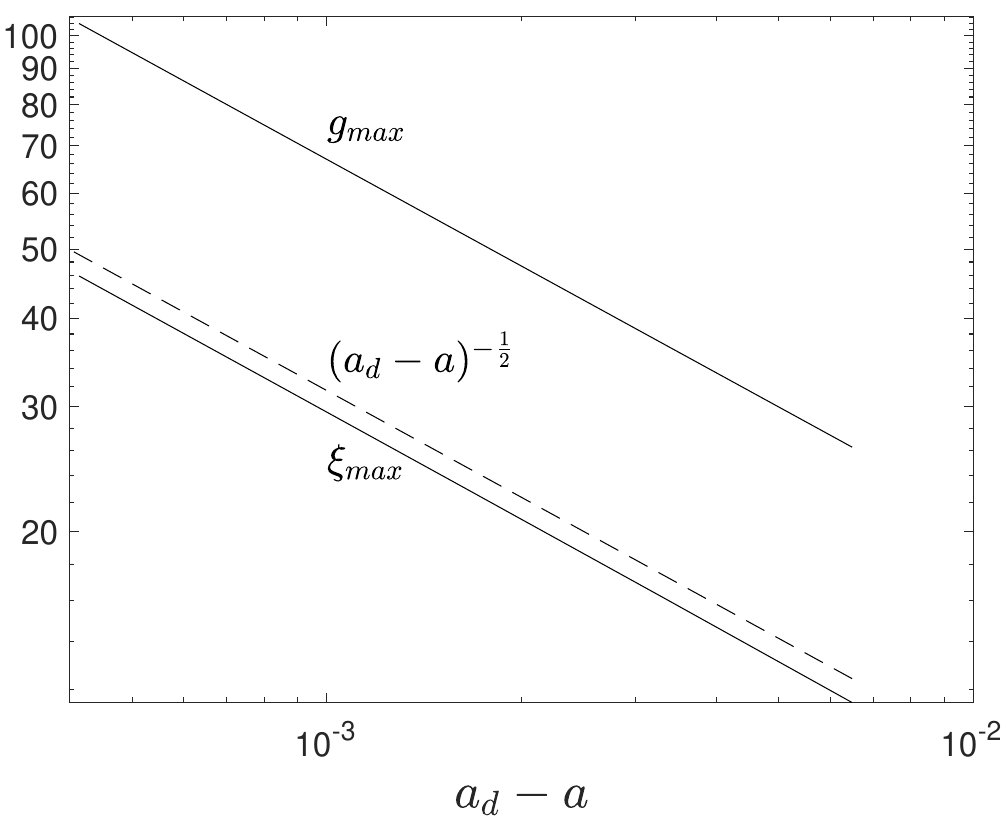}
\caption{Log-log plot of $g_{max}$ and $\xi_{max}$  versus $a_d-a$ in the solution to \eqref{sim_soln_f}, demonstrating the scaling $g_{max} \sim (a_d-a)^{-1/2}$ and $\xi_{max} \sim (a_d-a)^{-1/2}$ as $a \rightarrow a_d^-$.}
\label{fgmax}
\end{figure}

Figure \ref{fgmax} provides further numerical verification of the secondary similarity structure \eqref{a_to_ad} as $a\rightarrow a_d^-$. The figure shows log-log plots of $g_{max}$ and $\xi_{max}$ versus $a_d-a$ for solutions to \eqref{sim_soln_f}. The results clearly demonstrate the predicted scalings
\[
g_{max}\sim (a_d-a)^{-1/2}, \qquad
\xi_{max}\sim (a_d-a)^{-1/2},
\]
as $a\rightarrow a_d^-$. These scalings agree with those derived analytically in Section \ref{sec:Second-order-phase-transition}.

\subsection{Time-dependent simulations for $a$ near $a_d$}\label{sec:td_near_ad}

\begin{figure}[!htbp]
\center
\hspace{-.3in}
\includegraphics[width=.49\textwidth]{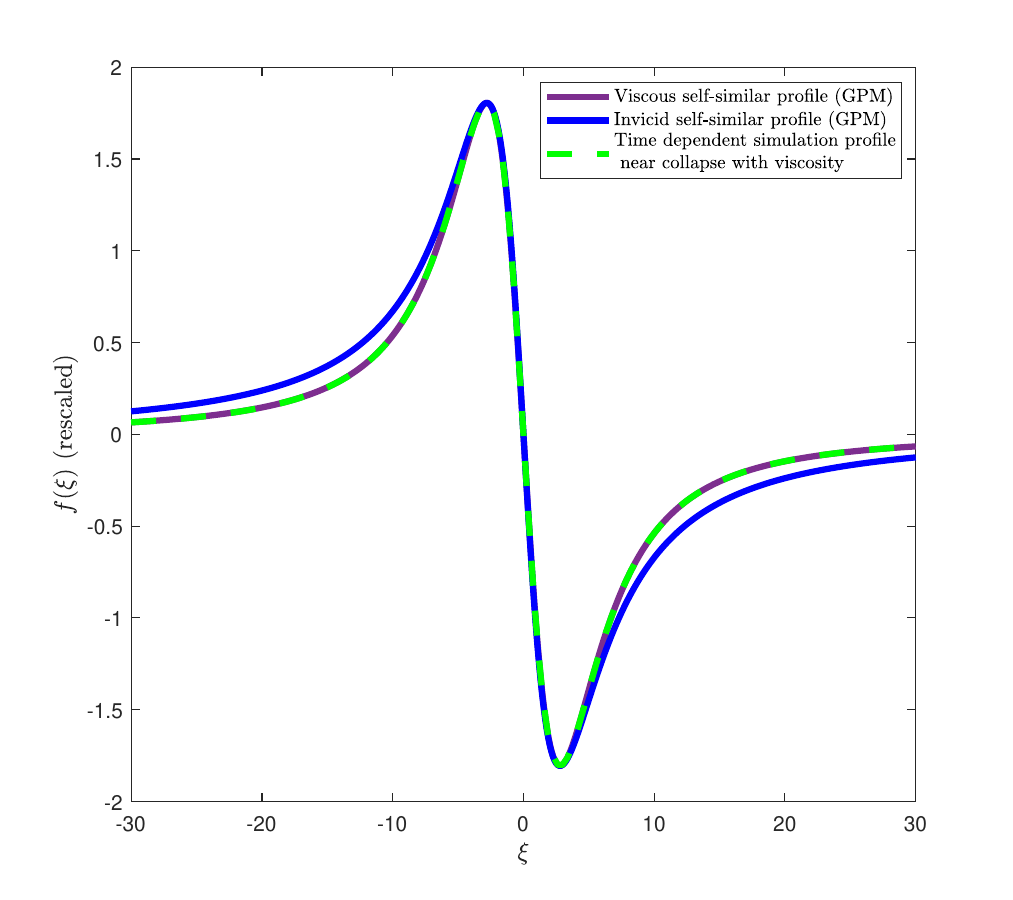}
\includegraphics[width=.49\textwidth]{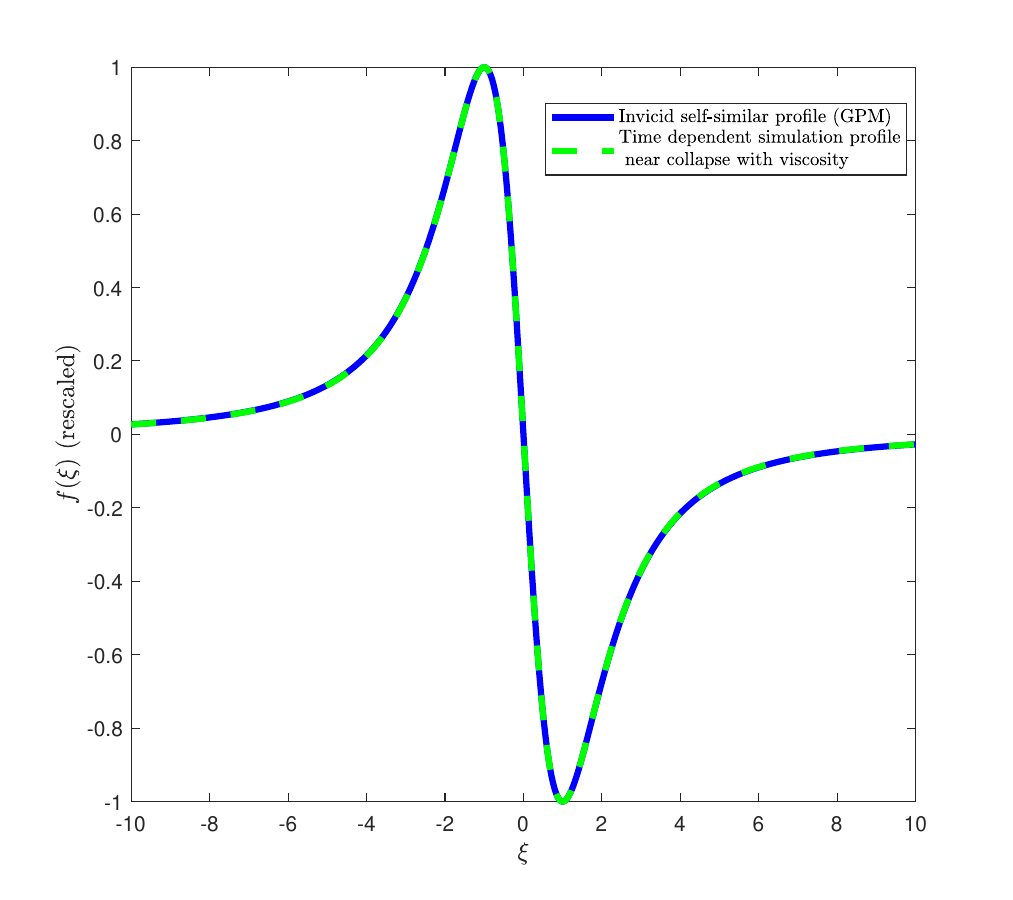}
\caption{
Left: Viscous \eqref{sim_soln_f} and inviscid \eqref{similarity_case_3}
similarity profiles, together with a time-dependent solution of
\eqref{CLM} with $\nu = 1$ near collapse, for $a = 0.3 < a_d$. The
inviscid and time-dependent profiles are rescaled to match the
maximum of the viscous profile.
Right: Inviscid similarity profile \eqref{similarity_case_3} and a
time-dependent solution of \eqref{CLM} with $\nu = 1$ near collapse,
for $a = 0.45 > a_d$, both rescaled so that their maximum value $1$
occurs at $\xi = 1$. No viscous profile is shown, since $a > a_d$
lies outside the viscous regime \eqref{alphabetaregimeviscous}. }
\label{profiles_a038}
\end{figure}
\begin{figure}[!htbp]
\center
\hspace{-.3in}
\includegraphics[width=.49\textwidth]{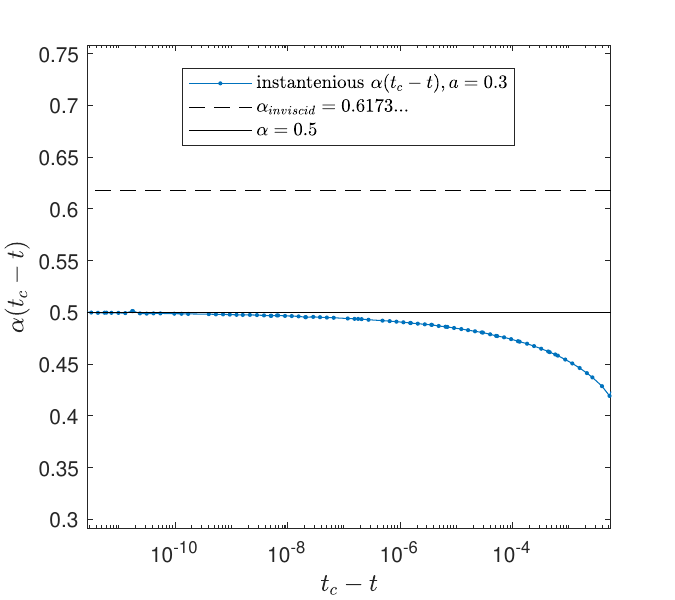}
\includegraphics[width=.49\textwidth]{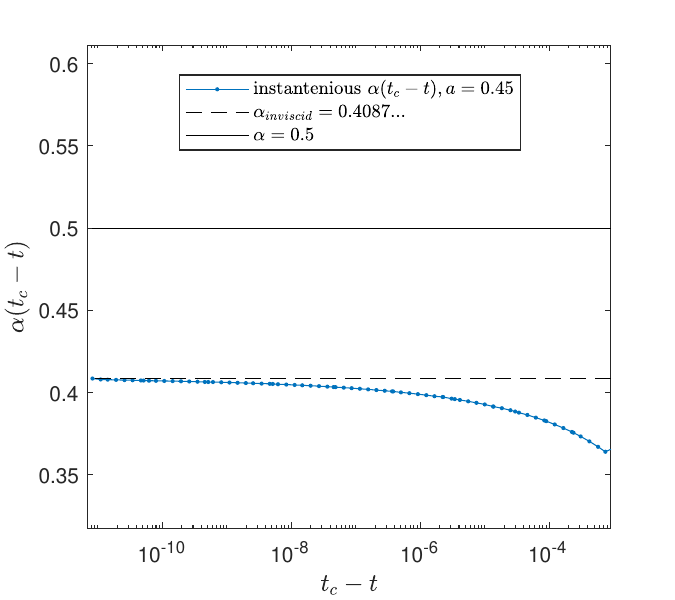}
\caption{
Instantaneous similarity exponent
$\alpha(t) = d\log\delta_x / d\log(t_c - t)$ versus time for the
time-dependent solutions of \eqref{CLM} 
in Figure~\ref{profiles_a038}. Here $\delta_x$ is the distance from
the closest complex singularity to the real line in $x$-space.
Left: $a = 0.3$, with $\alpha(t) \to 1/2$. Right: $a = 0.45$, with
$\alpha(t) \to 0.4087\ldots$ as $t \to t_c$.}
\label{alphas_a03_a045}
\end{figure}

To study how solutions for $a$ near $a_d$ approach collapse and a self-similar profile,
we performed simulations of \eqref{CLM} with $\nu = 1$ and initial
data of type \eqref{initial_data} for values of $a$ on both sides of
$a_d$. Figure~\ref{profiles_a038} compares the time-dependent
solutions near collapse for $a = 0.3 < a_d$ and $a = 0.45 > a_d$ with
the viscous \eqref{sim_soln_f} and inviscid \eqref{similarity_case_3}
similarity profiles, respectively. Figure~\ref{alphas_a03_a045} shows
the corresponding instantaneous exponents $\alpha(t)$. As $t \to t_c$,
$\alpha(t)$ approaches $1/2$ for $a = 0.3$ and $0.4087\ldots$  for
$a = 0.45$; the former matches the exponent of the viscous ($\nu=1$) similarity solution, and the latter matches the exponent of the inviscid ($\nu = 0$)
similarity solution \cite{LushnikovSilantyevSiegelJNonlinSci2021}. 
These results show that the time-dependent solutions converge to the
appropriate self-similar solution, i.e., in the viscous regime
\eqref{alphabetaregimeviscous} for $a \leq a_d$ and in the inviscid
regime \eqref{alphabetaregimeinviscid} for $a > a_d$.

\section{Conclusion}
\label{sec:conclusion}

We have carried out a systematic study of finite-time self-similar collapse in
the generalized Constantin--Lax--Majda equation with second-order viscous
dissipation on the real line, covering the full range of the advection
parameter~$a$.  This study has identified three distinct scaling regimes and characterized
the transitions between them.  

For $a<0$, our simulations show no evidence of finite-time blowup and are
suggestive of global existence; the Petviashvili iteration also fails to
converge to a similarity profile in this range, providing further evidence
against collapse. At $a=0$, the dynamics are governed by Schochet's exact
pole-dynamics solution, which collapses in finite time with scaling exponents
$\alpha=1$ and $\beta=2$.  For $0<a < a_d$, where
$a_d=0.386487938485\ldots$, self-similar blowup occurs with $\alpha=1/2$ and $\beta=1$, in which stretching, advection,
dissipation, and unsteadiness all contribute at leading order. For $a>a_d$,
dissipation becomes asymptotically negligible and the collapse follows
inviscid self-similar solutions, with $\beta=1$ and $\alpha=\alpha(a)<1/2$, investigated in \cite{LushnikovSilantyevSiegelJNonlinSci2021}.
The threshold $a_d$ is precisely the value at which the inviscid exponent
satisfies $\alpha(a_d)=1/2$.

A key finding of this work is that the two boundaries of the viscous
regime have a qualitatively different character, which we have described using
the language of equilibrium phase transitions. At $a=0$, the similarity
exponents jump discontinuously from $(\alpha,\beta)=(1,2)$ to $(1/2,1)$,
analogous to a first-order phase transition. As $a\to0^+$, the viscous
similarity profiles develop a secondary self-similar structure in the
parameter~$a$: the amplitude grows as $a^{-2/3}$ and the width shrinks as
$a^{1/3}$, and the rescaled profiles converge to the Schochet similarity
solution. Using matched asymptotic expansions, we analytically determine the secondary
similarity exponents $\eta=-2/3$ and $\lambda=1/3$, as well as the
leading-order location
$\xi_c = 45^{1/3}\pi^{1/2}2^{-4/3}\,a^{1/3}$ of the complex singularity
that parametrizes the limiting Schochet profile;  both predictions are confirmed
numerically.  At $a=a_d$, in contrast, the exponents vary continuously,
analogous to a
second-order phase transition. Here the width of the similarity profile
diverges as $(a_d-a)^{-1/2}$ while its amplitude remains bounded; the exponent
$-1/2$ is derived analytically and verified numerically to high precision.

The phase transition framework developed here may offer insight into the
interplay between dissipation and singularity formation in higher-dimensional
models, including the  Euler and Navier--Stokes equations where
similar self-similar collapse mechanisms have been identified. This remains a topic of future work. 

\section*{Acknowledgments}

Simulations were performed at the Expanse cluster at the San Diego Supercomputer Center through allocation DMS140028 from the Advanced Cyberinfrastructure Coordination Ecosystem: Services \& Support (ACCESS) program, whichis supported by National Science Foundation grants \#2138259, \#2138286, \#2138307, \#2137603, and \#2138296.

\section*{Conflict of Interest}

The authors declare no conflicts of interest.

\section*{Statement on the use of generative Artificial Intelligence and Software}  
The authors have used ChatGPT, Claude and Mathematica software during the preparation of this work as supplementary tools for analytic results development. 
The entire text was written  and all codes were developed by the authors, 
and not by the artificial intelligence tools.  Furthermore, schematic figures (but not figures conveying detailed quantitative 
information) were generated with the artificial intelligence tools.  The authors take full responsibility for the entire contents of this manuscript.


\appendix

\section*{Appendix}

\numberwithin{equation}{section}

\section{Why the scaling $a\propto \xi_c^2$ is not valid}
\label{sec:xic2scaling}

In this appendix we show that the inner equation \e{Feqdef} cannot select the scale $\xi_c$, and that the balance $a\propto\xi_c^2$ suggested by the two terms in its right-hand side is inconsistent. Both statements follow from a solvability condition of the linearized inner problem.

{\it Zero mode.} The left-hand side of \e{Feqdef} is the equation \e{Schochet_similarity_ODE}, which is invariant under the rescaling $F(y)\to c^{-2}F(y/c)$. Therefore the family $F_S(y;c)=c^{-2}F_S(y/c)$, with $F_S$ given by \e{Fpman1}, solves \e{Schochet_similarity_ODE} for any $c>0$, and its derivative
\be \label{zeromode}
\partial_cF_S(y;c)\big|_{c=1}=-2F_S-yF_S'=-2\left(F_S+\tfrac12yF_S'\right)
\ee
belongs to the kernel of the linearization operator ${\mathcal L}$ of \e{Llinearizationdef}. Thus the forcing $F_S+\frac12yF_S'$ in the right-hand side of \e{Feqdef} is proportional to the zero mode itself.

{\it Adjoint null vector.} For an odd function $\varphi(y)$ decaying at least as $1/y$ for $|y|\to\infty$, the function $y$ is orthogonal to ${\mathcal L}\varphi$ with respect to the scalar product with unit weight, $\langle v,u\rangle:=\int_{-\infty}^{\infty}u(y)v(y)\,dy$:
\be \label{adjointnull}
\langle y,{\mathcal L}\varphi\rangle=\int
y\,{\mathcal L}\varphi\,dy=0.
\ee
Here and below all integrals are taken over the real line $(-\infty,\infty)$. Indeed, $\int y\varphi''\,dy=[y\varphi'-\varphi]_{-\infty}^{\infty}=0$, and the skew-adjointness of $\mH$ together with the identity $\mH(yv)=y\mH v-\frac1\pi\int v\,dy$ give
\be
\int yF_S\,\mH\varphi\,dy=-\int\varphi\,\mH(yF_S)\,dy=-\int y\varphi\,\mH F_S\,dy+\frac1\pi\int F_S\,dy\int\varphi\,dy=-\int y\varphi\,\mH F_S\,dy,
\ee
because $\int F_S\,dy=\int\varphi\,dy=0$ for odd functions. Hence the two nonlocal terms in $\langle y,{\mathcal L}\varphi\rangle$ cancel, which proves \e{adjointnull}, i.e. $y$ is a null vector of the adjoint operator ${\mathcal L}^\dagger$ in the class of odd functions.

{\it Solvability condition.} Substituting the inner expansion \e{Fpman1correction2} into \e{Feqdef} and collecting the terms of the order $\xi_c^j$, we obtain the equation for $F_j$ in the form ${\mathcal L}F_j=R_j-c_jF_S$. Here the forcing $R_j$ collects all terms of this order that are determined by the already known lower-order terms $F_S,F_1,\ldots,F_{j-1}$ and the corresponding terms of $G$: the terms of the order $\xi_c^j$ of the right-hand side of \e{Feqdef}, with $a$ expressed in powers of $\xi_c$ as below, minus the terms $\sum_{k+l=j,\;k,l\ge1}F_k\mH F_l$ of the left-hand side of \e{Feqdef} that are quadratic in the corrections. The latter vanish for $j\le3$ because $F_1\equiv0$, so that $R_2$ and $R_3$ below come from the right-hand side of \e{Feqdef} only. The term $-c_jF_S$ comes from $F\mH F$ in the left-hand side of \e{Feqdef}, where $c_j$ is a possible constant contribution of the outer solution to $\mH F$ at that order, as in \e{Hfconst}. By \e{adjointnull}, a solution $F_j$ decaying as $|y|\to\infty$ (with the Hilbert transform of the inner function) exists only if
\be \label{solvability}
\langle y,R_j\rangle-c_j\langle y,F_S\rangle=\langle y,R_j\rangle+12\pi c_j=0,
\ee
where we used $\langle y,F_S\rangle=\int yF_S\,dy=-12\pi$. The two terms in the right-hand side of \e{Feqdef}, evaluated at the leading order $F=F_S$, $G=G_S=12y/(y^2+1)$, give the forcings $\xi_c^2\big(F_S+\tfrac12yF_S'\big)$ and $a\,G_SF_S'$, whose scalar products with the null vector $y$, without the factors $\xi_c^2$ and $a$, are
\be \label{pairings}
\Big\langle y,F_S+\tfrac12yF_S'\Big\rangle=\int yF_S\,dy+\frac12\int y^2F_S'\,dy=0,\qquad \big\langle y,G_SF_S'\big\rangle=36\pi.
\ee
The first scalar product in \e{pairings} vanishes after integration by parts. Equivalently, by \e{zeromode} it equals \\ $-\frac12\partial_c\int yF_S(y;c)\,dy=-\frac12\partial_c(-12\pi)=0$, i.e. it vanishes because the first moment of the Schochet solution \cite{Schochet} is invariant under the rescaling. The second scalar product in \e{pairings} follows from $\int y^2(1-3y^2)(1+y^2)^{-4}dy=-\pi/8$.

{\it Order $\xi_c^2$ and the case $a\propto\xi_c^2$.} If $a$ were of the order $\xi_c^2$, $a=\sigma\xi_c^2$ with $\sigma=O(1)$, then at the order $\xi_c^2$ we would have $R_2=F_S+\frac12yF_S'+\sigma\,G_SF_S'$, and \e{solvability}, \e{pairings} would give
\be
36\pi\sigma+12\pi c_2=0,\qquad c_2=-3\sigma=O(1).
\ee
In the units of $f$, this is a constant contribution $c_2=O(1)$ to $\mH f$ in the inner region, which must be supplied by the outer solution. However, the outer solution is $f=O(\xi_c)$, see \e{outer_ansatz}, and its contribution to $\mH f$ near $\xi=0$ is only $O(\xi_c)$, see \e{V1def}. Hence $c_2=0$ and $\sigma=0$, i.e. $a\ll\xi_c^2$, and the balance $a\propto\xi_c^2$ is impossible. For $a\ll\xi_c^2$ the forcing at the order $\xi_c^2$ is $R_2=F_S+\frac12yF_S'$ alone; by \e{pairings} the condition \e{solvability} is satisfied with $c_2=0$ and gives no information on $\xi_c$, in agreement with the solution \e{F2an}.

{\it Order $\xi_c^3$ and the selection of $\xi_c$.} With $a=\mu\xi_c^3$, $\mu=O(1)$, the forcing at the order $\xi_c^3$ is $R_3=\mu\,G_SF_S'$, and \e{solvability} gives
\be \label{c3solv}
c_3=-3\mu,
\ee
i.e. the constant contribution $-3\mu\,\xi_c$ to $\mH f$ in the units of $f$, which is precisely \e{Hfconst} and the residual \e{F3residual} of Remark 3. This contribution is $O(\xi_c)$, consistent with the outer solution. Equating it to the outer contribution $\xi_cV_1(0)$ with $V_1(0)$ from \e{V10} gives $\mu\to\mu_0=-V_1(0)/3=16/(45\pi^{3/2})$, i.e. the selection law \e{xiadef}. Thus the scale $\xi_c$ is determined not by the inner problem alone but by the coupling of the inner and outer solutions through the nonlocal Hilbert transform.

{\it Relation to the moment identity.} Taking the inner product of the full equation \e{Feqdef} with $y$ over $|y|<R$ and letting $R\to+\infty$ is equivalent to multiplying \e{sim_soln_f} by $\xi$ and integrating. In that calculation, the terms which vanish in \e{adjointnull} for decaying functions produce the flux $C$ of \e{asymptotics} at $|\xi|\to\infty$, which is set by the outer solution. The solvability condition \e{solvability} together with this flux is therefore the exact moment identity \e{Cmoment}, which gives the same selection law \e{xicselection}.

\section{Mellin representation of $V_1$ and the values of $V_1(0)$, $B$ and $\kappa_1$}\label{sec:kappa1numerics}\label{sec:Bderivation}

The constants $V_1(0)$ in \e{V10}, $B$ in \e{glog} and $\kappa_1$ in \e{kappa1def} are determined by the function $\psi(s)=s\Phi_0(s)-s^{-2}$ through the potential $V_1$ of \e{V1def}. Here we derive an exact representation of $V_1$ by a convergent and an asymptotic series. It gives $V_1(0)$, independently of \e{V10VP}, and $B$ in closed form, and it reduces \e{kappa1def} to a single quadrature, which can be evaluated with high precision.

{\it Mellin transform of $\psi$.} Let $E(t):=e^{t^2/4}\,\mathrm{erfc}(t/2)=\frac{2}{\sqrt\pi}\int_0^\infty e^{-u^2-tu}\,du$. Its Mellin transform $m(z)$ follows from this representation by integrating first over $t$ with $\int_0^\infty t^{z-1}e^{-tu}\,dt=\Gamma(z)\,u^{-z}$:
\be \label{mdef}
m(z):=\int_0^\infty t^{z-1}E(t)\,dt=\frac{2}{\sqrt\pi}\,\Gamma(z)\int_0^\infty u^{-z}e^{-u^2}du=\frac{\Gamma(z)\,\Gamma\!\left(\frac{1-z}{2}\right)}{\sqrt\pi},\qquad 0<\mathrm{Re}\,z<1 .
\ee
The right-hand side of \e{mdef} is meromorphic in the whole complex plane, with simple poles at $z=0,-1,-2,\ldots$ from $\Gamma(z)$ and at $z=1,3,5,\ldots$ from $\Gamma\big(\frac{1-z}{2}\big)$, and thus gives the analytic continuation of $m(z)$. Below we also need integral representations of this continuation in the strips $1<\mathrm{Re}\,z<3$ and $-2<\mathrm{Re}\,z<-1$, where the integral in \e{mdef} diverges. To obtain them, we split this integral at $t=1$ and subtract the leading terms of the expansions \e{erfcasympt}, $E(t)=1-\frac{t}{\sqrt\pi}+O(t^2)$ for $t\to0$ and $E(t)=\frac{2}{\sqrt\pi\,t}+O(t^{-3})$ for $t\to+\infty$. For $0<\mathrm{Re}\,z<1$ this gives
\be \label{msplit}
m(z)=\int_0^1t^{z-1}\Big[E(t)-1+\frac{t}{\sqrt\pi}\Big]dt+\int_1^\infty t^{z-1}\Big[E(t)-\frac{2}{\sqrt\pi\,t}\Big]dt+\frac1z-\frac{1}{\sqrt\pi\,(z+1)}-\frac{2}{\sqrt\pi\,(z-1)}.
\ee
The first integral in \e{msplit} converges for $\mathrm{Re}\,z>-2$ and the second one for $\mathrm{Re}\,z<3$. Thus \e{msplit} continues $m(z)$ to the strip $-2<\mathrm{Re}\,z<3$ and shows explicitly its simple poles at $z=0$, $-1$ and $1$. For $1<\mathrm{Re}\,z<3$ the last three terms in \e{msplit} are equal to $\int_0^1t^{z-1}\big(1-\frac{t}{\sqrt\pi}-\frac{2}{\sqrt\pi\,t}\big)dt$, and for $-2<\mathrm{Re}\,z<-1$ they are equal to $-\int_1^\infty t^{z-1}\big(1-\frac{t}{\sqrt\pi}-\frac{2}{\sqrt\pi\,t}\big)dt$. Combining these integrals with the two integrals in \e{msplit}, we obtain
\begin{align}
m(z)&=\int_0^\infty t^{z-1}\Big[E(t)-\frac{2}{\sqrt\pi\,t}\Big]dt, && 1<\mathrm{Re}\,z<3, \label{mcont1}\\
m(z)&=\int_0^\infty t^{z-1}\Big[E(t)-1+\frac{t}{\sqrt\pi}\Big]dt, && -2<\mathrm{Re}\,z<-1, \label{mcont2}
\end{align}
i.e. the integral \e{mdef} with the leading terms of the expansions of $E(t)$ for $t\to+\infty$ and $t\to0$, respectively, subtracted. The splitting at $t=1$ in \e{msplit} is the standard way to continue a Mellin transform beyond its strip of convergence, see \cite[\S2.5(ii)]{DLMF}; for $\Gamma(z)=\int_0^\infty t^{z-1}e^{-t}\,dt$ the same subtraction gives the representations \cite[(5.9.5)]{DLMF} in the strips $-n-1<\mathrm{Re}\,z<-n$. By \e{Phi0sol},
\be
\psi(t)=\frac{1}{60}\left[t^2E(t)-12E(t)+\frac{60}{t^2}E(t)\right]+\frac{1}{\sqrt\pi\,t}-\frac{t}{30\sqrt\pi}-\frac{1}{t^2},
\ee
and the elementary terms here are exactly $\frac{1}{60}\big[t^2\cdot(-\frac{2}{\sqrt\pi\,t})+\frac{60}{t^2}(-1+\frac{t}{\sqrt\pi})\big]$, i.e. the terms subtracted in \e{mcont1} and \e{mcont2} for $m(z+2)$ and $m(z-2)$, whose arguments lie in the strips $2<\mathrm{Re}\,(z+2)<3$ and $-2<\mathrm{Re}\,(z-2)<-1$ for $0<\mathrm{Re}\,z<1$. Therefore
\be \label{psitilde}
\tilde\psi(z):=\int_0^\infty t^{z-1}\psi(t)\,dt=\frac{1}{60}\Big[m(z+2)-12\,m(z)+60\,m(z-2)\Big],\qquad 0<\mathrm{Re}\,z<1 ,
\ee
and the right-hand side of \e{psitilde} continues $\tilde\psi$ meromorphically to the complex plane, with simple poles at integers only. Using $\Gamma(-n+\epsilon)=\frac{(-1)^n}{n!}\left[\epsilon^{-1}+H_n-\gamma_{\rm E}+O(\epsilon)\right]$ and $\Gamma(n+1+\epsilon)=n!\left[1+(H_n-\gamma_{\rm E})\,\epsilon+O(\epsilon^2)\right]$, where $H_n=\sum_{l=1}^n l^{-1}$, $H_0=0$, and $\gamma_{\rm E}=0.5772156649\ldots$ is the Euler constant, we obtain $m(z_0+\epsilon)=\mathcal{A}_{z_0}\epsilon^{-1}+\mathcal{B}_{z_0}+O(\epsilon)$ at odd $z_0$, with
\begin{align}\label{mLaurent}
\begin{split}
&\mathcal{A}_{2j+1}=-2c_j,\qquad \mathcal{B}_{2j+1}=c_j\left(H_j-2H_{2j}+\gamma_{\rm E}\right),\qquad c_j=\frac{(-1)^j(2j)!}{j!\,\sqrt\pi},\\
&\mathcal{A}_{-2j-1}=d_j,\qquad\;\; \mathcal{B}_{-2j-1}=d_j\left(H_{2j+1}-\tfrac12H_j-\tfrac12\gamma_{\rm E}\right),\qquad d_j=-\frac{j!}{(2j+1)!\,\sqrt\pi},
\end{split}
\end{align}
$j=0,1,2,\ldots$ Correspondingly, $\tilde\psi(z_0+\epsilon)=\mathcal{R}_{z_0}\epsilon^{-1}+\mathcal{Q}_{z_0}+O(\epsilon)$, where $\mathcal{R}_{z_0}=\frac{1}{60}\big[\mathcal{A}_{z_0+2}-12\mathcal{A}_{z_0}+60\mathcal{A}_{z_0-2}\big]$ and $\mathcal{Q}_{z_0}$ is the same combination of $\mathcal{B}$.

\begin{figure}[ht]
\centering
\includegraphics{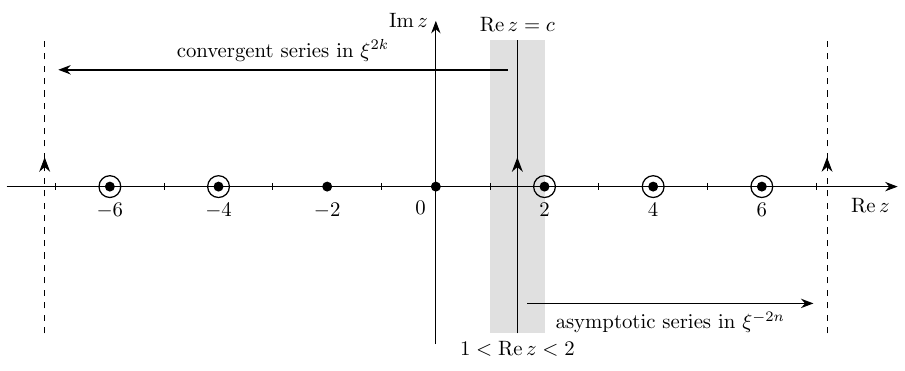}
\caption{The complex $z$-plane for the inverse Mellin transform of $\tilde V_1(z)$. The representation \e{V1tilde} holds in the shaded strip $1<\mathrm{Re}\,z<2$, which contains the integration contour $\mathrm{Re}\,z=c$ of the inverse transform (solid line). The poles of $\tilde V_1(z)$ are at even $z$: simple poles at $z=0$ and $z=-2$ (filled circles) and double poles at $z=-4,-6,\ldots$ and $z=2,4,\ldots$ (filled circles with rings), which produce the terms with $\ln\xi$. Shifting the contour to the left (dashed line on the left) gives the convergent series \e{V1small}, and shifting it to the right gives the asymptotic series \e{V1large}.}
\label{fig:mellincontour}
\end{figure}

{\it Mellin transform of $V_1$.} With $PV\!\int_0^\infty u^{z-1}(u^2-1)^{-1}du=-\frac{\pi}{2}\cot\frac{\pi z}{2}$ for $0<\mathrm{Re}\,z<2$, \e{V1def} gives
\be \label{V1tilde}
\tilde V_1(z):=\int_0^\infty \xi^{z-1}V_1(\xi)\,d\xi=24\cot\frac{\pi z}{2}\;\tilde\psi(z-1),\qquad 1<\mathrm{Re}\,z<2 .
\ee
At odd $z$ the poles of $\tilde\psi(z-1)$ are cancelled by the zeros of $\cot(\pi z/2)$. Hence the poles of \e{V1tilde} are at even $z=2l$, where $\cot(\pi z/2)=\frac{2}{\pi}(z-2l)^{-1}+O(z-2l)$; if $\tilde\psi(z-1)$ also has a pole there, the pole of \e{V1tilde} is double and produces a logarithm. Inverting the Mellin transform, $V_1(\xi)=\frac{1}{2\pi i}\int_{c-i\infty}^{c+i\infty}\tilde V_1(z)\,\xi^{-z}dz$ with $1<c<2$, and shifting the contour to the left through the poles $z=-2k$ or to the right through the poles $z=2n$, see Fig.\ \ref{fig:mellincontour} and \cite[\S2.5(i)]{DLMF}, we obtain
\begin{align}
V_1(\xi)&=\frac{48}{\pi}\sum_{k=0}^{\infty}\xi^{2k}\left[\mathcal{Q}_{-2k-1}-\mathcal{R}_{-2k-1}\ln\xi\right],\label{V1small}\\
V_1(\xi)&\sim-\frac{48}{\pi}\sum_{n=1}^{\infty}\xi^{-2n}\left[\mathcal{Q}_{2n-1}-\mathcal{R}_{2n-1}\ln\xi\right],\qquad \xi\to+\infty.\label{V1large}
\end{align}
The series \e{V1small} converges for all $\xi$, since by \e{mLaurent} its coefficients decrease approximately as $1/(4^kk!)$, but for large $\xi$ its terms are as large as $e^{\xi^2/4}$ and cancel. The series \e{V1large} is asymptotic: its coefficients grow approximately as $4^nn!$, and its smallest term is of the order $e^{-\xi^2/4}$.

{\it Exact values of $V_1(0)$ and $B$.} By \e{mLaurent}, $\mathcal{R}_{-1}=0$ and $\mathcal{Q}_{-1}=-1/(45\sqrt\pi)$, so the $k=0$ term of \e{V1small} gives
\be \label{V10exact}
V_1(0)=\frac{48}{\pi}\,\mathcal{Q}_{-1}=-\frac{16}{15\pi^{3/2}}=-3\mu_0 ,
\ee
in agreement with \e{V10VP}, which was obtained from the ODE \e{V1eq}. Similarly, $\mathcal{R}_{1}=-\kappa_0$ and $\mathcal{Q}_{1}=(4\gamma_{\rm E}-14)/(15\sqrt\pi)$, so the $n=1$ term of \e{V1large} gives $\xi^2V_1=-\frac{48\kappa_0}{\pi}\ln\xi+B+O(\xi^{-2}\ln\xi)$, with the coefficient $-48\kappa_0/\pi\simeq 2C/(\pi\xi_c)$ of the logarithm in \e{glog} and $B=-\frac{48}{\pi}\mathcal{Q}_1=\frac{32\,(7-2\gamma_{\rm E})}{5\,\pi^{3/2}}$, i.e. \e{Bexact}.

{\it Evaluation of $\kappa_1$.} We compute $V_1(s)$ in \e{kappa1def} from the convergent series \e{V1small} for $s\le s_*$ and from the asymptotic series \e{V1large}, truncated at its smallest term, for $s>s_*$, so that \e{kappa1def} becomes a single quadrature without principal-value integrals. The quadrature was performed in arbitrary-precision arithmetic giving
\be \label{kappa1value}
\frac{\kappa_1}{\kappa_0}=-0.2894333734635364069843167407161932630535\ldots ,
\ee
where all digits shown coincide in the two computations. Correspondingly, the coefficients in \e{xiccorrection} are $\mu_0^{-1/3}=2.5019143998465\ldots$ and $-\frac{\kappa_1}{3\kappa_0}\,\mu_0^{-2/3}=0.6039100336426\ldots$.

{\it Checks.} (i) The series \e{V1small} agrees with a direct quadrature of \e{V1def}, satisfies the ODE \e{V1eq} and agrees with the variation-of-parameters formula \e{V1VP} to at least 22 significant digits, and the series \e{V1small} and \e{V1large} agree to $10^{-73}$ at $\xi=28$. (ii) A direct quadrature of the integral in \e{V10}, with the end intervals $0<s<10^{-4}$ and $s>60$ replaced by the expansions of $\psi$ for small and large $s$, reproduces \e{V10exact} to a relative accuracy of $6\cdot10^{-14}$. (iii) A direct evaluation of the nested integrals \e{V1def} and \e{kappa1def} gives $\kappa_1/\kappa_0=-0.2894\pm0.0003$, and the numerical solutions of \e{sim_soln_f} confirm the coefficient $0.6039$ in \e{xiccorrection}, and hence $\kappa_1/\kappa_0$, to about $0.2\%$, see Table \eqref{tab:xic}.

\end{document}